\documentclass[a4paper, 11pt]{article}
\usepackage{authblk}
\usepackage{color}
\usepackage{amsmath,amssymb, amsfonts, textcomp, eufrak}
\usepackage[titletoc,toc,title]{appendix}
\newtheorem{theorem}{Theorem}[section]
\newtheorem{definition}[theorem]{Definition}
\newtheorem{lem}[theorem]{Lemma}
\newtheorem{prop}[theorem]{Proposition}
\newtheorem{rem}[theorem]{Remark}
\newtheorem{cor}[theorem]{Corollary}

\numberwithin{equation}{section}
\usepackage{graphicx}
\numberwithin{equation}{section}
\usepackage{float} 
\usepackage{hyperref}
\usepackage{fancyhdr}
\usepackage{caption}
\usepackage{subcaption}
\usepackage{makeidx}
\makeindex
\usepackage[height = 10in,hmargin={2.2cm,2.2cm}]{geometry} 
\newcommand{\s}{\mspace{1mu}}
\newcommand{\R}{\mathbb{R}}

\newcommand{\N}{\mathbb{N}}

\newcommand{\Rp}{\mathbb{R}^+}
\newcommand{\F}{\mathcal{F}}

\newcommand{\fPS}{(\Omega, \mathcal{F}, (\F_{t,s})_{s\leqslant t}, \mathbb{P})}

\newcommand{\I}{\mathbb{I}}

\newcommand{\Bb}{\mathcal{B}}

\newcommand{\D}{\mathcal{D}}

\newcommand{\T}{\mathbb{T}}

\newcommand{\p}{\mathbb{P}}

\newcommand{\bn}{\begin{definition}}
\newcommand{\en}{\end{definition}} 
\newcommand{\bt}{\begin{theorem}}                
\newcommand{\et}{\end{theorem}}
 \newcommand{\bnm}{\begin{enumerate}}              
\newcommand{\enm}{\end{enumerate}}
\newcommand{\br}{\begin{rem}} 
\newcommand{\er}{\end{rem}}

\newcommand{\om}{\omega}

\newcommand{\Om}{\Omega}

\newcommand{\btm}{\begin{itemize}}
 \newcommand{\etm }{\end{itemize}}

\newcommand{\E}{\mathbb{E}}

\newcommand{\Rd}{\R^d}

\newcommand{\Ic}{\mathcal{I}}

\newcommand{\Scd}{\mathbb{S}^{d-1}}
\newcommand{\qed}{\hfill $\square$}

\newtheorem{Assum}[theorem]{Assumption}

\newcommand{\rd}{{\rm d}}

\newcommand{\LG}{\mathcal{L}}
\begin{document}

\title{\vspace{-2cm}Periodic invariant measures and ergodicity of a class of regime-switching stochastic differential equations with time-periodic coefficients}

\author[1]{Micha\l \;Branicki\footnote{Correspondence: branicki.m@gbu.edu.cn}}
\author[2]{Kenneth Uda\footnote{Correspondence: udakenneth@yahoo.co.uk}}

 \affil[1]{\small  Department of Mathematics, Great Bay University, Guangdong, China}
 \affil[2]{\small Department of Mathematics, Alex Ekwueme Federal University, Ndufu-Alike, Nigeria}

\providecommand{\keywords}[1]{\textbf{\textit{Keywords:}} #1}
\date{}
\maketitle
\begin{abstract}
We investigate the long-time behaviour of regime-switching stochastic differential equations (SDEs) with time-periodic coefficients, in which a diffusion component is coupled to a discrete switching process whose jump rates depend on the state of the diffusion. Such hybrid dynamics arise, for example, in molecular dynamics, climate science, wireless communication, and biological and artificial neural networks. We obtain two types of results. {\it First}, we establish regularity of the associated Markov evolution. It preserves bounded Lipschitz functions under one-sided Lipschitz and dissipativity conditions alone, and, under a H\"ormander-type condition on the diffusion fields, it is {\it strong Feller}, even for degenerate and state-dependent switching. 
{\it Second}, we prove existence of time-periodic measures under a dissipativity-on-average condition, without any hypoellipticity assumption, and, under the H\"ormander-type condition, their uniqueness and geometric ergodicity, together with ergodicity of the associated invariant measure on the extended state space.
No global Lipschitz condition is imposed on the drift: all results apply to drifts of superlinear growth, such as cubic nonlinearities, provided they are one-sided Lipschitz and dissipative. The conditions are formulated in terms of the coefficients of the SDE and the switching rates, and allow the dynamics in some regimes to be non-dissipative, making our results easy to verify in realistic stochastic modelling scenarios.

\end{abstract}

\section{Introduction}\label{intro}
Let $\fPS$ be a filtered complete probability space, where $\Om=\Om_W\times \Om_{N}$ contains the canonical sample space 
$\Omega_W:=\mathcal{C}_0(\R, \R^{m})$ for the two-sided standard Wiener process $W:=(W_{t})_{t\in\R}$ in $\R^m$, and $\Om_{N}$  is the space of locally finite $\mathbb N_0$-valued (counting) measures on $\R\times E$ that carries the Poisson  jump noise with mark space $E= \mathbb{N}\times[0,\,\infty)$, $\mathbb{N}:=\{1,2,3,\dots\}$, $\mathbb{N}_0:=\{0\}\cup\mathbb{N}$. Next,  let the  probability measure be $\mathbb{P} = \mathbb{P}_W\otimes \mathbb{P}_{N}$, where $\mathbb{P}_W$ is the Wiener measure and $\mathbb{P}_{N}$ is the law of the Poisson random measure $N$ on $\R\times E$.  Finally, let $(\mathcal F_{t,s})_{s\geqslant t}$ be the two-parameter  filtration generated by both the Wiener process and the  Poisson random measure, augmented by the $\mathbb P$-null sets. The two-parameter filtration $(\mathcal F_{t,s})_{s\leqslant t}$ satisfies the usual conditions, and $W$ and $N$ are an $(\mathcal F_{t,s})$-Wiener process and an $(\mathcal F_{t,s})$-Poisson random measure, respectively. 

\smallskip
Consider a right-continuous Markov process $(Z_{t,s})_{s\leqslant t} = \{ (X_{t,s}, \alpha_{t,s}): \,t,s\in \Ic\subseteq\R_{\geqslant 0}, \, s\leqslant t\}$ taking values on the phase space $\Rd\times \mathfrak{F}$, $\mathfrak{F}=1,2,\cdots, \mathcal{N}$ whose evolution rule is given by the following regime-switching stochastic dynamical system
\begin{align}\label{MarkSW}
\begin{cases}\displaystyle \rd X_{t,s} = b(t, X_{t,s}, \alpha_{t,s})\rd t+\sum_{k=1}^m\sigma_k(t, X_{t,s}, \alpha_{t,s})\rd W^k_{t,s},\\
\p\big(\alpha_{t+\kappa,s}=j\,\big|\, \mathcal{F}_t\big) =
\begin{cases}
\gamma_{\alpha_{t,s}j}(X_{t,s}) \kappa + o(\kappa) \quad & \text{if}\; j\neq \alpha_{t,s},\\
1+\tilde{\gamma}_{\alpha_{t,s}}(X_{t,s})\kappa +o(\kappa) & \text{if}\; j=\alpha_{t,s},
\end{cases}\\[.2cm]
X_{s,s} = x\in \Rd, \;\; \alpha_{s,s} =i\in \mathfrak{F},
\end{cases}
\end{align}
where $b$ and $\sigma_k, \,1\leqslant k\leqslant m$ are $d$-dimensional vector fields, and $\rd W^k_{t,s}$ is understood in the sense of infinitesimal $t$-increments of components $W^k_{t,s} := W^k_{t}-W^k_{s}$ of an $m$-dimensional Wiener process  $W:=(W_{t})_{t\in \R}= \{ W^k_{t}: 1\leqslant k\leqslant m, \; t\in \R\}$. The jump process $(\alpha_{t,s})_{s\leqslant t}$ is  right-continuous and $\mathfrak{F}$-valued with the generator $\Gamma(x) = (\gamma_{ij}(x))_{(i,j)\in \,\mathfrak{F}\times \mathfrak{F}}$,  %
 where  $\gamma_{ij}(x), \; x\in \Rd$ is a transition rate from $i$ to $j$, $\kappa>0$, while  $\tilde{\gamma}_i(x)$ is the total transition rate given by $ \tilde{\gamma}_i (x)= -\sum_{j\neq i} \gamma_{ij}(x)$.  Note that the discrete jump process $\alpha_{t,s}$ is, in general, non-Markovian since its transition rates depend on the path~$X_{t,s}(\omega;x,i)$. 
 
 Furthermore, let  $b$ and $\sigma = \{\sigma_k, \,1\leqslant k\leqslant m\}$  in (\ref{MarkSW}) be such that there exists $\tau>0$, where the following holds for all  $s,s+\tau\in \Ic$ and $i\in\mathfrak{F}$:
\begin{align}\label{PeriodVF}%
b(s+\tau, x,i) = b(s,x,i) \quad \text{and}\quad \sigma_k(s+\tau,x,i) = \sigma_k(s,x,i), \quad 1\leqslant k\leqslant m. %
\end{align}
 
\noindent The process solving the hybrid system (\ref{MarkSW}) has the form 
\begin{equation}\label{Z_pr}
Z_{t,s}(\omega,x,i) = \big\{ \big(X_{t,s}(\omega;x,i), \alpha_{t,s}(\omega;x,i)\big): \;t,s\in \Ic\subseteq \R, \; s\leqslant t\big\},
\end{equation}
and it describes a typical stochastic dynamical system consisting of continuous dynamics and discrete random process that is common in contemporary applications as an idealisation of dynamics that rapidly switches between multiple meta-stable regimes.  Applications range from financial mathematics (e.g.,~\cite{Barone}), neural networks (e.g.,~\cite{Pejman12}), climatology (e.g.,~\cite{Tong16}), molecular dynamics (e.g.,~\cite{Schutte04}), wireless communications (e.g.,~\cite{Yin04}), etc. For example:  \vspace{-.2cm}
\btm
\item[(1)] The voltage membrane fluctuation due to stochastic opening and closing of ion channels (e.g.,~\cite{Bressloff17, Bressloff18}) in neural dynamics can be modelled  as hybrid (stochastic) differential equations (\ref{MarkSW}). Here, the discrete states of the ion channels evolve according to a continuous-time random process with voltage-dependent transition rates and, in-between the discrete jumps in the ion channel states, the membrane voltage evolves according to a (stochastic) differential equation that depends on the current state of the ion channels.
\vspace{-.2cm}
\item[(2)] The effective dynamics of fully coupled slow-fast SDEs with metastable fast motions (e.g.,~\cite{Bressloff17, Fredlinbook, Kifer09, Schutte04}) evolves as  (stochastic) differential equations with random switching.
\vspace{-.2cm}
\item[(3)] Models for regime switching in the stock market, which may be considered to have two regimes -- `up' and `down' -- resulting from the state of the underlying economy or the general mood of investors  (e.g.,~\cite{RSitu, Yinb10}) are accurately captured by hybrid SDEs of the type (\ref{MarkSW}).
\etm
Considering the non-autonomous SDE with time-periodic coefficients and  random regime switching (\ref{MarkSW}) is much more appropriate, compared to assuming  constant coefficients,  in applications such atmosphere-ocean and climate science or periodically driven turbulent flows.

In the mathematical modelling of stochastic systems, one often considers the time-asymptotic dynamics that might be confined to certain random sets that are appropriately invariant under the dynamics,  or dynamics that is perturbed away from such invariant sets (e.g., the fluctuation dissipation and the linear response theory \cite{Agarwal72,kubo66,ruel98, ruel98b,sin82,Hairer10,BranUda21,X_chen20,grit08,Leith75,Majda10,DaPrato66,MAG10}).  
For this setup to be valid, one needs to ensure the existence of invariant probability measures supported on the solutions of the underlying stochastic system and to  find a way of constructing them. 
Over the past decade a significant  progress has been made in the study  of certain  non-autonomous random equilibria on which invariant measures are supported in the  random time-periodic setting; these include  random periodic orbits, random quasi-periodic orbits, random almost periodic orbits and random almost automorphic orbits (e.g.,~\cite{Zhao3,  Feng, Chung, Uda, Wan3, Wan1, Wan2, Zhao}). However, the right notion of ergodicity (uniqueness of the invariant measure) corresponding to such random equilibria is still elusive. Recently, Feng and Zhao~\cite{Zhao2} explored the notion of ergodicity of periodic measures via the Krylov--Bogolyubov procedure as a variant of Poincar\'e--Bendixson theorem. Those results relied on weak dissipativity of the underlying stochastic flow map considered in the skew-product bundle associated with the extended (space-time) state space. 

Ergodicity of diffusions with random switching has been studied extensively in the autonomous setting. For constant switching rates and linear dynamics in each regime, invariant measures, moments and tail behaviour are well understood \cite{Bardet10, deSaporta05}. State-dependent rates that are bounded and Lipschitz can be handled by coupling arguments \cite{Hairer15, Shao14}, which yield exponential ergodicity in total variation or in Wasserstein distances, and Tong and Majda \cite{Tong16} developed a framework that allows unbounded, non-Lipschitz rates controlled by a Lyapunov function. All of these works concern time-homogeneous dynamics. To the best of our knowledge, the ergodicity of time-periodic measures for hybrid SDEs with state-dependent switching has not been addressed, and the strong Feller property for state-dependent switching has only been considered under non-degenerate noise.

One of the main goals  of the present paper is to study the ergodicity of time-periodic probability measures generated by SDEs with random regime switching. Given the wide range of applications in which the hybrid stochastic dynamical systems with random regime switching arise, it is very important to have specific sufficient conditions for ergodicity of its periodic measures. In the present non-autonomous, time-periodic setup, the lack of stationarity poses additional challenges when dealing with ergodicity of time-periodic measures. The main issue which prevents one from using the `classical' methods for  proving ergodicity (e.g., \cite{Hasm80}) in the random time-periodic setup emanate from the fact that the probability measures are defined on the skew-product fibre bundle (e.g.,~\cite{sin82}) in the space of measures on extended state space, and that they are not mixing in this setup. Here, this complication is overcome by employing an extension of the classical Krylov-Bogolyubov procedure (see, e.g.,~\cite{Arnold}) which allows one to deal with ergodicity on a minimal Poincar\'e section, 
and linking these results via continuous time Markov  evolution induced by the hybrid regime-switching SDE dynamics on the space of skew-product probability measures.

Our strategy is to apply Harris' theorem to the period (Poincar\'e) map of the hybrid dynamics. This requires two ingredients: a minorisation condition on compact sets, which we derive from the hypoellipticity of the diffusion in a single fixed regime combined with the irreducibility induced by the switching, and a Lyapunov (drift) condition, which we derive using the theory of M-matrices under the assumption that the given hybrid SDE with time-periodic coefficients and random regime switching is {\it weakly dissipative on average} (i.e., averaged over all jump states of the hybrid SDE). Existence of time-periodic measures requires only the Lyapunov condition and the Feller property, and holds without any hypoellipticity assumption. Separately, we prove the strong Feller property of the Markov evolution of the hybrid system under a H\"ormander-type condition, using Malliavin calculus with the switching path frozen. This result is not needed for the proof of ergodicity, but it is of independent interest for hybrid systems with state-dependent switching and degenerate noise, it provides an alternative route to uniqueness, and the gradient estimates behind it are the starting point for the linear response theory discussed in \S\ref{s_concl}.
 It turns out that the  weak dissipativity on average involves conditions on both the coefficients of the SDE and on the switching rates. This is one of the major differences between ergodicity of time-periodic measures for the `standard' SDEs with time-periodic coefficients studied in \cite{BranUda21, Zhao2}, since the random-switching SDEs can be weakly dissipative on average even if the SDE dynamics in some of the regimes  are not dissipative.  %
 It is worth noting that our approach and the proof of ergodicity of the relevant time-periodic invariant measures associated with (\ref{MarkSW}) deals with  the case when the state-dependent transition (jump) rates 
 are bounded and globally Lipschitz. 

\smallskip
\noindent Our main results are the following.
\btm
\item[(a)] The Markov evolution of (\ref{MarkSW}) maps bounded Lipschitz functions to bounded Lipschitz functions under one-sided Lipschitz and dissipativity conditions alone, which allow drifts of superlinear growth (Corollary \ref{LipFeller}).
\item[(b)] Under a H\"ormander-type bracket condition on the diffusion fields in every regime, the Markov evolution is strong Feller (Proposition \ref{Strong Feller}); by localisation, this extends to dissipative drifts of superlinear growth (Proposition \ref{SFloc}).
\item[(c)] Under dissipativity on average, time-periodic measures exist, without any hypoellipticity assumption (Proposition \ref{Exist}).
\item[(d)] If, in addition, the bracket condition holds in a single regime, the time-periodic measure is unique and attracts all initial distributions geometrically fast, and the associated invariant measure of the lifted dynamics is ergodic (Theorem \ref{MainThm}).
\etm
\noindent These results also provide the groundwork for a linear response theory for hybrid stochastic systems, extending \cite{BranUda21} beyond standard diffusions; see \S\ref{s_concl}.

Our results are closest in spirit to those of Tong and Majda \cite{Tong16}, and the main differences are as follows. Their dynamics is autonomous and their rates may be unbounded, whereas ours are bounded; on the other hand, our coefficients are time-periodic, so that the relevant objects are time-periodic measures and the period map. They construct Lyapunov functions through Perron--Frobenius arguments and multiscale averaging of the rates, while our dissipativity-on-average condition is of M-matrix type. Both works require hypoellipticity in a single regime only, but of different forms: \cite{Tong16} uses a parabolic H\"ormander condition together with a reachability assumption, while we use a bracket condition on the diffusion fields alone, which is better suited to time-periodic coefficients and switching and makes a reachability assumption unnecessary. Technically, \cite{Tong16} conditions on the Brownian path and treats the process as a random piecewise-deterministic Markov process, whereas we freeze the switching path and use Malliavin calculus. Finally, \cite{Tong16} does not address the strong Feller property or gradient estimates. A detailed comparison is given in Remark \ref{RemTong}.

The remainder of this paper is organised as follows. In \S\ref{s_notation} we introduce the notation and the standing assumptions. \S\ref{s_props} establishes the basic properties of the hybrid system (\ref{MarkSW}): existence and uniqueness of solutions, the auxiliary system with a Markov switching process (\S\ref{Auxy}), and the lifted process on the extended state space. In \S\ref{s_tpm} we show that evolution systems of time-periodic probability measures for (\ref{MarkSW}) are in one-to-one correspondence with invariant probability measures of the lifted dynamics. \S\ref{StFeller} establishes regularity properties of the Markov evolution: preservation of bounded Lipschitz functions (Corollary \ref{LipFeller}), which requires no hypoellipticity, and the strong Feller property (Proposition \ref{Strong Feller}), proved using Malliavin calculus with the switching path frozen; \S\ref{ss_local} extends the latter to drifts of superlinear growth by localisation. The strong Feller property is of independent interest and is not used in the proof of the main theorem. The main results are in \S\ref{ergo_sec}: existence of time-periodic measures under the Lyapunov condition alone (Proposition \ref{Exist}) and, after establishing irreducibility, minorisation on compact sets and a drift condition, uniqueness and geometric ergodicity of the time-periodic measures (Theorem \ref{MainThm}). \S\ref{s_concl} concludes and outlines further work. The Malliavin calculus estimates for the auxiliary hybrid system are collected in Appendix \ref{DerWsp}.

\section{Notation and Assumptions} \label{s_notation}

Let $(\mathbb{M}, \rho)$ be a locally compact separable metric space 
and denote by $\mathfrak{B}_b(\mathbb{M})$ the set of all bounded Borel measurable functions $\varphi: \mathbb{M}\rightarrow \R$ equipped with the supremum norm $\displaystyle \|\varphi\|_{\infty} = \sup\big\{|\varphi(x)|: x\in \mathbb{M}\big\}$.

\smallskip
$\bullet$  Let $\mathcal{C}_b(\mathbb{M})$ denote the set of all continuous and bounded functions $\varphi:\mathbb{M} \rightarrow \R,$ equiped with the supremum norm.

\smallskip
$\bullet$   We denote as $\text{Lip}_b(\mathbb{M})$ the set of all bounded Lipschitz-continuous functions $\varphi : \mathbb{M} \rightarrow \R$ equiped with the norm $\|\varphi\|_{\textsc{bl}}$ defined by 
\begin{align*}
\|\varphi \|_{\textsc{bl}} = \max\{\|\varphi\|_{\infty}, \|\varphi\|_{\textsc{l}}\}, \qquad \|\varphi\|_{\textsc{l}} = \sup\left\{ \frac{|\varphi(x)-\varphi(y)|}{ \rho(x,y)}: x\neq y \right\}.
\end{align*}

$\bullet$  We denote by $\mathcal{C}\big([s,s+\tau];\Rd\big)$ the space of continuous functions on the interval $[s, s+\tau]$ with values in $\Rd$, and we denote by $\mathcal{W}\big([s, s+\tau]; \mathfrak{F}\big)$ as the space of right-continuous functions on $[s, s+\tau]$ with values in~$\mathfrak{F}$.

\smallskip
$\bullet$   We denote by $\mathcal{C}_{b,\tau}\big([0, \tau]\times\Rd\big)$ the space of bounded continuous functions on that are $\tau$-periodic in the first argument; i.e., $\mathcal{C}_{b,\tau}\big([0, \tau]\times\Rd\big) := \left\{ \varphi\in \mathcal{C}_b\big([0, \tau]\times\Rd\big): \;\varphi(0,\,\cdot\,) = \varphi(\tau,\,\cdot\,)\right\}$.

 \smallskip
$\bullet$  For $l, n\in \N,$ we denote by $\mathcal{C}^{\hspace{.03cm}l,n}\big(\R\times \Rd; \R^D\big), \; D\in\N,\; D\geqslant 1$ the family of all $\R^D$-valued functions $f(t,x)$ which are $l$-times continuously differentiable in $t$ and $n$-times continuously differentiable in $x$.~The $n$-th derivative tensor of $f$ with respect to $x$ is denoted by $D_x^nf(t,x)$. 

\smallskip
$\bullet$  The Sobolev space  $\mathbb{D}^{\hspace{.02cm}k,\hspace{.02cm}p}$ contains a subset of those functions in $L^p$ whose weak derivatives up to order $k$ are also in $L^p$.  

\smallskip
$\bullet$  Let  $|\cdot|$ be the Euclidean norm on $\Rd$ and consider the metric on $\Rd\times \mathfrak{F}$ given by  
$$\|(x,i)-(x,j)\| = |x-y|+\text{d}_\mathfrak{F}(i,j) \quad \textrm{for}\quad x,y\in \Rd,\;\; i,j\in \mathfrak{F},$$ where 
\begin{align*}
\text{d}_\mathfrak{F}(i,j) = \begin{cases} 1 \quad & i\neq j,\\
0 & i=j.
\end{cases}
\end{align*}

\begin{Assum}\label{Trate} Let $\mathfrak{F}= \{1,2,\cdots, \mathcal{N}\}.$ 
Let $\Rd\ni x\mapsto \Gamma(x) = \big(\gamma_{ij}(x)\big)_{i,j\in \mathfrak{F}}$ be a state-dependent transition matrix satisfying the following assumptions:
\btm
\item[(i)]  $\gamma_{ij}(x)> 0$ for each $i,j\in \mathfrak{F}$ and  $x\in \Rd,$
\item[(ii)] $x\mapsto \Gamma(x)$ is bounded  and Lipschitz continuous in the sense that \begin{align}\label{Bdd}
 \bar{\gamma}:= \sup_{x\in \Rd}\sup_{i\in \mathfrak{F}}\sum_{j\in \mathfrak{F}}\gamma_{ij}(x)<\infty,
 \end{align}
  and there exists $L_{\gamma}>0$ such that 
\begin{align}\label{LipsJ}
|\gamma_{ij}(x)-\gamma_{ij}(y)|\leqslant L_{\gamma}|x-y|,
\end{align}
for all $x,y\in \Rd$ and $i\neq j\in \mathfrak{F}.$
\etm
\end{Assum}
\bigskip

\noindent The above conditions ensure that the switching process $(\alpha_{t,s})_{s\leqslant t}$ does not jump too rapidly. 
\bigskip

\newcommand{\LF}{\mathcal{L}} 

\begin{Assum}\label{DRg} Let $\Ic\subseteq \R_{\geqslant 0}$, $b: \Ic\times\Rd\times \mathfrak{F}\rightarrow \Rd$ and $\sigma:\Ic\times\Rd\times \mathfrak{F}\rightarrow \R^{d\times m} $ be Borel-measurable functions satisfying the following assumptions:

\medskip
\noindent (i) There exist $L_b^i, L_\sigma^i\in \mathcal{C}(\Ic;\R)$  for each $i\in \mathfrak{F}$ such that for $t\in \Ic$
\begin{align}\label{Dissp}
\langle b(t,x,i)-b(t,y,i), x-y\rangle \leqslant L_b^i(t)| x-y|^2, \qquad \| \sigma(t,x,i)-\sigma(t,y,i)\|^2_{\textsc{hs}}\leqslant L_\sigma^i(t)|x-y|^2.
\end{align}

\medskip
\noindent (ii) There exist continuous $\tau$-periodic functions $\eta^i:\R\rightarrow\R$ (of either sign) and $C^i: \R\rightarrow \R_{\geqslant 0}$ for each $i\in \mathfrak{F}$  and a constant $\varepsilon\in(0,2]$ such that for  $t\in \Ic$
\begin{align}\label{Reg}
\langle b(t,x,i), x\rangle \leqslant -\eta^i(t)|x|^2 +C^i(t), \qquad \| \sigma(t,x,i)\|^2_{\textsc{hs}}\leqslant L_\sigma^i(t) |x|^{2-\varepsilon},
\end{align}
where $\| \cdot\|_{\textsc{hs}}$ is the Hilbert--Schmidt norm (or the Frobenius norm) defined by $\| A\|^2_{\textsc{hs}} = {\rm Trace}(AA^T)$ with  $A^T$ denoting the transpose of the matrix $A$. The functions $L^i_\sigma$ in (\ref{Reg}) are also assumed to be continuous and $\tau$-periodic. Since $\eta^i$ may be negative, individual regimes need not be dissipative; dissipativity is only required on average over the regimes, see Assumption \ref{LyapA} and Remark \ref{LyapRem}.

\end{Assum}
\bigskip

\noindent Furthermore, we impose regularity conditions on the coefficients $b$ and $\sigma = (\sigma_k)_{k=1}^m$ of (\ref{MarkSW}):
\btm
\item[({\bf $H_n$})]  For a fixed integer $n\geqslant 1$ and $i \in \mathfrak{F}$ let $b(\,\cdot\,,\,\cdot\,,i), \,\sigma_k(\,\cdot\,,\,\cdot\,,i) \in \mathcal{C}^{1,n}(\Ic\times\Rd;\Rd),\; 1\leqslant k\leqslant m$ and their partial derivatives up to order $n$ with respect to the second component are bounded on $\Ic\times \Rd$. 
\item[({\bf $H_{\infty}$})] For any $n\geqslant 1$ and $i\in \mathfrak{F}$ let  $b(\,\cdot\,,\,\cdot\,,i)$, $\sigma_k(\,\cdot\,,\,\cdot\,,i), \; 1\leqslant k\leqslant m$ belong to $\mathcal{C}^{1,n}(\Ic\times\Rd; \R^{d})$, and their partial derivatives up to order $n$ with respect to the second component are bounded on $\Ic\times \Rd$. 
\etm

 Finally, we shall impose the following non-degeneracy conditions (H\"ormander--Lie bracket conditions) that are crucial in establishing the strong Feller property of the Markov evolution associated with hybrid stochastic equation (\ref{MarkSW}):
 \begin{Assum}\label{Homa}\rm
Assume that ({\bf $H_{\infty}$}) holds and suppose that the following hold:
\btm
\item[(i)] %
 There exist constants $M\in \N$  and $C = C_M>0$ such that 
\begin{align}\label{Hom2}
\inf_{t\in \Ic}\sum_{\ell=0}^{M}\sum_{V\in \Sigma_{\ell}}\langle y, V(t,x,i)\rangle^2\geqslant C,
\end{align}
for all $x\in \Rd, \; i\in \mathfrak{F}$ and $y\in \Scd :=\{v\in \Rd: |v|=1\},$ where, $\Sigma_0 = \{\sigma_{k}: 1\leqslant k\leqslant m\},\;\; \Sigma_{\ell+1}=\{[\sigma_{k}, V]: 1\leqslant k\leqslant m,\; V\in \Sigma_{\ell}\}$, and $[F, G]$ is the Lie bracket between the vector fields $F$ and $G$ defined by 
\begin{align*}
 [F,G](t,x):= D_xG(t,x)F(t,x)-D_xF(t,x)G(t,x).
\end{align*}
\item[(ii)] For every multindex $\beta$ and $\tau>0,$ there exists a constant $C>0$ such that 
\begin{align}\label{Hom3}
\left\vert \partial_tD_x^\beta\sigma_k(t,x,i)\right\vert \leqslant C, \quad (t,x,i)\in \Ic\times\Rd\times \mathfrak{F},  \quad 1\leqslant k\leqslant m.
\end{align}
\etm
\end{Assum}

 \bigskip
\noindent Throughout this paper $C$ is a generic constant which may depend on the time interval $\Ic$, the exponent $p>1$, the initial point $x\in \Rd$ or a fixed element $\eta$ of the Hilbert space $\mathcal{H}= L^2\big(\Ic;\R^m\big).$

\begin{rem}\rm \mbox{}
\begin{itemize}
\item[(i)] We say that Assumption \ref{Homa} {\it holds for the regime} $i\in\mathfrak{F}$ if ({\bf $H_\infty$}), (\ref{Hom2}) and (\ref{Hom3}) hold for this fixed~$i$. 

\item[(ii)] The strong Feller results of \S\ref{StFeller} use Assumption \ref{Homa} in every regime, whereas the ergodicity result, Theorem \ref{MainThm}, only requires it in a single regime $i_*$ (see Remark \ref{RemMain}(d)).

\item[(iii)] The global bounds on the $x$-derivatives in ({\bf $H_n$}) and ({\bf $H_\infty$}) force the drift $b$ to grow at most
linearly. They are used for the Malliavin estimates in Appendix \ref{DerWsp}; drifts of superlinear growth that are
dissipative in the sense of (\ref{Dissp})--(\ref{Reg}), such as $b(t,x,i)=-|x|^2x+\dots$, are treated by localisation in
\S\ref{ss_local}.
\end{itemize}
\end{rem}

\bigskip

\section{Properties of the hybrid stochastic dynamical system (\ref{MarkSW})}\label{s_props}
It is well known (e.g., \cite{Skorohod, Yinb10}) that the evolution of the discrete process $(\alpha_{t,s})_{s\leqslant t}$ in (\ref{MarkSW}) can be described via the stochastic integral with respect to a Poisson random measure (cf Skorohod's representation). Indeed, for each $x\in \Rd$, one constructs a family of intervals $\{\Delta_{ij}(x): i,j\in \mathfrak{F}\}$ of the real line in the following way, where $q_i(x):=\sum_{j\neq i}\gamma_{ij}(x)=-\tilde\gamma_i(x)\geqslant0$ denotes the total jump rate out of regime $i$:
\begin{align*}
\Delta_{12}(x) &= [0, \gamma_{12}(x)),\\
\Delta_{13}(x)& = [\gamma_{12}(x), \gamma_{12}(x)+\gamma_{13}(x)),\\
\Delta_{14}(x)&=[  \gamma_{12}(x)+\gamma_{13}(x),  \gamma_{12}(x)+\gamma_{13}(x)+\gamma_{14}(x)),\\
\vdots&\\
\Delta_{21}(x)& = [q_1(x), q_1(x)+\gamma_{21}(x)),\\
\Delta_{23}(x)&= [q_1(x)+\gamma_{21}(x), q_1(x)+\gamma_{21}(x)+\gamma_{23}(x)),\\
\vdots &\\
\Delta_{31}(x) &= [q_1(x)+q_2(x), q_1(x)+q_2(x)+\gamma_{31}(x)),\\
\vdots
\end{align*}
 It follows, in general, that 
\begin{align*}
\Delta_{ij}(x) = \bigg[\, \sum_{i^{\prime}=1}^{i-1}\sum_{\underset{j^{\prime}\neq i^{\prime}}{j^{\prime}=1}}\gamma_{i^{\prime}j^{\prime}}(x)+ \sum_{\underset{j^{\prime}\neq i}{j^{\prime}=1}}^{j-1}\gamma_{ij^{\prime}}(x),\;\; \sum_{i^{\prime}=1}^{i-1}\sum_{\underset{j^{\prime}\neq i^{\prime}}{j^{\prime}=1}}\gamma_{i^{\prime}j^{\prime}}(x)+ \sum_{\underset{j^{\prime}\neq i}{j^{\prime}=1}}^{j}\gamma_{ij^{\prime}}(x)\bigg), 
\end{align*}
where  we use the convention that $\Delta_{ii}(x)=\emptyset$ and $\Delta_{ij}(x) =\emptyset$ if $\gamma_{ij}(x)=0$ for some $i\neq j$. We see that $\Delta_{ij}(x)$ is a consecutive (w.r.t.~lexicographic ordering in $\mathfrak{F}\times \mathfrak{F}$), left-closed and right-open interval of the real line, each having equal length $\gamma_{ij}(x)$. 

\smallskip
Next,   let 
\begin{equation}\label{OM2}
\Om_{N} = \left\{\om_{N}= \displaystyle \sum_{i=1}^n \delta_{t_i,\zeta_i};\; n\in \N_0\cup\{\infty\},\; (t_i, \zeta_i)\in \R\times E\right\}, \qquad E = [0,\,\infty),
\end{equation}
and  consider a random Poisson probability measure $N(\om_N)$ with mark space $E$ and intensity $dtd\zeta$
such that $N(\omega_N)(A) = \om_{N}(A)$, $A\in \mathcal{B}(\R\times E)$.
Then, as in \S\ref{intro},  we consider a filtered complete probability space $\fPS$, where $\Om=\Om_W\times \Om_{N}$ contains  $\Omega_W:=\mathcal{C}_0(\R, \R^{m})$ that carries  the standard two-sided Wiener process $W=(W_{t})_{t\in \R}$ in $\R^m$, and $\Om_{N}$  carries  the Poisson  jump noise. Similarly,  the  probability measure $\mathbb{P}$ is given by $\mathbb{P} = \mathbb{P}_W\otimes \mathbb{P}_{N}$, where $\mathbb{P}_W$ is the Wiener measure and $\mathbb{P}_{N}$ is the law of the Poisson random measure.  The two-parameter filtration $(\mathcal F_{t,s})_{s\leqslant  t}$ generated by both the Wiener process and the  Poisson random measure, augmented by the $\mathbb P$-null sets, satisfies the usual conditions, and $W$ and $N$ are an $(\mathcal F_{t,s})$-Wiener process and an $(\mathcal F_{t,s})$-Poisson random measure, respectively.
 Then, we can re-write equation (\ref{MarkSW}) in the following form (e.g., \cite{Yinb10})
\begin{align}\label{AMarkSW}
\begin{cases} \displaystyle \rd X_{t,s}=  b(t, X_{t,s}, \alpha_{t,s})\rd t+\sum_{k=1}^m\sigma_k(t, X_{t,s}, \alpha_{t,s})\rd W^k_{t,s},\\[.6cm]
\displaystyle\rd \alpha_{t,s} =\int_Eh(X_{t,s}, \alpha_{t_{-},s},\zeta)N\big(\rd t,d\zeta\big),\\[.5cm]
X_{s,s}= x\in \Rd, \quad \alpha_{s,s} = i\in \mathfrak{F},
\end{cases}
\end{align}
where $W^k_{t,s}:=W^k_t-W^k_s$,  
the  function $h: \Rd\times \mathfrak{F}\times E\rightarrow \R$ is given by %
\begin{align}\label{PPs}
h(x,i,\zeta)= \sum_{j\in \mathfrak{F}}(j-i)\I_{\{\zeta\in \Delta_{ij}(x)\}}.
\end{align}

\medskip
\subsection{Existence of solutions of the hybrid systems (\ref{MarkSW}) and (\ref{AMarkSW})}
\newcommand{\YT}{\mathcal{Y}}
\begin{definition}[Stochastic flow of random maps] Let $\mathcal{Y}$ be a topological space and assume that  $\phi_{t,s}(\om, z)\in \YT$, where $s,t \in \Ic\subseteq \R,\; z\in \YT$ is a random field on a complete probability space $(\Om, \F, \p).$ The two parameter family $\{\phi_{t,s}(\,\cdot\,, \,\cdot\,): \;t,s \in \Ic\subseteq \R\}$ is called a {\it stochastic flow} of random maps if there exists a null set $\mathcal{N}\subset \Om$ such that for any $\om \notin \Om,$ there exist maps $\{\phi_{t,s}(\om, \,\cdot\,): \;t, s\in \Ic\}$ on $\YT$ satisfying
\btm
\item[{\rm (i)}] $\phi_{t,s}( \om,\, \cdot\,) = \phi_{t,u}( \om, \phi_{u,s}(\om, \,\cdot\,))$ for any $s,t,u\in \Ic,$
\item[{\rm (ii)}] $\phi_{s,s}(\om, \,\cdot\,) = \text{id}_{\,\YT}$ for all $s\in \Ic,$
\item[{\rm (iii)}] $\phi_{t,s}( \om,\,\cdot\,): \,\YT\rightarrow \YT$ is measurable for any $t,s\in \Ic.$
\etm
\end{definition}

\begin{prop}[Existence of solutions] \label{solns_sys_alpha} Given Assumptions \ref{Trate} and \ref{DRg},  the hybrid SDE (\ref{AMarkSW}) admits a unique strong solution $Z_{t,s} = (X_{t,s},\alpha_{t,s})_{s\leqslant t}$ in the form (\ref{Z_pr}) such that for any $p\geqslant 2$ 
\begin{equation}
\displaystyle \E\Big[\sup_{t\in \Ic}\big|Z_{t,s}(\,\cdot\,, x,i)\big|^p\Big]\leqslant K,
\end{equation}
 where $K$ is a positive constant depending only on $p$, $(x,i)$ and the time interval $\Ic$. Moreover, there exists a modification of the system of solutions $\{Z_{t,s}(\,\cdot\,; x,i)\}_{x\in \Rd,i\in \mathfrak{F}}$ of (\ref{MarkSW}) so that it generates a forward stochastic flow of maps   $(\phi_{t,s})_{s\leqslant t}$ via
\begin{equation}\label{Z_pr_phi}
\phi_{t,s}(\omega,x,i) = \big\{ \big(X_{t,s}(\omega;x,i), \alpha_{t,s}(\omega;x,i)\big): \;t,s\in \Ic\subseteq \R_{\geqslant 0}, \; t\geqslant s\big\}.
\end{equation}
 \end{prop}
 \noindent {\it Proof.} Given Assumption \ref{Trate}, the function $h$ defined in (\ref{PPs}) is bounded and Lipschitz-continuous in the state variable $x\in \Rd$. Therefore, under the Assumptions \ref{Trate} and \ref{DRg}, the standard arguments (e.g., \cite{RSitu, Skorohod,Kunita}) can be used to show the existence of strong solutions.

 \subsubsection{Markov evolutions} Given the non-homogeneous Markov process represented by the forward stochastic flow $(\phi_{t,s}(\om,\cdot))_{s\leqslant t}$ and generated by the solutions of  (\ref{MarkSW}) or (\ref{AMarkSW}), the Markov evolution $(\mathcal{P}_{t,s})_{t\geqslant s}$ generated by the flow  is defined as 
\begin{align}\label{Pevol}
\mathcal{P}_{t,s}\,\varphi(x,i) = \E\big[\varphi\left( \phi_{t,s}(x,i)\right)\big], \quad t\geqslant s, \quad \varphi \in \mathfrak{B}_b(\Rd\times \mathfrak{F}),
\end{align}
where the expectation is with respect to the measure $\mathbb{P}^{\s}_W\otimes\mathbb{P}_N$.  
Throughout the paper, we simplify the notation and set 
$$\E\big[\varphi\left( \phi_{t,s}(x,i)\right)\big]:=
\int \phi_{t,s}(\om;x,i)\mathbb{P}^{\s}_W\otimes\mathbb{P}_N(d\om); \qquad \om\in \Om_W\times\Om_{{N}}.$$

\medskip
\noindent When establishing ergodicity results we will need a result stated in Proposition \ref{per_evol} which needs to be preceded by some preparatory statements:

\begin{definition}[Canonical dynamical system for jump noise $(W,N)$]\label{def:canonical-jump}\rm\mbox{}
\begin{itemize}
  \item[-] Set $\Omega_W:=C_0(\R,\mathbb{R}^m)
        =\{\omega_{\s W}\in C(\R,\mathbb{R}^m):\ \omega_{\s W}(0)=0\}$,
        endowed with the compact-open topology, and its Borel $\sigma$-algebra $\mathcal{F}_W=\mathcal{B}(C_0(\R,\R^m))$.  
        \item[-] Let $\mathbb{P}_W$ be two-sided Wiener measure on $(\Omega_W,\mathcal{F}_W)$ and define a   two-parameter  filtration $(\mathcal{F}^W_{t,s})_{s\leqslant t}$ via
        \begin{equation}
         \mathcal{F}^W_{t,s}:=\sigma(W_u-W_v: \;s\leqslant v\leqslant u\leqslant t).
        \end{equation}
  \item[-] Set $E =[0,\,\infty)$ be the mark space and  let  $\Omega_{N}$ be the space of locally finite counting measures $\mu$ on $\mathbb{R}\times E$, as in (\ref{OM2}), endowed with a $\sigma$-algebra
        \[
          \mathcal{F}_{N}:=\sigma\bigl(\mu\mapsto\mu(A):\ A\in\mathcal{B}(\mathbb{R}\times E)\bigr),
        \]
        and define a two-parameter filtration $(\mathcal{F}^N_{t,s})_{s\leqslant t}$ via   
        \[
        \mathcal{F}^N_{t,s} :=\sigma(N(A): \;A\in \mathcal{B}((s,t]\times E)). 
        \]
         \item[-] Let $\mathbb{P}_N$ be the law of a Poisson random measure $N$ on
        $\mathbb{R}\times E$  with 
        intensity $dtd\zeta$ for $t\in \R$, $\zeta\in E$. 
  \item[-] $\Omega:=\Omega_{\s W}\times\Omega_{N}$, \ $\mathcal{F}:=\mathcal{F}_W\otimes\mathcal{F}_{N}$,
        \ $\mathbb{P}:=\mathbb{P}_W\otimes\mathbb{P}_N$;
  \item[-] For $u\in\mathbb{R}$ define a compound shift map  $\theta_u:=\theta^W_u\times\theta^{\s {N}}_u\colon\Omega\to\Omega$, where
        \begin{equation}\label{th_shift}
          (\theta^W_u\omega_{\s W})(t):=\omega_{\s W}(t+u)-\omega_{\s W}(u),\qquad
          (\theta^{\s{N}}_u\mu)(A):=\mu\bigl(A+(u,0)\bigr),
        \end{equation}
        for $t\in\mathbb{R}$, $\omega_W\in\Omega_W$, $\mu\in\Omega_{N}$ and
        $A\in\mathcal{B}(\mathbb{R}\times E)$.
\end{itemize}
The quadruple $(\Omega,\mathcal{F},\mathbb{P},\theta):=(\Omega,\mathcal{F},\mathbb{P},(\theta_u)_{u\in\mathbb{R}})$ is
called the \emph{canonical dynamical system} of the noise $(W,N)$, where for
$\omega=(\omega_{\s W},\omega_{\s {N}})\in\Omega$,
\begin{align}\label{W_def}
  W_{t,s}(\omega):=&\,\omega_{\s W}(t)-\omega_W(s),\quad s,t\in\mathbb{R},\qquad
  N(\omega):=\omega_{N}.
\end{align}
\end{definition}

\begin{prop}\label{prop:canonical-jump}
Let $(\Omega,\mathcal{F},\mathbb{P},\theta)$ be as in
Definition~\ref{def:canonical-jump}. Then:
\begin{enumerate}
  \item[\rm (i)] $(\Omega,\mathcal{F},\mathbb{P},\theta)$ is a metric dynamical system,
        i.e.,\ the map $\mathbb{R}\times\Omega\to\Omega$,
        $(t,\omega)\mapsto\theta_t\s\omega$, is measurable w.r.t.~$\mathcal{B}(\mathbb{R})\otimes\mathcal{F}$, and
        \[
          \theta_0=\mathrm{id}_\Omega,\qquad
          \theta_{t+s}=\theta_t\circ\theta_s,\qquad
          \mathbb{P}\circ\theta_t^{-1}=\mathbb{P}
          \qquad\text{for all } s,t\in\mathbb{R};
        \]
        moreover, it is mixing, and in particular ergodic.
  \item[\rm (ii)] Under $\mathbb{P}$, $W$ is a two-sided $m$-dimensional Brownian motion,
        $N$ is a Poisson random measure with intensity $dtd\zeta$ $dtd\zeta$ for $t\in \R$, $\zeta\in E$,
        and $W$ and $N$ are independent.
  \item[\rm (iii)] $W$ is a two-parameter perfect helix over $\theta$, and $N$ is $\theta$-equivariant, i.e.
        \[
          W_{t,s}(\om) = W_{t,u}(\om)+W_{u,s}(\om), \quad W_{t,s}(\theta_u\s\omega)=W_{t+u,s+u}(\omega),\qquad
          N(\theta_u\s\omega)(A)=N(\omega)\bigl(A+(u,0)\bigr),
        \]
        for all $u,s,t\in\mathbb{R}$, $\omega\in\Omega$ and
        $A\in\mathcal{B}(\mathbb{R}\times E)$;
\end{enumerate}
\end{prop}
\noindent {\it Proof:} See \cite[Appendix A.3]{Arnold} for an outline or, e.g., \cite{nelson67}. The first identity in (iii) is trivial, namely 
\begin{equation}
W_{t,s}(\om) = \om_{\s W}(t)-\om_{\s W}(s) = \om_{\s W}(t)-\om_{\s W}(u)+\big(\om_{\s W}(u)-\om_{\s W}(s)\big) = W_{t,u}(\om)+W_{u,s}(\om).\notag
\end{equation}
The second identity in (iii) follows from 
\begin{align}
W_{t,s}(\theta_u\,\om) &=  \theta^W_u\om_{\s W}(t)-\theta^W_u\om_{\s W}(s) 
=\om_{\s W}(t+u)-\om_{\s W}(s+u)=W_{t+u,s+u}(\om)
\qquad \forall\; u,s,t\in \R, \notag
\end{align}
where the first and third equalities follow from (\ref{W_def}) and the  second from (\ref{th_shift}). The $\theta$-equivariance of $N$ is trivial given the structure of $(\om_N, \mathcal{F}_N)$. 

\begin{prop}\label{per_evol}\rm
Given Assumptions \ref{Trate}, \ref{DRg} and the time-periodicity (\ref{PeriodVF}) of the coefficients of (\ref{MarkSW}), (\ref{AMarkSW}),   the Markov evolution (\ref{Pevol}) generated by the forward flow of solutions of (\ref{AMarkSW})   satisfies 
\begin{equation}
\mathcal{P}_{t+\tau,s+\tau} = \mathcal{P}_{t,s}, \quad t\geqslant s,
\end{equation}
where $0\leqslant \tau<\infty$ is the time period of the coefficients. 
\end{prop}
\medskip
\noindent {\it Proof.} This follows from time-periodicity of coefficients in (\ref{MarkSW}) and/or (\ref{AMarkSW}), the time-independence of the jump rates, and a path-wise argument based on the uniqueness of strong solutions. Alternatively, one may consider the weak uniqueness and address the problem directly at the level of the transition evolution; for consistency of exposition we consider the first approach below, since we will rely on strong solutions later on.

\smallskip
The process $(X_{t,s},\alpha_{t,s})_{s\leqslant t}$ solving (\ref{MarkSW}) and/or (\ref{AMarkSW}) and generating the flow $(\phi_{t,s})_{s\leqslant t}$ is driven by a Wiener process  $W:=(W_{t,s})_{s\leqslant t}$  and a Poisson random measure  $N$ which is  independent of $W$. If the state at time $s$ is $(x,i)$,  $\zeta\in\Delta_{ij}(x)$ triggers the jump $i\to j$, where $\Delta_{ij}(x)$ is an interval of length $\gamma_{ij}(x)$. 

\smallskip
First,  consider  (\ref{AMarkSW}) 
\begin{align}
d X_{t,s}&=b(t,X_{t,s},\alpha_{t,s})\,dt+{\textstyle \sum_{k=1}^m}\sigma_k(t, X_{t,s}, \alpha_{t,s})\rd W^k_{t,s}(\om),\\[.2cm]
\displaystyle\rd \alpha_{t,s} &=\int_Eh(X_{t,s}, \alpha_{t_{-},s},\zeta)N(\om)\big(\rd t,d\zeta\big),
\end{align}
where the process $(X_{t,s}(\om),\alpha_{t,s})_{s\leqslant t}(\om)$ starts from  $(x,i)$ at $t=s$; these strong solutions exist on $\Ic$ under the given assumptions, as per Proposition (\ref{solns_sys_alpha}). 

Next, consider solutions $(X_{t,s+\tau}(\theta_{-\tau}\om),\alpha_{t,s+\tau}(\theta_{-\tau}\om))_{s+\tau\leqslant t}$ of (\ref{AMarkSW}) with initial condition $(x,i)$ at time $t=s+\tau$ so that  
\begin{align}
d X_{t,s+\tau}&=b(t,X_{t,s+\tau},\alpha_{t,s+\tau})\,dt+{\textstyle \sum_{k=1}^m}\sigma_k(t, X_{t,s}, \alpha_{t,s})\rd W^k_{t,s}(\theta_{-\tau}\om),\label{Xstau}\\[.2cm]
\displaystyle\rd \alpha_{t,s+\tau} &=\int_Eh(X_{t,s+\tau}, \alpha_{t_{-},s+\tau},\zeta)N(\theta_{-\tau}\om)\big(\rd t,d\zeta\big),\label{alph_stau}
\end{align}
Shift the time $t\rightarrow t'+\tau$ in (\ref{Xstau})-(\ref{alph_stau}), $t\geqslant s$ so that 
\begin{align}
d X_{t+\tau,s+\tau}&=b(t+\tau,X_{t+\tau,s+\tau},\alpha_{t+\tau,s+\tau})\,dt\notag\\[.2cm]&\hspace{1cm}+{\textstyle \sum_{k=1}^m}\sigma^k(t+\tau,X_{t+\tau,s+\tau},\alpha_{t+\tau,s+\tau})\,d W^k_{t+\tau,s+\tau}(\theta_{-\tau}\om)\notag\\[.3cm]
&=b(t,X_{t+\tau,s+\tau},\alpha_{t+\tau,s+\tau})\,dt+\notag\\[.2cm]&\hspace{1cm}+{\textstyle \sum_{k=1}^m}\sigma^k(t,X_{t+\tau,s+\tau},\alpha_{t+\tau,s+\tau})\,d W^k_{t,s}(\om),\\[.5cm]
\displaystyle\rd \alpha_{t+\tau,s+\tau} &=\int_Eh(X_{t+\tau,s+\tau}, \alpha_{(t+\tau)_{-},s+\tau},\zeta)N(\theta_{-\tau}\om)\big(\rd t,d\zeta\big) \notag\\[.3cm] &= \int_Eh(X_{t+\tau,s+\tau}, \alpha_{t_{-},s+\tau},\zeta)N(\om)\big(\rd t,d\zeta\big), 
\end{align}
by periodicity of $b$ and $\sigma$, %
 the helix property of $W_{t,s}$, and $\theta$-equivariance of $N$ from Proposition~\ref{prop:canonical-jump}(iii).

\medskip
 Define $(\hat X_{t,s}(\om),\hat \alpha_{t,s}(\om))_{s\leqslant t}$ as 
\[
\hat X_{t,s}(\om)=X_{t+\tau,s+\tau}(\om),\qquad \hat \alpha_{t,s}(\om)=\alpha_{t+\tau,s+\tau}(\om), \quad (\hat X_{s,s}, \hat \alpha_{s,s}) = (x,i).
\]

\noindent Clearly, $(\hat X_{t,s}(\om),\hat\alpha_{t,s}(\om))_{s\leqslant t}$ and $(X_{t,s}(\om),\alpha_{t,s}(\om))_{s\leqslant t}$ start from $(x,i)$ and are driven by the same noise $(W,N)$ with identical  $b$ and $\sigma$.  Therefore, by uniqueness of strong solutions $(\hat X_{t,s}(\om),\hat\alpha_{t,s}(\om))= (X_{t,s}(\om),\alpha_{t,s}(\om))$ implying that they generate the same flow, i.e.,  $\hat \phi_{t,s} = \phi_{t+\tau,s+\tau} = \phi_{t,s}$. Consequently, the Markov evolutions generated by $(\phi_{t+\tau ,s+\tau})_{s\leqslant t}$ and  $( \phi_{t,s})_{s\leqslant t}$ coincide; i.e., ${\mathcal{P}_{t+\tau,s+\tau} = \mathcal{P}_{t,s}}$, as claimed. 
Alternatively, by a weaker argument of  uniqueness in law of (\ref{AMarkSW}) (well-posedness of the martingale problem, or weak uniqueness without enforcing the same noise realisation), $(\hat X_{t,s}(\om),\hat\alpha_{t,s}(\om))_{s\leqslant t}$ has the same law as the process  $(X_{t,s}(\om),\alpha_{t,s}(\om))_{s\leqslant t}$.

\qed

\medskip
\subsection{Auxiliary hybrid  system with a Markov switching process}\label{Auxy}
In this set-up, the transition matrix $(\gamma_{ij}(x))_{i,j\in \mathfrak{F}}$ of the random switching process $(\alpha_{t,s})_{s\leqslant t}$ depends on the state variable $x\in\Rd$,  so that the process $(\alpha_{t,s})_{s\leqslant t}$ by itself need not be  Markov. As a result, proving some properties such as the strong Feller property of $(Z_{t,s})_{s\leqslant t} = (X_{t,s},\alpha_{t,s})_{s\leqslant t}$ directly can be very hard. In order to bypass this difficulty, we shall build an auxilliary Markov process $(\breve{Z}_{t,s})_{s\leqslant t}=(\breve X_{t,s},r_{t,s})_{s\leqslant t}$ such that $(r_{t,s})_{s\leqslant t}$ is a right-continuous Markov chain whose transition matrix is independent of the state variable $x\in\Rd$. At the end, we transfer the properties of $\breve{Z}_{t,s}$ to that of $Z_{t,s}$ through appropriate change of measure on the path space. To this end, we assume that the evolution of $\breve Z_{t,s}$
satisfies the following stochastic differential equation
\begin{align}\label{MarkSWA}
\begin{cases} \displaystyle \rd \breve X_{t,s} = b(t, \breve X_{t,s},r_{t,s})\rd t+\sum_{k=1}^m\sigma_k(t, \breve X_{t,s},r_{t,s})\rd W^k_{t,s}, \;\; t\geqslant s,\\[.5cm]
\p\big(r_{t+\kappa,s}=j\,\big|\, \mathcal{F}_t\big) =\begin{cases} \bar{\gamma}\kappa+o(\kappa) \quad & \text{if}\; j\neq r_{t,s},\\[.0cm]
1-(\mathcal{N}-1)\bar{\gamma} \kappa + o(\kappa) & \text{if}\; j=r_{t,s},
\end{cases}\\[.5cm]
(\breve X_{s,s}, r_{s,s}) = (x,i)\in \Rd\times \mathfrak{F},
\end{cases}
\end{align}
where $\bar{\gamma}$ is defined by (\ref{Bdd}). Following a procedure analogous to that in \S\ref{MarkSW} leads to an equivalent formulation 
\begin{align}\label{RMarkSW}
\begin{cases} \displaystyle \rd \breve X_{t,s}=  b(t, \breve X_{t,s}, \alpha_{t,s})\rd t+\sum_{k=1}^m\sigma_k(t, \breve X_{t,s}, \alpha_{t,s})\rd W^k_{t,s},\\[.6cm]
\displaystyle\rd r_{t,s} =\int_E h( r_{t_{-},s},\zeta)N\big(\rd t,d\zeta\big),\\[.5cm]
\breve X_{s,s}= x\in \Rd, \quad r_{s,s} = i\in \mathfrak{F},
\end{cases}
\end{align}

The auxillary stochastic equation (\ref{RMarkSW}) is an SDE with Markovian switching, since the transition rate of the discrete process $(r_{t,s})_{s\leqslant t}$ is independent of the state variable $x\in \Rd$.
\medskip

Let $P_{s,(x,i)}$ be the law of the Markov process $(Z_{t,s})_{s\leqslant t} = (X_{t,s}, \alpha_{t,s})_{s\leqslant t}$,  
and let  $\breve P_{s,(x,i)}$ be the law of the auxilliary Markov process $(\breve{Z}_{t,s})_{s\leqslant t} = (\breve X_{t,s}, r_{t,s})_{s\leqslant t}$.
It is known (e.g., \cite{Fredlin90, Fredlin93, FuBao08}) that $P_{s,(x,i)}$ is absolutely continuous with respect to $\breve P_{s,(x,i)}$ and that the Radon--Nikodym derivative $\Pi_{t,s}^{x,i}$  is given by 
\begin{align}\label{Radon}
\notag \Pi_{t,s}^{x,i}:=&\frac{\rd P_{s,(x,i)}}{\rd \breve P_{s,(x,i)}} \bigg |_{\mathcal{F}_t} \\[.1cm]
=& \prod_{\ell=1}^{\ell_t}\frac{\gamma_{r_{\kappa_{\ell-1},s}r_{\kappa_\ell,s}}\big(\breve X_{\kappa_\ell,s}\big)}{\bar\gamma}
\;\exp\left(-\int_s^t\big[q_{r_{u,s}}(\breve X_{u,s})-(\mathcal{N}-1)\bar\gamma\big]\,\rd u\right),
\end{align}
where $q_i(x)=\sum_{j\neq i}\gamma_{ij}(x)=-\tilde\gamma_i(x)$ is the total jump rate out of regime $i$ introduced in \S\ref{s_props}, $(\kappa_\ell)_{\ell\in \N}$ is the sequence of jump times of $r$ defined by
\begin{align*}
\kappa_{0} = s, \qquad \kappa_{\ell+1} = \inf\big\{u>\kappa_\ell: r_{u,s}\neq r_{\kappa_\ell,s}\big\},
\end{align*}
and $\ell_t:=\max\{\ell: \kappa_\ell\leqslant t \}$ is the number of jumps of $r$ in $(s,t]$; an empty product equals $1$. The factors $\gamma/\bar\gamma$ and the term $(\mathcal{N}-1)\bar\gamma$ reflect the fact that, in (\ref{MarkSWA}), the reference chain $r$ jumps to each of the other $\mathcal{N}-1$ regimes at the constant rate $\bar\gamma$. Since the jump rate of $r$ out of every regime is $(\mathcal N-1)\bar\gamma$, $\ell_t$ is a Poisson random variable with mean $(\mathcal N-1)\bar\gamma(t-s)$, independent of $W$.

\subsubsection{Markov evolutions for the auxiliary hybrid system}
A procedure analogous to that in Proposition \ref{solns_sys_alpha} leads to the existence of strong solutions of (\ref{MarkSWA}) and the generation of the forward stochastic flow of solutions $\{\breve \phi_{t,s}(\om,\cdot)\}_{s\leqslant t}$. Consequently,  the Markov evolution $(\breve{\mathcal{P}}_{t,s})_{t\geqslant s}$ generated by the flow  is defined as 
\begin{align}\label{Pevol_r}
\breve{\mathcal{P}}_{t,s}\,\varphi(x,i) = \E\big[\varphi\left( \breve{\phi}_{t,s}(x,i)\right)\big], \quad t\geqslant s, \quad \varphi \in \mathfrak{B}_b(\Rd\times \mathfrak{F}),
\end{align}
where the expectation is with respect to the measure $\mathbb{P}^{\s}_W\otimes\mathbb{P}_N$. 

Crucially, in light of (\ref{Radon}), we re-write the Markov evolution $(\mathcal{P}_{t,s})_{t\geqslant s}$  in (\ref{Pevol}) as follows:
\begin{align}\label{Alter}
\mathcal{P}_{t,s}\,\varphi(x,i) = \E\Big[ \varphi\big(\breve \phi_{t,s}(x,i)\big)\Pi_{t,s}^{x,i}\Big],\quad t\geqslant s, \qquad \varphi\in \mathfrak{B}_b(\Rd\times \mathfrak{F}).
\end{align}
\newcommand{\Xt}{\mathbb{M}}
\newcommand{\PT}{\mathcal{P}}

\subsection{The lifted process generated by the hybrid system}

In order to construct the lifted process, we explicitly utilise the assumption of time-periodicity of the coefficients (\ref{PeriodVF}), namely $b, \sigma\in \mathcal{C}_{{\rm b},\tau}\big([0, \tau]\times\Rd\big)$. Then, without loss of generality,  set $t\rightarrow t+s$,  $s\rightarrow s\!\!\mod \tau$, and lift the transformed solution of (\ref{AMarkSW}) to the `cylinder' $[0, \tau]\times \Rd\times \mathfrak{F}$ as follows (see \cite{BranUda21}): 
\begin{align}\label{Phi_t}
\Phi_t(\omega;(s,x,i)) = \big(t+ s\!\!\!\!\mod \tau, \;Z_{t+s,s}( \theta_{-s}\,\om;x,i)\big),
\end{align}
where $\theta_{s}\hspace{.04cm}\om(t)= \om(t+s) - \om(s)$ as in  Definition~\ref{def:canonical-jump}.

\medskip
Then, for $\tilde x:=(s,x)\in [0, \tau]\times \Rd$ the lifted solution $\big(\tilde X_t(\om;\tilde x,i),\tilde \alpha_t(\om;\tilde x,i)\big)=\Phi_t\big(\theta_{s}\s\om;(s,x,i)\big)$ solves the following autonomous SDE with random switching
\begin{align}\label{Lifted}
\begin{cases}\rd \tilde{X}_t = \tilde{b}(\tilde{X}_t, \tilde{\alpha}_t)\rd t+\tilde{\sigma}(\tilde{X}_t, \tilde{\alpha}_t)\rd W_t,\\[.3cm]
\,\rd \tilde{\alpha}_t= \int_{E}\tilde{h}(\tilde{X}_t,\tilde{\alpha}_{t_{-}})N(\rd t,d\zeta),\\[.2cm]
\; \,\tilde{X}_{0} = (s,x)\in [0, \tau]\times\Rd,\quad \tilde{\alpha}_{0} = \alpha_{s,s} =i\in \mathfrak{F},
\end{cases}
\end{align}
 where $\tilde{X}_t=(t+s\!\!\mod\tau, \;X_{t+s,s})$, with $W_t(\om) :=W_{t,0}(\om)= \om(t)$ and for $\tilde x:=(s,x)\in [0, \tau]\times \Rd$ we have 
 \begin{equation}
 \tilde{b}\big(\tilde x,i\big) = \big(1,\; b(s,x,i)\big)^T, \quad \quad  \tilde{\sigma}\big(\tilde x,i\big) = \begin{pmatrix} 0_m \\  \sigma(s,x,i)\end{pmatrix}, \quad \tilde{h}\big(\tilde x,i\big) =h(x,i),
 \end{equation}
 with $0_m = (0,0,\cdots, 0)\in \R^m$. 
 
\subsubsection{Markov evolutions for the lifted hybrid system}
The following two results are obtained by construction and we skip formal proofs:  

\begin{itemize}
\item[(i)] The transition  probability induced by (\ref{Lifted}) on  $[0, \tau]\times \Rd\times \mathfrak{F}$ takes the form
\begin{align}\label{Ptilde}
\tilde{P}(\tilde x,i; t, \T\times A\times B)&=\sum_{j\in B}\p\big(\om: \Phi_t(\om;(s,x,i))\in \T\times A\times\{j\}\big)\notag\\
&=P\big(s,x,i; t+s, A\times B\big)\,\I_{\T}((t+s) \!\!\!\mod \tau)\notag \\[.2cm]
&=P\big(s,x,i; t+s, A\times B\big)\otimes \delta_{(t+s) \!\!\!\mod \tau}, 
\end{align}
for any $\T\in \Bb\big([0, \tau]\big)$, $A\in \Bb\big(\Rd\big)$, $ B\subseteq \mathfrak{F}$.
\item[(ii)] Finally, the Markov evolution generated  by (\ref{Pevol}) in the lifted space becomes a Markov semigroup $(\tilde{\PT}_t)_{t\geqslant 0}$ on $[0, \tau]\times\Rd\times \mathfrak{F}$, for $\tilde{x} := (s,x)\in [0,\tau]\times\Rd$ and $ i\in \mathfrak{F}$, and it is given  by 
\begin{align}\label{Plfevol}
\tilde{\PT}_t\,\varphi(\tilde{x},i) &= \E\Big[\varphi(\Phi_t(\tilde{x},i))\Big]\notag \\[.2cm]
&= \sum_{j\in \mathfrak{F}}\,\int_{[0, \tau]\times\Rd}\varphi(\tilde{y},j)\tilde{P}\big(\tilde{x},i; t,d\tilde{y}\,\#(dj)\big), \quad \varphi(\,\cdot\,,i)\in \mathcal{C}_{{\rm b},\tau}\big([0, \tau]\times\Rd\big), 
\end{align}
where $\#$ is a counting measure, $\mathcal{C}_{{\rm b},\tau}\big([0, \tau]\times\Rd\big) := \left\{ \varphi\in \mathcal{C}_{\rm b}\big([0, \tau]\times\Rd\big): \;\varphi(0,\,\cdot\,) = \varphi(\tau,\,\cdot\,)\right\}$.
\end{itemize}

\section{Evolution system of time-periodic measures generated by the hybrid stochastic dynamical system and its invariant measure}\label{s_tpm}

The existence of time-periodic measures for the hybrid stochastic system (\ref{MarkSW}) was proved in~\cite{Uda23} by constructing them directly from random periodic paths of the hybrid SDE. That construction is pathwise: random periodic paths are obtained as pull-back limits of the stochastic flow, which requires the flow to contract along sample paths, and it yields existence but says nothing about uniqueness or ergodicity. Here we work instead at the level of the Markov evolution $(\mathcal{P}_{t,s})_{t\geqslant s}$ and its dual action on probability measures, for three reasons. First, the dissipativity needed is only {\it on average} over the regimes (Assumption \ref{LyapA}): the dynamics in some regimes may be non-dissipative, in which case pathwise contraction fails but a Lyapunov function for the hybrid generator still exists. Second, existence and uniqueness are then obtained by one set of tools: existence follows from the Lyapunov bound (Proposition \ref{Tight}) and the Feller property of Corollary \ref{LipFeller} by a Krylov--Bogolyubov argument (Proposition \ref{Exist}), which requires no hypoellipticity, while uniqueness and geometric ergodicity follow from Harris' theorem applied to the period map (Theorem \ref{MainThm}); the strong Feller property of Proposition \ref{Strong Feller} provides an alternative route to uniqueness. Third, the regularity estimates of \S\ref{StFeller} are formulated for the Markov evolution, and they are exactly what is needed to study the response of time-periodic measures to perturbations of the coefficients and of the switching rates (see \S\ref{s_concl}); the measure-theoretic framework developed here is therefore the natural setting for linear response.

The non-autonomous dynamics has no invariant measure in the usual sense, and the appropriate notion of ergodicity is obtained by lifting the dynamics to the cylinder $[0,\tau]\times\Rd\times\mathfrak{F}$, where it becomes autonomous \cite{Zhao2}. In this section we show that there is a one-to-one correspondence between evolution systems of time-periodic probability measures of the hybrid SDE (\ref{MarkSW}) and invariant probability measures of the lifted dynamics (\ref{Lifted}). In \S\ref{ergo_sec} we then prove existence, uniqueness and ergodicity of these measures.

\newcommand{\XT}{\mathcal{X}}
\begin{definition}[Time-periodic measure \cite{Zhao2}]\label{Pmeasure}\rm
Let $\mu_t$ be a probability measure induced by the stochastic flow $(Z_{t,s}(\,\cdot\,; x,i))_{s\leqslant t}$ of solutions of  the hybrid SDE (\ref{AMarkSW}) on the phase space $\Rd\times \mathfrak{F}$. Let $(\mathcal{P}_{t,s})_{t\geqslant s}$ be a Markov evolution generated by the flow $(\phi_{t,s})_{s\leqslant t}$ of solutions $Z_{t,s}$, and  denote by $\mathcal{P}_{t,s}^*$ the $L^1(\mu_t)$ dual of $\mathcal{P}_{t,s}$. A probability measure $\mu_t\in \mathcal{P}(\Rd\times \mathfrak{F})$  is a called a {\it time-periodic measure} of period $\tau$  
if for $A\in \Bb(\Rd\times \mathfrak{F})$ we have
\begin{align}\label{4.1}
\begin{cases}
\mu_{s+\tau} = \mu_s \quad \text{and}\\[.2cm]
\displaystyle \mu_{s+u}(A) 
= (\PT_{s+ u,s}^*\,\mu_s)(A), \quad s\in \R, \quad u\in \Rp.
\end{cases}
\end{align} 
It is called a time-periodic measure with minimal period $\tau$ if $\tau>0$ is the smallest number such that~\ref{4.1} holds.

\medskip

\begin{prop}\label{RanpSEM}\rm
Let $(Z_{t,s}(\,\cdot\,; x,i))_{s\leqslant t}$ be the forward stochastic flow 
generated by the hybrid SDE (\ref{AMarkSW}) with time-periodic coefficients $b,\,\sigma$ of period $\tau>0$. 
Then, for any $t\geqslant s$, $s,t,\in \Ic$ we have
\begin{align}\label{Eq3}
Z_{t+\tau, s+\tau}(\om;x,i) = Z_{t,s}(\theta_\tau\,\om;x,i) \quad \p\text{--a.s.},
\end{align}
where %
$\theta_t$ is Definition \ref{def:canonical-jump}. The same result holds for $(\breve Z_{t,s}(\,\cdot\,; x,i))_{s\leqslant t}$ solving (\ref{RMarkSW}).
\end{prop}
\noindent {\it Proof.} This follows directly from the perfect helix property of $W$ over $\theta$ and the $\theta$-equivariance of~$N$, as in the proof of Proposition \ref{per_evol}.

 \bigskip
 In what follows, in Proposition \ref{P1} we first assume that the hybrid SDE (\ref{AMarkSW}) has an evolution system of time-periodic probability measures and then prove the existence of an invariant probability measure for the lifted SDE (\ref{Lifted}). Conversely, in Proposition \ref{Corresp}  we assume the existence of the invariant probability measure for the lifted SDE (\ref{Lifted}) and then prove the existence of an evolution system of time-periodic probability measures.  %
 Ergodicity of the invariant measure for the hybrid SDE is discussed in \S\ref{ergo_sec}.

\end{definition}
\begin{prop}\label{P1}
Let $(\mu_t)_{t\in \R}$ be an evolution system of time-periodic probability measures on $\Rd\times\mathfrak{F}$ for the Markov evolution $(\mathcal{P}_{t,s})_{t\geqslant s}$  in (\ref{Pevol}) generated by  the hybrid SDE (\ref{MarkSW}) or (\ref{AMarkSW}). Then, the probability measure $\bar{\tilde{\mu}}$ on $\left([0, \tau]\times\Rd\times \mathfrak{F},\; \Bb([0, \tau])\otimes\Bb(\Rd)\times\Bb(\mathfrak{F})\right)$ defined by 
\begin{align}\label{inMea}
\bar{\tilde{\mu}}\big(\rd s \s \rd x \s\#(di)\big) = \frac1\tau\,\mu_{s}\big(\rd x\s \#(di)\big)\,\rd s
\end{align}
is invariant under the dual $(\tilde{\PT}^*_t)_{t\geqslant 0}$ of the Markov semigroup $(\tilde{\PT}_t)_{t\geqslant 0}$ (\ref{Plfevol}) i.e., 
\begin{align}\label{inEqu}
\tilde{\PT}^*_t\bar{\tilde{\mu}} = \bar{\tilde{\mu}} \qquad \forall\;\; t\geqslant 0,
\end{align}
  i.e., $\bar{\tilde\mu}=\frac1\tau\int_0^\tau\delta_s\otimes\mu_s\,\rd s$ (the factor $\frac1\tau$ makes $\bar{\tilde\mu}$ a probability measure).
\end{prop}
\noindent {\it  Proof.} Equation (\ref{inEqu}) implies that for $\varphi(\,\cdot\,,\,\cdot\,,i)\in \mathcal{C}^{\s 0}_{b,\tau}\big([0, \tau]\times\Rd\big),$
\begin{align}\label{inEqua}
\sum_{i\in \mathfrak{F}}\int_{[0,\,\tau]\times\Rd}\tilde{\PT}_t\,\varphi((s,x),i)\bar{\tilde{\mu}}(\rd s \s \rd x \s \#(di)) = \sum_{i\in \mathfrak{F}}\int_{[0,\,\tau]\times\Rd}\varphi((s,x),i)\,\bar{\tilde{\mu}}(\rd s\s\rd x\s \#(di)).  %
\end{align}

\noindent First, note that based on (\ref{Plfevol})  we have for $t\in [0, \tau]$ and $ (x,i)\in \Rd\times \mathfrak{F}$ that 
\begin{align}\label{2.15}
\notag \tilde{\PT}_t\,\varphi\big((s, x),i\big) &= \E\big[ \varphi\big(t+s\!\!\!\!\mod\tau, \;Z_{t+s,s}(\theta_{-s}\s\om;x,i)\big)\big]\\[.2cm]
\notag &= \E\big[ \varphi\big(t+s, \;Z_{t+s,s}(\theta_{-u}\s\om,x,i)\big)\big]\\[.2cm]
&=\PT_{t+s,s}\,\varphi(t+s, \,\cdot\,)(x,i).
\end{align}
Then, since $\bar{\tilde\mu}(\rd s\s\rd x\s\#(di))=\tau^{-1}\rd s\,\mu_s(\rd x\s\#(di))$,
\begin{align*}
\sum_{i\in \mathfrak{F}}\int_{[0,\,\tau]\times\Rd}\tilde{\PT}_t\,\varphi((s,x),i)\,\bar{\tilde{\mu}}(\rd s\s\rd x \s \#(di))
&=\frac1\tau\int_0^{\tau}\sum_{i\in \mathfrak{F}}\int_{\Rd}\PT_{t+s,s}\,\varphi(t+s,\,\cdot\,)(x,i)\,\mu_s(\rd x \s \#(di))\,\rd s\\[.1cm]
&=\frac1\tau\int_0^\tau \sum_{i\in \mathfrak{F}}\int_{\Rd}\varphi(t+s,x,i)\,\mu_{t+s}(\rd x \s \#(di))\,\rd s\\[.1cm]
&=\frac1\tau\int_{0}^\tau \sum_{i\in \mathfrak{F}}\int_{\Rd}\varphi(s,x,i)\,\mu_s(\rd x \s \#(di))\,\rd s\\[.2cm]
&=\sum_{i\in \mathfrak{F}}\int_{[0,\,\tau]\times\Rd}\varphi((s,x),i)\,\bar{\tilde{\mu}}(\rd s\s\rd x \s \#(di)),
\end{align*}
where $\varphi(t+s,\cdot)$ stands for $\varphi((t+s)\bmod\tau,\cdot)$, and the third equality holds because
$s\mapsto\varphi(s\bmod\tau,x,i)$ and $s\mapsto\mu_s$ are $\tau$-periodic.
\qed

\bigskip
\noindent Next, we  prove the converse of Proposition \ref{P1}.
\medskip
\begin{prop}\label{Corresp} Let $\bar{\tilde\mu}$ be an invariant measure for $(\tilde{\PT}^*_t)_{t\geqslant 0}.$ Then, there exists an evolution system of time-periodic measures $(\mu_t)_{t\in \R}$ for $(\PT_{t,s})_{t\geqslant s}$ such that 
\begin{align*}
\bar{\tilde{\mu}}\big(\rd s \s \rd x \s \#(di)\big)=\frac1\tau\,\mu_{s}\big(\rd x \s \#(di)\big)\,\rd s,
\end{align*}
i.e., $\bar{\tilde\mu}=\frac1\tau\int_0^\tau\delta_s\otimes\mu_s\,\rd s$.
\end{prop}
\noindent {\it Proof.} Let $\bar{\tilde{\mu}}$ be an invariant measure for $\tilde{\PT}_t.$ Let $\lambda$ be its time marginal so that 
\begin{align}
\lambda(\Ic)= \bar{\tilde \mu}(\Ic\times\Rd\times \mathfrak{F}), \qquad \Ic\in \Bb([0, \tau]),
\end{align}
and let $(\tilde{\mu}_s)_{s\in [0, \tau]}$ be a disintegration of $\bar{\tilde{\mu}}.$ By disintegration theorem (see, e.g., \cite{Ambrosio_Optim}), $(\tilde \mu_{s})_{s\in [0, \tau]}$ is defined by 
\begin{align}\label{mu_disint}
\sum_{i\in \mathfrak{F}}\int_{[0, \tau]\times \Rd} g\big((s,x),i\big)\bar{\tilde \mu}(\rd s \s\rd x \s \#(di))= \int_0^{\tau}\left[\sum_{i\in \mathfrak{F}}\int_{\Rd} g\big((s,x),i\big)\tilde \mu_s(\rd x \s  \#(di))\right] \lambda(\rd s),
\end{align}
for $g$ bounded and Borel measurable (note that $(\tilde\mu_s)_{s\in [0, \tau]}$ is not uniquely defined but two disintegrations are almost surely equal). 

\medskip
By the assumed invariance of  $\bar{\tilde\mu}$, (\ref{mu_disint}) and (\ref{2.15}), we have
\begin{align}\label{3.3}
\notag \sum_{i\in \mathfrak{F}}\int_{[0, \tau]\times \Rd}\tilde{\PT}_t\,g\big((s,x),i\big)\,\bar{\tilde\mu}(\rd s \s \rd x \s \#(di)) =& \sum_{i\in \mathfrak{F}}\int_{[0, \tau]\times\Rd}g\big((s,x),i\big)\,\bar{\tilde\mu}(\rd s\s \rd x \s \#(di))\\[.3cm]
&\hspace{-2cm}=\int_{0}^{\tau}\left[\sum_{i\in \mathfrak{F}} \int_{\Rd} [\PT_{t+s,s}\,g(t+s,\,\cdot\,)](x,i)\tilde \mu_s(\rd x \s \#(di))\right]\lambda(\rd s)
\end{align}
for any $g(\,\cdot\,,\,\cdot\,, i)\in \mathfrak{B}_b\big([0,\tau]\times\Rd\big)$.  Now, taking 
\begin{align*}
g((s,x),i) = \psi(s), \quad \psi\in \mathfrak{B}_b\big([0, \tau]\big) \quad \text{with}\quad \psi(0) = \psi(\tau),
\end{align*}
in (\ref{3.3}) yields 
\begin{align*}
\int_0^{\tau} \psi(t+s)\lambda(\rd s) = \int_0^{\tau}\psi(s)\lambda(\rd s).
\end{align*}
Thus, $\lambda$ is translation invariant and therefore coincides with the normalised Lebesgue measure on $[0, \tau]$, i.e.~$\lambda(\rd s)=\tau^{-1}\rd s$, since $\lambda$ is a probability measure. We set $\mu_s:=\tilde\mu_s$; in the computations below the common factor $\tau^{-1}$ is omitted from both sides.

\medskip
In order to show that $(\tilde{\mu}_s)_{s\in [0, \tau]}$ satisfy (\ref{4.1}), take 
\begin{align*}
g(s,x,i) = \varphi(x,i)\psi(s), \quad \varphi(\,\cdot\,, i)\in \mathcal{C}_b(\Rd), \; \psi\in\mathcal{C}_b([0, \tau]), \; i\in \mathfrak{F},
\end{align*}
and note from (\ref{3.3}) that 
\begin{align*}
 \sum_{i\in \mathfrak{F}}\int_{[0, \tau]\times \Rd}\tilde{\PT}_t\,g\big((s,x),i\big)\,\bar{\tilde\mu}(\rd s \s\rd x \s \#(di))&= \int_0^{\tau}\left[\sum_{i\in \mathfrak{F}}\int_{\Rd}\PT_{t+s,s}\varphi(x,i)\tilde\mu_s(\rd x \s \#(di))\right]\psi(t+s)\rd s\\[.2cm]
&\hspace{0cm}=\int_0^{\tau}\left[\sum_{i\in \mathfrak{F}}\int_{\Rd}\varphi(x,i)\tilde\mu_{t+s}(\rd x \s \#(di))\right]\psi(t+s)\rd s\\[.2cm]
&\hspace{0cm}=\int_{0}^{\tau}\left[\sum_{i\in \mathfrak{F}}\int_{\Rd}\varphi(x,i)\tilde\mu_{s}(\rd x \s \#(di))\right]\psi(s)\rd s.%
\end{align*}
Given that $\psi$ is arbitrary in $\mathcal{C}_b([0, \tau])$, we have 
\begin{align*}
\sum_{i\in \mathfrak{F}}\int_{\Rd}\PT_{t+s,s}\varphi(x,i)\tilde \mu_{s}(\rd x \s \#(di))=\sum_{i\in \mathfrak{F}}\int_{\Rd}\varphi(x,i)\tilde \mu_{t+s}(\rd x \s \#(di))
\end{align*}
for almost every $s$ (depending on $\varphi$ and $t$). Continuity follows from the continuity of the transition evolution $\PT_{t, s}$ or its dual $\PT_{t,s}^{*}$.

\qed

\medskip

It is now clear that given an invariant probability measure for the Markov semigroup $(\tilde{\mathcal{P}}_t)_{t\geqslant 0},$ there exists a disintegration which is an evolution system of time-periodic probability measures. In fact, this disinegration is characterised by the fact that it is time continuous.

\begin{rem}[Terminology: ergodic time-periodic measures]\rm\label{RemErgTerm}
Ergodicity is a property of {\it invariant} measures, whereas the measures $\mu_t$ of an evolution system of time-periodic
probability measures are not invariant for $(\mathcal{P}_{t,s})_{t\geqslant s}$; they only satisfy
$\mathcal{P}^*_{t,s}\mu_s=\mu_t$ and $\mu_{t+\tau}=\mu_t$. Throughout, we therefore call an evolution system of time-periodic
probability measures $(\mu_t)_{t\in\R}$ {\it ergodic} if the associated lifted measure
$\bar{\tilde\mu}=\frac1\tau\int_0^\tau\delta_u\otimes\mu_u\,\rd u$ of Propositions \ref{P1} and \ref{Corresp} is ergodic for
the lifted semigroup $(\tilde{\mathcal{P}}_t)_{t\geqslant0}$, i.e., if every Borel set
$\Gamma\subseteq[0,\tau]\times\Rd\times\mathfrak{F}$ with $\tilde{\mathcal{P}}_t\I_\Gamma=\I_\Gamma$ $\bar{\tilde\mu}$-a.e.\ for all
$t\geqslant0$ satisfies $\bar{\tilde\mu}(\Gamma)\in\{0,1\}$ (cf.~the approach via the lifted dynamics in \cite{Zhao2}). On the
Poincar\'e section the corresponding invariant objects are the measures $\mu_s$ themselves: each $\mu_s$ is invariant for
the period map $Q_s=P(s,\,\cdot\,;s+\tau,\,\cdot\,)$, see (\ref{PeriodMap}). Under the assumptions of Theorem \ref{MainThm},
$\bar{\tilde\mu}$ is the unique invariant probability measure of $(\tilde{\mathcal{P}}_t)_{t\geqslant0}$ and, for every $s$,
$\mu_s$ is the unique invariant probability measure of $Q_s$; in particular both are ergodic.
\end{rem}

\section{Strong Feller property}\rm\label{StFeller}  

In this section we establish two regularity properties of the Markov evolution $(\mathcal{P}_{t,s})_{t\geqslant s}$. Corollary \ref{LipFeller} shows that it maps bounded Lipschitz functions to bounded Lipschitz functions; this holds under Assumptions \ref{Trate} and \ref{DRg} alone and is used in \S\ref{ss_main} to prove the existence of time-periodic measures. Proposition \ref{Strong Feller} establishes the strong Feller property under the H\"ormander-type Assumption \ref{Homa}. The proof of Theorem \ref{MainThm} does not rely on the strong Feller property, since uniqueness and ergodicity are obtained from Harris' theorem. Nevertheless, the strong Feller property is of independent interest for hybrid systems with state-dependent switching and degenerate noise, it gives an alternative proof of uniqueness (Remark \ref{RemMain}(b)), and the gradient estimates behind it are the starting point for the linear response theory outlined in \S\ref{s_concl}. First, recall the following:

\begin{definition}[Strong Feller property]
A Markov evolution 
$(\mathcal{P}_{t,s})_{t\geqslant s}$ defined on a Polish space $\XT$ has the strong Feller property if for any $\varphi\in \mathfrak{B}_b(\XT)$, one has $\mathcal{P}_{t,s}\s\varphi\in \mathcal{C}_b(\XT)$. In particular, a Markov evolution $(\mathcal{P}_{t,s})_{t\geqslant s}$ defined on $\XT= \Rd\times \mathfrak{F}= \Rd\times\{1,2,\cdots, \mathcal{N}\s\}, \; \mathcal{N}<\infty$ has the strong Feller property, if and only if
\begin{itemize}
\item[(i)] $(\mathcal{P}_{t,s})_{t\geqslant s}$ is a Feller evolution; i.e., $\mathcal{P}_{t,s}: \mathcal{C}_b(\Rd\times \mathfrak{F})\rightarrow \mathcal{C}_b(\Rd\times \mathfrak{F})$, and 

\item[(ii)] for each $i\in \mathfrak{F},$ the family of the transition probability functions $\{P(s, x_n,i; t,\,\cdot\,)\!: n\in \N\}$ is equicontinuous \footnote{Note that while any family is trivially equicontinuous on $\mathfrak{F}$, this is not the case on $\Rd\times \mathfrak{F}$.}. 
\end{itemize}
\end{definition}

In the present setup,  item (i) follows from the existence of a continuous version of ${x\mapsto X_{t,s}(\om;x,i)}$ solving (\ref{MarkSW} or (\ref{AMarkSW}); see, e.g.,~\cite{Hasm80, Kunita86, Kunita}). In this section, we shall deal with item (ii). 

\medskip
Before proceeding with systematic derivations (Proposition \ref{Pevol_tau} onwards) we provide an intuitive overview of the required procedure. 
Roughly, the strong Feller property states that solutions started from
nearby initial conditions have laws that are close in total variation, i.e.\
$\|P(s,x,i;t,\cdot)-P(s,y,i;t,\cdot)\|_{\textsc{tv}}\to0$ as $y\to x$ for every
$t>s$. By the coupling characterisation of the total variation distance, this
is equivalent to the existence of couplings of $X_{t,s}(\cdot\,; x,i)$ and
$X_{t,s}(\cdot\,;y,i)$ under which the two (weak) solutions coincide at time $t$ with
probability tending to $1$ as $y\to x$
(e.g.,~\cite{HairerNote, Hairer_Note16, Hairer11a, Hairer11}). Such couplings
cannot be obtained by driving both solutions with the same realisation of the
noise: this synchronous coupling only keeps the solutions close at best, whereas the
strong Feller property requires them to meet.

As elucidated by Hairer, Mattingly and others
(e.g.,~\cite{HairerNote, HairerD, Hairer11}), a natural way to construct such
a coupling is to change the driving noise of one of the two solutions. The
solution $X_{t,s}(\om;x,i)$ is driven by $W$, while the solution started at
$y$ is driven by the shifted noise $\widetilde W$ such that 
\begin{align*}
  \widetilde W_{u,s} = W_{u,s}-\int_s^u \eta_{r,s}\,\rd r,\qquad u\in[s,t],
\end{align*}
where $\eta$ is a control chosen so that the second solution is steered onto
$X_{t,s}(\om;x,i)$ by time $t$. By Girsanov's theorem, $\widetilde W$ is a
Brownian motion under the measure $\mathbb{Q}$ with
$\frac{\rd\mathbb{Q}}{\rd\mathbb{P}}
 =\exp\big(\int_s^t\eta_{r,s}\s\rd W_{r,s}-\tfrac12\int_s^t|\eta_{r,s}|^2\rd r\big)$,
so under $\mathbb{Q}$ the controlled solution has law $P(s,y,i;t,\cdot)$. The
cost  of the coupling is  the distance between $\mathbb{P}$ and
$\mathbb{Q}$, which is controlled by the energy of the control
\begin{align*}
  \|P(s,x,i;t,\cdot)-P(s,y,i;t,\cdot)\|_{\textsc{tv}}
  \;\lesssim\;
  \mathbb{P}\big(\text{steering fails}\big)
  +\Big(\mathbb{E}_{\mathbb{Q}}\int_s^t|\eta_{r,s}|^2\,\rd r\Big)^{1/2}.
\end{align*}
In general, the control cannot be guaranteed to steer the solutions together on every path; one truncates it on a bad event, which accounts for the first term. Since a gap of size $|x-y|$ can be closed with a control of energy of order
$|x-y|^2$, the right-hand side vanishes as $y\to x$. 

The finite gap construction above is heuristic; the linearised version below avoids the steering term altogether. 
The Malliavin derivative appears when this construction is linearised. Set
${y=x+\varepsilon v}$ with $v\in\Rd$, and look for a control of the form
$\eta=\varepsilon\,\eta^v_{t,s}+o(\varepsilon)$. 
To first order in $\varepsilon$
shifting the initial condition by $\varepsilon v$ moves the solution by
$\varepsilon J_{t,s}v$, where $J_{t,s}$ is the derivative of the flow, while
shifting the noise by $-\varepsilon\int_s^\cdot\eta^v_{r,s}\,\rd r$ moves it
by $-\varepsilon\langle\D X_{t,s},\eta^v_{t,s}\rangle_{\mathcal{H}}$, the
Malliavin derivative of $X_{t,s}$ in the direction $\eta^v_{t,s}$; namely 
\begin{align*}
\mathcal{D}^\eta X_{t,s}(\om;x,i) := \big \langle \mathcal{D}X_{t,s}(\om;x,i),\eta^v_{t,s}\big\rangle_{\mathcal{H}} &= \int_s^t\big \langle \mathcal{D}_rX_{u,s}(\om;x,i),\eta^v_{r,s}\big\rangle_{\Rd}\rd r \\[.3cm]
&= \lim_{\epsilon\rightarrow 0} \epsilon^{-1}\Big(X_{t,s}\big(\om+\textstyle \epsilon\int_s^{\cdot}\eta^v_{r,s}\rd r;x,i\big)-X_{t,s}(\om;x,i)\Big),
  \end{align*}
 where $\mathcal{H} = L^2([s, t];\Rd)$ and the limit is in probability and 
 \begin{align}
 \mathcal{D}_rX_{u,s}(\om;x,i) = \sum_{i=1}^m \partial_i X_{u,s}\big(W(h_1), W(h_2), \dots, W(h_m);x,i\big)h_i(r), \qquad h_i\in \mathcal{H},
 \end{align}
 with $ W(h_i) = \sum_{i=1}^m\int_s^\infty h^k(r)\rd W^k_{r,s}$;
 see Appendix \ref{DerWsp} for more details.
The Malliavin derivative is thus the infinitesimal response of the solution to
the control, and steering at first order becomes a linear equation for
$\eta^v_{t,s}$. Thus, in order to establish the strong Feller property, one
has to find a control $\eta^v_{t,s}$ in the domain of the Skorokhod integral
$\delta$ (the adjoint of $\D$) such that
\begin{align}\label{Task}
  \langle\D X_{t,s},\eta_{t,s}^v\rangle_{\mathcal{H}}=J_{t,s}\,v ,
\end{align}
with $\mathbb{E}|\delta(\eta^v_{t,s})|\le C|v|$ for $x$ in compact sets. 
Then,   \eqref{Task}, the chain rule for $J_{t,s}$,  the chain rule for $\D$, and the
duality between $\D$ and $\delta$ (see Appendix \ref{DerWsp}) give 
\begin{align*}
  \nabla_x\mathcal{P}_{t,s}\varphi(x,i)\,v
  &=\mathbb{E}\big[\nabla_x \varphi(X_{t,s})\,J_{t,s}v\big]
  =\mathbb{E}\big[\nabla_x \varphi(X_{t,s})\,
     \langle\D X_{t,s},\eta^v_{t,s}\rangle_{\mathcal{H}}\big]\\
  &=\mathbb{E}\big[\langle\D \varphi(X_{t,s}),\eta^v_{t,s}\rangle_{\mathcal{H}}\big]
  =\mathbb{E}\big[\varphi(X_{t,s})\,\delta(\eta^v_{t,s})\big] \qquad \varphi\in C_b^1(\Rd).
\end{align*}
so that 
\begin{equation}
|\nabla_x\mathcal{P}_{t,s}\varphi(x,i)\,v|\leqslant \|\varphi\|_\infty\,\mathbb{E}|\delta(\eta^v_{t,s})|
\le C\|\varphi\|_\infty|v|
\end{equation}
and by the mean value theorem (and integrating along the segment from $x$ to $y$)
\begin{align*}
  |\mathcal{P}_{t,s}\varphi(x,i)-\mathcal{P}_{t,s}\varphi(y,i)|\le C\,\|\varphi\|_\infty\,|x-y| .
\end{align*}
Since the supremum of $|\mu(\varphi)-\nu(\varphi)|$ over
$\varphi\in C_b^1(\Rd)$ with $\|\varphi\|_\infty\le1$ equals $\|\mu-\nu\|_{\textsc{tv}}$ for finite
measures $\mu,\nu$, this extends to all bounded measurable $\varphi$ and gives
\begin{align*}
  \|P(s,x,i;t,\cdot)-P(s,y,i;t,\cdot)\|_{\textsc{tv}}\le C\,|x-y| .
\end{align*}
In particular, for any sequence $x_n\to x$ the family of transition
probabilities $\{P(s,x_n,i;t,\cdot)\!:n\in\N\}$ is equicontinuous in the sense
that
\begin{align*}
  \sup_{\|f\|_\infty\le1}\big|\mathcal{P}_{t,s}\varphi(x_n,i)-\mathcal{P}_{t,s}\varphi(x,i)\big|\to0 ,
\end{align*}
so $x\mapsto \mathcal{P}_{t,s}f(x,i)$ is continuous for every bounded measurable $\varphi$,
which is the strong Feller property.

 \bigskip
Given the above outline, we proceed with systematic derivations.  In order to establish the strong Feller property of the Markov evolution $\breve{\mathcal{P}}_{t,s}$ associated with (\ref{RMarkSW}), and subsequently of $\mathcal{P}_{t,s}$ associated with (\ref{AMarkSW}),  we first note the following: 
\begin{prop}\label{Pevol_tau}
If $\mathcal{P}_{t,s}$ is strong Feller
for all $s\in[0,\tau)$ and $t\in(s,s+\tau]$, then $\mathcal{P}_{t,s}$ is strong Feller
for all $s<t$. The same applies to $\breve{\mathcal{P}}_{t,s}$.
\end{prop}

\noindent {\it Proof.}
Let $s<t$ and recall from Proposition \ref{per_evol} that  due to periodicity of the coefficients of the SDE we have $\mathcal{P}_{t+\tau,s+\tau}=\mathcal{P}_{t,s}$ for all $s\leqslant t$. Write $s=s'+k\tau$ with
$s'\in[0,\tau)$ and $k\in\mathbb{N}_0$; then $\mathcal{P}_{t,s}=P_{\,t-k\tau,s',}$ with the
same time gap $t-s$. It therefore suffices to consider $s\in[0,\tau)$. If $t\leqslant s+\tau$, the claim holds by assumption. If $t>s+\tau$, set $u=s+\tau$.
By the Chapman--Kolmogorov relation,
\[
  \mathcal{P}_{t,s}f = \mathcal{P}_{u,s}\big(\mathcal{P}_{t,u}f\big) \qquad f\in B_b(\mathbb{R}^d).
\]
Since $\mathcal{P}_{t,u}$ is a Markov kernel, $g:=\mathcal{P}_{t,u}f$ is bounded and measurable,
with $\|g\|_\infty\leqslant\|f\|_\infty$. Since $\mathcal{P}_{u,s}$ is strong Feller by
assumption, $\mathcal{P}_{t,s}f=\mathcal{P}_{u,s}g$ is continuous. Hence $\mathcal{P}_{s,t}$ is strong Feller. Both systems (\ref{AMarkSW}) and (\ref{RMarkSW}) have time-periodic coefficients. Thus, the same conculsion applies to $\breve{\mathcal{P}}_{s,t}$ associated with (\ref{RMarkSW}). \qed
  \begin{prop}\label{Strong FellerA}
  Suppose that the Assumption \ref{Homa} holds. Then, for any $\varphi(\,\cdot\,,i)\in \mathcal{C}_b(\R^d)$, ${s\in[0,\,\tau]}$, ${t\in (s, s+\tau]}$,  $ i\in \mathfrak{F}, \; x, y\in \Rd,$ there exists $C_{\tau}>0$ such that 
  \begin{align*}
  \vert \breve{\mathcal{P}}_{t,s}\,\varphi(x,i)- \breve{\mathcal{P}}_{t,s}\,\varphi(y,i)\vert \leqslant C_{\tau} \|\varphi(\,\cdot\,,i)\|_{\infty\,}| x-y|.
  \end{align*}
  \end{prop}
  \noindent {\it Proof.} First, we find a control satisfying (\ref{Task}). For any $v\in \Rd$ with $|v| =1,$ let $$\eta^v_{t,s}= (\D \breve{X}_{t,s})^TM_{t,s}^{-1}J_{t,s}v,$$ where $M_{t,s} = \langle \D \breve{X}_{t,s}, (\D \breve{X}_{t,s})^T\rangle_{\mathcal{H}}$ is the Malliavin covariance; invertibility of $M_{t,s}$ in this setup is guaranteed by Proposition \ref{SMOOTH}.  Then
  \begin{align*}
  \langle \D \breve{X}_{t,s}, \eta^v_{t,s}\rangle_{\mathcal{H}} &= \langle \D \breve{X}_{t,s}, (\D \breve{X}_{t,s})^TM_{t,s}^{-1}J_{t,s}v\rangle_{\mathcal{H}}\\[.1cm]
  &= \langle \D \breve{X}_{t,s}, (\D \breve{X}_{t,s})^T\rangle_{\mathcal{H}}M_{t,s}^{-1}J_{t,s}v\\[.1cm]
  &= M_{t,s}M_{t,s}^{-1}J_{t,s}v= J_{t,s}v.
  \end{align*}
  Next, we show that $\eta_{t,s}^v\in \mathbb{D}^{1,p}(\mathcal{H}\otimes L^2(\Om_N))$  for any $p\geqslant 2.$ In fact, by the chain rule of differentiation (Corrolary \ref{ChainR}), we have for $u\in [s,\,t]$
  \begin{align*}
  \D_u^k\eta^v_{t,s} &= (\D^k_u (\D \breve{X}_{t,s})^T)M_{t,s}^{-1}J_{t,s}v+(\D \breve{X}_{t,s})^T(\D^k_u M_{t,s}^{-1})J_{t,s}v+(\D \breve{X}_{t,s})^TM_{t,s}^{-1}(\D^k_u J_{t,s})v\\[.2cm]
  &= (\D^k_u(\D \breve{X}_{t,s})^T)M_{t,s}^{-1}J_{t,s}v+(\D \breve{X}_{t,s})^TM_{t,s}^{-1}(\D^k_u J_{t,s})v\\[.2cm]
  & \hspace{.5cm} -(\D \breve{X}_{t,s})^TM_{t,s}^{-1}\left[ \langle \D_u^k(\D \breve{X}_{t,s}), (\D \breve{X}_{t,s})^T\rangle_{\mathcal{H}}+\langle \D \breve{X}_{t,s}, \D_u^k(\D \breve{X}_{t,s})^T\rangle_{\mathcal{H}}\right] M_{t,s}^{-1} J_{t,s} v.
  \end{align*}
  By Lemmas \ref{3,6}, \ref{MalliDflow}, and Proposition \ref{SMOOTH} , we arrive at  
   \begin{align}\label{SKEst}
  \E_W\|\eta_{t,s}^v\|^p_{\mathcal{H}\otimes L^{2}(\Om_N)}+  \E_W\|\D\eta_{t,s}^v\|^p_{\mathcal{H}\otimes\mathcal{H}\otimes L^{2}(\Om_N)}\leqslant \E\|\eta_{t,s}^v\|_{\mathcal{H}}^p+\sum_{k=1}^m\E\left[ \int_s^t\| \D_u^k\eta_{t,s}^v\|^p_{\mathcal{H}}du\right]<\infty,
  \end{align}
  where the space $\Omega_N$ associated with the switching process is defined in (\ref{OM2}).
  For $u\in[s,t]$ we write $\eta^v_{t,s}(u)$ for the value of $\eta^v_{t,s}\in\mathcal{H}$ at time $u$, so that $\delta(\eta^v_{t,s})=\int_s^t\eta^v_{t,s}(u)\star\rd W_u$. 
  Then, for $\varphi(\,\cdot\,,i) \in \mathcal{C}_b^1(\Rd)$ we have
  \begin{align}\label{Crucial}
\notag    D_x(\mathcal{P}^A_{t,s}\varphi)(x,i) v&= \E\left[D_x\big(\varphi(\breve{X}_{t,s}, r_{t,s})\big)v\right] = \E\left[ D_x\varphi(\breve{X}_{t,s},r_{t,s})J_{t,s}v\right] \\[.2cm]
&=  \E\left[ D_x\varphi(\breve{X}_{t,s},r_{t,s})\langle\D \breve{X}_{t,s}, \eta_{t,s}^v\rangle_{\mathcal{H}}\right] = \E\left[\langle D_x\varphi(\breve{X}_{t,s},r_{t,s})\D \breve{X}_{t,s}, \eta_{t,s}^v\rangle_{\mathcal{H}}\right]\notag \\[.2cm]
   \notag 
&= \E\left[\langle\D\varphi(\breve{X}_{t,s},r_{t,s}), \eta_{t,s}^v\rangle_{\mathcal{H}}\right]= \E\left[\langle\D\varphi(\breve{X}_{t,s},r_{t,s}),\eta_{t,s}^v\rangle_{\mathcal{H}\otimes L^{2}(\Om_N)}\right]\\[.2cm]
  &
  = \E\left[ \langle \varphi(\breve{X}_{t,s}, r_{t,s}), \delta(\eta_{t,s}^v)\rangle_{L^{2}(\Om_N)}\right] = \E\left[ \varphi(\breve{X}_{t,s}, r_{t,s})\int_s^t\eta^v_{t,s}(u)\star \rd W_u\right],
  \end{align}
  where in the first and second lines 
  we applied the chain rule for the mean-square gradient and Malliavin derivative respectively, and the third line is Malliavin integration by parts formula (e.g.,~\cite{Nualartbook}), where the adjoint $\delta$ of the operator $\D$ in (\ref{Crucial}), called the divergence operator,  is continuous from $\mathbb{D}^{1,p}(\mathcal{H}\otimes L^2(\Om_N))$ to $L^{p}(\Om_W; L^2(\Om_N))$ for any $p>1$, with the duality relationship given as 
\begin{align}\label{Div}
\E_W\left(\langle \D G, u\rangle_{\mathcal{H}\otimes L^2(\Om_N)}\right) = \E_W\left( \langle G, \delta(u)\rangle_{L^2(\Om_N)}\right),
\end{align}
for any $G\in \mathbb{D}^{1,p}(\mathcal{H}\otimes L^2(\Om_N))$ and $u\in \mathbb{D}^{1,q}(\mathcal{H}\otimes L^2(\Om_N)),$ with $\frac{1}{p}+\frac{1}{q} =1$; see Appendix \ref{DerWsp} for more details. The stochastic integral in the fourth line of (\ref{Crucial}) is interpreted in the sense of Skorohod; i.e., the integral $ \int_s^t\eta^v_{t,s}(u)\star \rd W_{u}$ is the divergence of the process $\big\{\eta^v_{u, s}\,\I_{[s, t]}(u): u\geqslant s\big\}$.

  \bigskip
  
Next, recalling that $\mathcal{C}_b^1(\Rd)$ is dense in $\mathcal{C}_b(\Rd),$ we have $(\varphi_n(\,\cdot\,,i))_{n\in \N}\subset \mathcal{C}_b^1(\Rd), \; i\in \mathfrak{F}$ with $\varphi_n(\,\cdot\,,i)\rightarrow \varphi(\,\cdot\,,i)\in \mathcal{C}_b(\Rd)$ as $n\rightarrow \infty$ such that 
 \begin{align}\label{Density1}
 \begin{cases} \displaystyle \lim_{n\rightarrow\infty}\breve{\mathcal{P}}_{t,s}\,\varphi_n(x,i) = \breve{\mathcal{P}}_{t,s}\,\varphi(x,i), \quad \text{and}\\
 \displaystyle \lim_{n\rightarrow\infty} D_x(\breve{\mathcal{P}}_{t,s}\,\varphi_n)(x,i)v =  \E\left[ \varphi(\breve{X}_{t,s}, r_{t,s})\int_s^t\eta^v_{t,s}(u)\star \rd W_u\right].
 \end{cases}
 \end{align}
 On the other hand, by Proposition \ref{SMOOTH}, there exists a function $0<\breve{\rho}_{t,s}(\,\cdot\,,i,\,\cdot\,,j)\in \mathcal{C}_b^\infty(\Rd)\times\mathcal{C}_b^\infty(\Rd)$ such that 
 \begin{align}
\p\{\om: (\breve{X}_{t,s}, r_{t,s})(\om;x,i))\in \rd y\s\#(dj)\} = \breve{P}(s, x,i; t, \rd y\s \#(dj))=\breve{\rho}_{t,s}(x,i, y,j)\,\rd y\s \#(dj).
\end{align}
 This implies that 
 \begin{align}\label{Density2}
\notag  \lim_{n\rightarrow\infty}D_x(\breve{\mathcal{P}}_{t,s}\varphi_n)(x,i)v &= \lim_{n\rightarrow\infty}\sum_{j=1}^\mathcal{N}\int_{\Rd}\varphi_n(y,j)D_x\breve{\rho}_{t,s}(x,i,y,j)v\,\rd y \s \#(dj)\\
 &= \sum_{j=1}^\mathcal{N}\int_{\Rd}\varphi(y,j)D_x\breve{\rho}_{t,s}(x,i,y,j)v \,\rd y \s \#(dj)= D_x(\breve{\mathcal{P}}_{t,s}\varphi)(x,i)v.
 \end{align}
 Comparing (\ref{Density1}) and (\ref{Density2}), we have that (\ref{Crucial}) holds for all $\varphi(\,\cdot\,,i)\in \mathcal{C}_b(\Rd), \; i\in \mathfrak{F}$.
 
 \medskip
 Next, using Cauchy--Schwartz inequality, we have for $\varphi(\,\cdot\,,i)\in \mathcal{C}_b(\Rd)$, $ i\in \mathfrak{F}$
 \begin{align}\label{CWin}
\notag | D_x(\breve{\mathcal{P}}_{t,s}\varphi)(x,i)v| &\leqslant \sqrt{(\breve{\mathcal{P}}_{t,s}\varphi^2)(x,i)}\left(\E\left\vert \int_s^t\eta^v_{t,s}(u)\star \rd W_u\right\vert^2\right)^{1/2}|v|\\ 
& = \sqrt{(\breve{\mathcal{P}}_{t,s}\varphi)^2(x,i)}\left(\E_W\left\Vert \int_s^t\eta^v_{t,s}(u)\star \rd W_u\right\Vert^2_{L^{2}(\Om_N)}\right)^{1/2}|v|.
 \end{align}
 By the generalised It\^o isometry (cf.~\cite{Nualartbook}), we have 
 \begin{align*}
 \E_W\left\Vert \int_s^t\eta^v_{t,s}(u)\star \rd W_u\right\Vert^2_{L^{2}(\Om_N)} &= \E_W\left[\int_s^t\Vert \eta^v_{t,s}(u)\Vert^2_{\Rd\otimes L^{2}(\Om_N)} \rd u\right]\notag\\
&\hspace{.5cm}+\E_W\left[\int_s^t\int_s^t\langle\D_\xi\eta^v_{t,s}(\xi),\D_{u}\eta^v_{t,s}(u)\rangle_{\Rd\otimes\Rd\otimes L^{2}(\Om_N)} \rd\xi \rd u \right]\\[.2cm]
 &\hspace{0.cm} \leqslant \E_W\left[\int_s^t\Vert \eta^v_{t,s}(u)\Vert^2_{\Rd\otimes L^{2}(\Om_N)} \rd u\right]\notag\\
 &\hspace{.5cm}+ \E_W\left[\int_s^t\int_s^t\|\D_\xi\eta^v_{t,s}(u)\|^2_{\Rd\otimes\Rd\otimes L^{2}(\Om_N)} \rd\xi \rd u \right]\\[.2cm]
 &\hspace{0cm} = \E\|\eta^v\|^2_{\mathcal{H}}+\sum_{k=1}^m\E\left[\int_s^t \|\D_\xi^k\eta^v\|^2_{\mathcal{H}}\rd\xi\right].
 \end{align*}
 Then, by the inequality (\ref{SKEst})  and (\ref{CWin}) we have  
 \begin{align}\label{ESTF}
 |D_x(\breve{\mathcal{P}}_{t,s}\varphi)(x,i)v|\leqslant C_\tau\|\varphi(\,\cdot\,,i)\|_{\infty}|v|, \quad x,v\in \Rd, \; i\in \mathfrak{F}, \; \varphi(\,\cdot\,,i)\in \mathcal{C}_b(\Rd).
 \end{align}
 Let $z_\ell = \ell x+(1-\ell)y, \;\; \ell\in [0, 1]$ and set $v = x-y$. Then,  by the mean value theorem and inequality~(\ref{ESTF}), we have 
 \begin{align}\label{prefin}
 \left\vert\breve{\mathcal{P}}_{t,s}\varphi(x,i)-\breve{\mathcal{P}}_{t,s}\varphi(y,i)\right\vert\leqslant \int_0^1| D_x(\breve{\mathcal{P}}_{t,s}\varphi)(z_\ell,i)v|\rd \ell \leqslant C_\tau\|\varphi(\,\cdot\,,i)\|_{\infty}| x-y|.
 \end{align}
 \qed
 
 \begin{lem}\label{LipM}
 Suppose that Assumptions \ref{Trate} and \ref{DRg} are satisfied and  consider the Radon-Nikodym derivative $\Pi_{t,s}^{x,i} = \rd P_{s,(x,i)}/\rd \breve P_{s,(x,i)}$ in (\ref{Radon}) where the law $P_{s,(x,i)}$ is induced by the dynamics (\ref{AMarkSW}) and $\breve{P}_{s,(x,i)}$ is induced by (\ref{RMarkSW}). Then,  for every $x,y\in \Rd$, $i\in \mathfrak{F}$,  $t\in (s,\,s+\tau]$, $s\in [0,\,\tau)$  there exists $L_\Pi>0$ such that  we have 
 \begin{align}\label{LipME}
 \E\Big[ \big | \Pi_{t,s}^{x,i}-\Pi_{t,s}^{y,i}\big | \Big]\leqslant L_{\Pi}| x-y|.
 \end{align}
 Moreover,
 \begin{align}\label{IntegM}
 \Vert \Pi_\tau\Vert_{\infty} := \sup\left\{ \Pi_{t,s}^{x,i}: t\in (s,\,s+\tau],\;s\in [0,\,\tau),\; (x,i)\in \Rd\times \mathfrak{F}\right\}\leqslant e^{(\mathcal{N}-1)\bar\gamma\tau},\quad \p\text{-a.s.}
 \end{align}
 \end{lem}
 \noindent {\it Proof.} Consider the auxiliary process $(\breve X_{t,s}, r_{t,s})_{s\leqslant t}$ solving (\ref{RMarkSW}). Since the transition rates of $r_{t,s}$ do not depend on the state variable, $r_{t,s}(x,i)= r_{t,s}(y,i)= r_{t,s}(i)$ for all $x,y\in \Rd$; in particular, the jump times $\kappa_\ell$, the regimes $r_{\kappa_\ell,s}$ and the counter $\ell_t$ are the same for both initial conditions. Write
 \begin{align*}
 \Delta_t:=\breve X_{t,s}(x,i)-\breve X_{t,s}(y,i),\qquad \delta b_t:=b(t,\breve X_{t,s}(x,i),r_{t,s})-b(t,\breve X_{t,s}(y,i),r_{t,s}),
 \end{align*}
 and define $\delta\sigma_t$ analogously, so that $\rd\Delta_t=\delta b_t\,\rd t+\delta\sigma_t\,\rd W_t$ with $\Delta_s=x-y$; here $\sigma\,\rd W$ stands for $\sum_{k=1}^m\sigma_k\,\rd W^k$.

 \medskip
 \noindent{\it Step 1: a uniform $L^2$ bound.} Let $\bar L_b:=\max_i\sup_{u\in[s,s+\tau]}L^i_b(u)$ and $\bar L_\sigma:=\max_i\sup_{u\in[s,s+\tau]}L^i_\sigma(u)$, which are finite by continuity. It\^o's formula and (\ref{Dissp}) give
 \begin{align*}
 |\Delta_t|^2=|x-y|^2+\int_s^t\big(2\langle\Delta_u,\delta b_u\rangle+\|\delta\sigma_u\|^2_{\textsc{hs}}\big)\rd u+\mathcal{M}_t
 \leqslant|x-y|^2+(2\bar L_b+\bar L_\sigma)\int_s^t|\Delta_u|^2\rd u+\mathcal{M}_t,
 \end{align*}
 where $\mathcal{M}_t:=2\int_s^t\langle\Delta_u,\delta\sigma_u\,\rd W_u\rangle$. By the Burkholder--Davis--Gundy inequality, (\ref{Dissp}) and Young's inequality,
 \begin{align*}
 \E\sup_{s\leqslant r\leqslant t}|\mathcal{M}_r|\leqslant C\,\E\Big(\int_s^t\bar L_\sigma|\Delta_u|^4\rd u\Big)^{1/2}
 \leqslant\tfrac12\,\E\sup_{s\leqslant r\leqslant t}|\Delta_r|^2+C\int_s^t\E|\Delta_u|^2\rd u .
 \end{align*}
 Hence $\E\sup_{s\leqslant r\leqslant t}|\Delta_r|^2\leqslant 2|x-y|^2+C\int_s^t\E\sup_{s\leqslant r\leqslant u}|\Delta_r|^2\,\rd u$ (after a standard localisation), and Gronwall's lemma yields
 \begin{align}\label{L2}
 \E\Big[\sup_{s\leqslant u\leqslant s+\tau}\big|\breve X_{u,s}(x,i)-\breve X_{u,s}(y,i)\big|^2\Big]\leqslant \tilde C_\tau |x-y|^2 .
 \end{align}
 The supremum over $u$ is needed below because the rates in (\ref{Radon}) are evaluated at the random times~$\kappa_\ell$.

 \medskip
 \noindent{\it Step 2: proof of (\ref{IntegM}).} By (\ref{Bdd}), $\gamma_{ij}(x)\leqslant\sum_{j'}\gamma_{ij'}(x)\leqslant\bar\gamma$, so each factor $\gamma/\bar\gamma$ in (\ref{Radon}) lies in $(0,1]$; moreover $q_i\geqslant0$. Therefore, for every $\omega$, $(x,i)$, $s$ and $t\in(s,s+\tau]$,
 \begin{align*}
 0<\Pi^{x,i}_{t,s}\leqslant\exp\big((\mathcal N-1)\bar\gamma(t-s)\big)\leqslant e^{(\mathcal N-1)\bar\gamma\tau},
 \end{align*}
 which is (\ref{IntegM}). (In addition, $(\Pi^{x,i}_{t,s})_{t\geqslant s}$ is a $\breve P$-martingale with $\E[\Pi^{x,i}_{t,s}]=1$, as for any Radon--Nikodym density process; see, e.g., \cite{FuBao08}.)

 \medskip
 \noindent{\it Step 3: proof of (\ref{LipME}).} We use the following elementary inequality (cf.~Lemma 2.3 in \cite{FuBao08}): for nonnegative numbers $a_1,\dots,a_N$ and $b_1,\dots,b_N$, with $M:=\max_{1\leqslant k\leqslant N}\max\{a_k,b_k\}$,
 \begin{align}\label{L21}
 \left\vert \prod_{k=1}^N a_k -\prod_{k=1}^Nb_k\right\vert \leqslant N M^{N-1}\max_{1\leqslant k\leqslant N}|a_k-b_k|,
 \end{align}
 which follows from the telescoping identity $\prod_k a_k-\prod_kb_k=\sum_{k=1}^N\big(\prod_{j<k}a_j\big)(a_k-b_k)\big(\prod_{j>k}b_j\big)$.

 Fix $\omega$ and write $\Pi^{x,i}_{t,s}=e^{(\mathcal N-1)\bar\gamma(t-s)}\prod_{\ell=1}^{\ell_t+1}a_\ell$, where
 \begin{align*}
 a_\ell:=\frac{\gamma_{r_{\kappa_{\ell-1},s}r_{\kappa_\ell,s}}\big(\breve X_{\kappa_\ell,s}(x,i)\big)}{\bar\gamma},\quad 1\leqslant\ell\leqslant\ell_t,\qquad
 a_{\ell_t+1}:=\exp\Big(-\int_s^tq_{r_{u,s}}\big(\breve X_{u,s}(x,i)\big)\rd u\Big),
 \end{align*}
 and define $b_1,\dots,b_{\ell_t+1}$ in the same way with $y$ in place of $x$. All these numbers lie in $(0,1]$ by Step 2, so (\ref{L21}) with $N=\ell_t+1$ and $M\leqslant1$ gives
 \begin{align*}
 \big|\Pi^{x,i}_{t,s}-\Pi^{y,i}_{t,s}\big|\leqslant e^{(\mathcal N-1)\bar\gamma\tau}\,(\ell_t+1)\max_{1\leqslant\ell\leqslant\ell_t+1}|a_\ell-b_\ell| .
 \end{align*}
 By (\ref{LipsJ}), $|a_\ell-b_\ell|\leqslant\bar\gamma^{-1}L_\gamma|\Delta_{\kappa_\ell}|$ for $\ell\leqslant\ell_t$. Since $q_i$ is a sum of $\mathcal N-1$ rates, it is Lipschitz with constant $(\mathcal N-1)L_\gamma$, and $|e^{-a}-e^{-b}|\leqslant|a-b|$ for $a,b\geqslant0$ gives $|a_{\ell_t+1}-b_{\ell_t+1}|\leqslant(\mathcal N-1)L_\gamma\int_s^t|\Delta_u|\,\rd u$. Using $\ell_t\leqslant\ell_{s+\tau}$, we obtain
 \begin{align*}
 \big|\Pi^{x,i}_{t,s}-\Pi^{y,i}_{t,s}\big|\leqslant e^{(\mathcal N-1)\bar\gamma\tau}\,L_\gamma\big(\bar\gamma^{-1}+(\mathcal N-1)\tau\big)\,(\ell_{s+\tau}+1)\sup_{s\leqslant u\leqslant s+\tau}|\Delta_u| .
 \end{align*}
 Under $\breve P$, $\ell_{s+\tau}$ is Poisson with mean $\lambda_\tau:=(\mathcal N-1)\bar\gamma\tau$, so $\E[(\ell_{s+\tau}+1)^2]=(1+\lambda_\tau)^2+\lambda_\tau$. The Cauchy--Schwarz inequality and (\ref{L2}) give (\ref{LipME}) with
 \begin{align*}
 L_\Pi:=e^{\lambda_\tau}L_\gamma\big(\bar\gamma^{-1}+(\mathcal N-1)\tau\big)\big((1+\lambda_\tau)^2+\lambda_\tau\big)^{1/2}\tilde C_\tau^{1/2}.
 \end{align*}
 \qed

 \begin{cor}[Preservation of Lipschitz functions]\label{LipFeller}
 Let Assumptions \ref{Trate} and \ref{DRg} hold, and let $\varphi:\Rd\times\mathfrak{F}\to\R$ be bounded with
 $\mathrm{Lip}(\varphi):=\max_{j\in\mathfrak{F}}\sup_{x\neq y}|\varphi(x,j)-\varphi(y,j)|/|x-y|<\infty$. Then, for all $s\in[0,\tau)$, $t\in(s,s+\tau]$, $x,y\in\Rd$ and $i\in\mathfrak{F}$,
 \begin{align*}
 \big|\mathcal{P}_{t,s}\varphi(x,i)-\mathcal{P}_{t,s}\varphi(y,i)\big|\leqslant\Big(e^{(\mathcal N-1)\bar\gamma\tau}\,\tilde C_\tau^{1/2}\,\mathrm{Lip}(\varphi)+L_\Pi\|\varphi\|_\infty\Big)|x-y|,
 \end{align*}
 with $\tilde C_\tau$ and $L_\Pi$ as in (\ref{L2}) and (\ref{LipME}). In particular, for all $s<t$, $\mathcal{P}_{t,s}$ maps the space $\mathrm{Lip}_b(\Rd\times\mathfrak{F})$ of bounded Lipschitz functions into itself, and hence $\mathcal{P}_{t,s}$ is Feller.
 \end{cor}
 \noindent{\it Proof.} By (\ref{Alter}), and since the switching process $r_{t,s}$ of the auxiliary system is the same for both initial conditions,
 \begin{align*}
 \mathcal{P}_{t,s}\varphi(x,i)-\mathcal{P}_{t,s}\varphi(y,i)&=\E\Big[\big(\varphi(\breve X_{t,s}(x,i),r_{t,s})-\varphi(\breve X_{t,s}(y,i),r_{t,s})\big)\Pi^{y,i}_{t,s}\Big]\notag\\[.3cm]
&\hspace{.5cm} +\E\Big[\varphi(\breve X_{t,s}(x,i),r_{t,s})\big(\Pi^{x,i}_{t,s}-\Pi^{y,i}_{t,s}\big)\Big].
 \end{align*}
 By (\ref{IntegM}) and (\ref{L2}), the first term is bounded by $$\mathrm{Lip}(\varphi)\,e^{(\mathcal N-1)\bar\gamma\tau}\,\E|\breve X_{t,s}(x,i)-\breve X_{t,s}(y,i)|\leqslant\mathrm{Lip}(\varphi)\,e^{(\mathcal N-1)\bar\gamma\tau}\tilde C_\tau^{1/2}|x-y|,$$ and by (\ref{LipME}) the second is bounded by $L_\Pi\|\varphi\|_\infty|x-y|$. The statement for general $s<t$ follows from the periodicity $\mathcal{P}_{t+\tau,s+\tau}=\mathcal{P}_{t,s}$ (Proposition \ref{per_evol}) and the Chapman--Kolmogorov equation, as in the proof of Proposition \ref{Pevol_tau}. Since bounded Lipschitz functions are dense in $\mathcal{C}_b$ for bounded pointwise convergence, $\mathcal{P}_{t,s}$ maps $\mathcal{C}_b$ into $\mathcal{C}_b$ by dominated convergence. \qed

 \begin{rem}\rm
 Unlike Proposition \ref{Strong Feller} below, Corollary \ref{LipFeller} requires neither ({\bf $H_\infty$}) nor the bracket condition (\ref{Hom2}); in particular it applies to degenerate noise. The same telescoping argument as in the proof of (\ref{LipME}) also gives Lipschitz dependence of $\Pi$ on the switching rates, $\E|\Pi^{\gamma}_{t,s}-\Pi^{\gamma'}_{t,s}|\leqslant C\max_{i\neq j}\|\gamma_{ij}-\gamma'_{ij}\|_\infty$, which is relevant for perturbations of the switching mechanism in linear response theory.
 \end{rem}

 \begin{prop}[Strong Feller Property]\label{Strong Feller}
 Suppose that the conditions of Proposition \ref{Strong FellerA} and Lemma~\ref{LipM} are satisfied. Then, for every $s\in [0,\,\tau)$, $t\in (s,\,s+\tau]$ and every bounded set $K\subset\Rd$ there exists $\tilde{C}_{\tau}=\tilde C_\tau(K)>0$ such that
  \begin{align*}
  \vert \mathcal{P}_{t,s}\varphi(x,i)- \mathcal{P}_{t,s}\varphi(y,i)\vert \leqslant \tilde{C}_{\tau} \|\varphi\|_{\infty}| x-y|,\qquad x,y\in K,\; i\in \mathfrak{F},\;\varphi\in\mathfrak{B}_b(\Rd\times\mathfrak{F}),
  \end{align*}
  where $(\mathcal{P}_{t,s})_{t\geqslant s}$ is the Markov evolution induced by the dynamics (\ref{MarkSW}).
 \end{prop}
 \noindent {\it Proof.} By (\ref{Alter}), $\mathcal{P}_{t,s}\varphi(x,i)=\E\big[\varphi(\breve X_{t,s}(x,i),r_{t,s})\,\Pi^{x,i}_{t,s}\big]$. The weight $\Pi^{x,i}_{t,s}$ depends on the whole path of $\breve X_{\cdot,s}(x,i)$, so it cannot be taken outside the expectation in a difference of the form $\E[(\varphi(\breve Z^x_{t,s})-\varphi(\breve Z^y_{t,s}))\Pi^{y,i}_{t,s}]$. Instead, we absorb $\Pi^{x,i}_{t,s}$ into the test functional $\varphi(\breve X_{t,s},r_{t,s})\Pi^{x,i}_{t,s}$ and repeat the integration by parts of Proposition \ref{Strong FellerA} with this functional. Throughout, $\lambda_\tau:=(\mathcal N-1)\bar\gamma\tau$, $\breve X_u:=\breve X_{u,s}(x,i)$, and $C$ denotes a constant depending only on $\tau$, $K$, $\bar\gamma$, $L_\gamma$, $\mathcal N$ and the constants in Assumptions \ref{DRg} and \ref{Homa}.

 \medskip
 \noindent{\it Step 1: Reductions.} (a) It suffices to consider $\varphi(\,\cdot\,,j)\in\mathcal C^1_b(\Rd)$ for all $j$. Indeed, for $\varphi\in\mathfrak B_b(\Rd\times\mathfrak F)$ the measures $\mu_x:=P(s,x,i;t,\cdot)$ satisfy $\|\mu_x-\mu_y\|_{\rm TV}=\sup\{|\mu_x\psi-\mu_y\psi|:\psi\in\mathcal C^1_b,\ \|\psi\|_\infty\leqslant1\}$, since finite Borel measures on $\Rd\times\mathfrak F$ are determined by their action on $\mathcal C^1_b$ functions and $\mathcal C^1_b$ is dense in $\mathcal C_b$ for bounded pointwise convergence.
 (b) It suffices to assume, in addition, that $\gamma_{ij}(\,\cdot\,)\in\mathcal C^1(\Rd)$ with $|D_x\gamma_{ij}|\leqslant L_\gamma$. Indeed, the mollified rates $\gamma^n_{ij}:=\gamma_{ij}*\rho_n$ are positive, satisfy (\ref{Bdd}) and (\ref{LipsJ}) with the same $\bar\gamma$ and $L_\gamma$, and converge to $\gamma_{ij}$ uniformly. Since $\gamma^n_{ij}\leqslant\bar\gamma$, the reference process (\ref{RMarkSW}) is unchanged, and the corresponding densities $\Pi^{(n)}$ in (\ref{Radon}) converge to $\Pi$ pointwise and are bounded by $e^{\lambda_\tau}$. By dominated convergence, $\mathcal P^{(n)}_{t,s}\varphi(x,i)\to\mathcal P_{t,s}\varphi(x,i)$, and the bound below, which depends on the rates only through $\bar\gamma$ and $L_\gamma$, passes to the limit.

 \medskip
 \noindent{\it Step 2: Derivatives of the weight.} Fix the switching path $\om_N$; then the jump times $\kappa_\ell$, the regimes $r_{\kappa_\ell,s}$ and $\ell_t$ are fixed, and by (\ref{Radon})
 \begin{align*}
 \Pi^{x,i}_{t,s}=e^{(\mathcal N-1)\bar\gamma(t-s)}\prod_{\ell=1}^{\ell_t}g_\ell\big(\breve X_{\kappa_\ell}\big)\,\exp\Big(-\int_s^tq_{r_{u,s}}(\breve X_u)\,\rd u\Big),\qquad g_\ell:=\gamma_{r_{\kappa_{\ell-1},s}r_{\kappa_\ell,s}}/\bar\gamma ,
 \end{align*}
 is a $\mathcal C^1$ function of the finitely many random variables $\breve X_{\kappa_1},\dots,\breve X_{\kappa_{\ell_t}}$ and $\int_s^tq_{r_{u,s}}(\breve X_u)\,\rd u$. Let $\Pi_{(\ell)}$ denote $\Pi^{x,i}_{t,s}$ with the factor $g_\ell(\breve X_{\kappa_\ell})$ omitted; then $0<\Pi_{(\ell)}\leqslant e^{\lambda_\tau}$, since every factor lies in $(0,1]$. For a family $(\xi_u)_{s\leqslant u\leqslant t}$ of $\Rd$-valued random variables write
 \begin{align*}
 \Theta(\xi):=\sum_{\ell=1}^{\ell_t}\Pi_{(\ell)}\big\langle D_xg_\ell(\breve X_{\kappa_\ell}),\xi_{\kappa_\ell}\big\rangle-\Pi^{x,i}_{t,s}\int_s^t\big\langle D_xq_{r_{u,s}}(\breve X_u),\xi_u\big\rangle\rd u ,
 \end{align*}
 so that, as $|D_xg_\ell|\leqslant L_\gamma/\bar\gamma$ and $|D_xq_j|\leqslant(\mathcal N-1)L_\gamma$,
 \begin{align}\label{Thetabd}
 |\Theta(\xi)|\leqslant e^{\lambda_\tau}L_\gamma\big(\bar\gamma^{-1}\ell_t+(\mathcal N-1)\tau\big)\sup_{s\leqslant u\leqslant t}|\xi_u| .
 \end{align}
 For $v\in\Rd$, the directional derivative in the initial condition is $\partial_v\Pi^{x,i}_{t,s}=\Theta(J_{\cdot,s}v)$. By the chain rule (Corollary \ref{ChainR}), $\Pi^{x,i}_{t,s}\in\mathbb D^{1,2}$ and, for $\eta\in\mathcal H$, $\langle\D\Pi^{x,i}_{t,s},\eta\rangle_{\mathcal H}=\Theta(\D^\eta\breve X_{\cdot})$, where $\D^\eta\breve X_u:=\langle\D\breve X_u,\eta\rangle_{\mathcal H}$.

 \medskip
 \noindent{\it Step 3: Integration by parts with the weight.} Let $|v|=1$ and let $\eta=\eta^v_{t,s}$ be the control constructed in the proof of Proposition \ref{Strong FellerA}, so that $\D^\eta\breve X_t=J_{t,s}v$. Then $\langle\D\varphi(\breve X_t,r_{t,s}),\eta\rangle_{\mathcal H}=D_x\varphi(\breve X_t,r_{t,s})J_{t,s}v$, and the product rule and the duality (\ref{Div}) give
 \begin{align*}
 \E\big[D_x\varphi(\breve X_t,r_{t,s})J_{t,s}v\,\Pi^{x,i}_{t,s}\big]
 &=\E\big[\langle\D(\varphi(\breve X_t,r_{t,s})\Pi^{x,i}_{t,s}),\eta\rangle_{\mathcal H}\big]-\E\big[\varphi(\breve X_t,r_{t,s})\langle\D\Pi^{x,i}_{t,s},\eta\rangle_{\mathcal H}\big]\\
 &=\E\big[\varphi(\breve X_t,r_{t,s})\Pi^{x,i}_{t,s}\,\delta(\eta)\big]-\E\big[\varphi(\breve X_t,r_{t,s})\,\Theta(\D^\eta\breve X_\cdot)\big].
 \end{align*}
 Differentiating under the expectation, which is justified by (\ref{Thetabd}) and Lemma \ref{3,6}, we obtain
 \begin{align}\label{SFweight}
 D_x(\mathcal P_{t,s}\varphi)(x,i)v=\E\Big[\varphi(\breve X_t,r_{t,s})\Big(\Pi^{x,i}_{t,s}\,\delta(\eta)+\Theta(J_{\cdot,s}v)-\Theta(\D^\eta\breve X_\cdot)\Big)\Big].
 \end{align}

 \medskip
 \noindent{\it Step 4: Bounds.} As in the proof of Proposition \ref{Strong FellerA}, the generalised It\^o isometry and (\ref{SKEst}) give $\E|\delta(\eta)|\leqslant C$. For $s\leqslant u\leqslant t$, (\ref{MalliD2}) gives $\D^\eta\breve X_u=\int_s^uJ_{u,\varsigma}\sigma(\varsigma,\breve X_\varsigma,r_{\varsigma,s})\eta_\varsigma\,\rd\varsigma$, so that
 \begin{align*}
 \sup_{s\leqslant u\leqslant t}|\D^\eta\breve X_u|\leqslant\sup_{s\leqslant\varsigma\leqslant u\leqslant t}|J_{u,\varsigma}|\,\Big(\int_s^t\|\sigma(\varsigma,\breve X_\varsigma,r_{\varsigma,s})\|^2\rd\varsigma\Big)^{1/2}\|\eta\|_{\mathcal H},
 \end{align*}
 and H\"older's inequality, Lemma \ref{3,6}, (\ref{Reg}), the bound (\ref{RgS1}) and (\ref{SKEst}) give ${\E\sup_u|\D^\eta\breve X_u|^2\leqslant C}$; similarly $\E\sup_u|J_{u,s}v|^2\leqslant C$ by Lemma \ref{3,6}. Since $\ell_t\leqslant\ell_{s+\tau}$ is Poisson with mean $\lambda_\tau$, (\ref{Thetabd}) and the Cauchy--Schwarz inequality give $\E|\Theta(J_{\cdot,s}v)|+\E|\Theta(\D^\eta\breve X_\cdot)|\leqslant C$. Hence, by (\ref{SFweight}) and (\ref{IntegM}),
 \begin{align*}
 |D_x(\mathcal P_{t,s}\varphi)(x,i)v|\leqslant\tilde C_\tau\|\varphi\|_\infty,\qquad x\in K,\ |v|=1 .
 \end{align*}
 The moment bounds used here are uniform for $x$ in bounded sets, so the same holds on the convex hull of $K$, and the mean value theorem gives the claim for $\varphi\in\mathcal C^1_b$; Step 1 completes the proof. \qed

 \begin{rem}\rm
 The proof does not use (\ref{LipME}); only the pathwise bound (\ref{IntegM}) and the Lipschitz continuity (\ref{LipsJ}) of the rates enter, through (\ref{Thetabd}). An alternative, shorter argument gives continuity (but not Lipschitz continuity) of $\mathcal P_{t,s}\varphi$: by the Markov property, $\mathcal P_{t,s}\varphi=\mathcal P_{u,s}\psi$ with $\psi:=\mathcal P_{t,u}\varphi$ and $u:=s+h$, and
 \begin{align*}
 |\mathcal P_{t,s}\varphi(x,i)-\mathcal P_{t,s}\varphi(y,i)|\leqslant|\breve{\mathcal P}_{u,s}\psi(x,i)-\breve{\mathcal P}_{u,s}\psi(y,i)|+2\|\varphi\|_\infty\sup_z\E|\Pi^{z,i}_{u,s}-1|,
 \end{align*}
 where $\sup_z\E|\Pi^{z,i}_{u,s}-1|\leqslant(e^{\lambda_h}-1)+(e^{\lambda_h}+1)\lambda_h\to0$ as $h\to0$, with $\lambda_h:=(\mathcal N-1)\bar\gamma h$. Choosing $h$ small and then applying Proposition \ref{Strong FellerA} to $\breve{\mathcal P}_{u,s}$ yields continuity. This suffices for \S\ref{ergo_sec}.
 \end{rem}

\subsection{Drifts of superlinear growth}\label{ss_local}
The global bounds in ({\bf $H_\infty$}) exclude drifts of superlinear growth, even when they are strongly dissipative in the
sense of (\ref{Dissp})--(\ref{Reg}). The strong Feller property is a local property, and it survives if the global bounds on the drift are replaced by local ones:
\begin{itemize}
\item[({\bf $H^{\rm loc}_\infty$})] For every $n\geqslant1$ and $i\in\mathfrak{F}$, $b(\,\cdot\,,\,\cdot\,,i)\in\mathcal{C}^{1,n}(\Ic\times\Rd;\Rd)$, and its
$x$-derivatives up to order $n$ are bounded on $\Ic\times B_R$ for every $R>0$; the diffusion coefficients
$\sigma_k(\,\cdot\,,\,\cdot\,,i)$, $1\leqslant k\leqslant m$, satisfy ({\bf $H_\infty$}) and (\ref{Hom2})--(\ref{Hom3}).
\end{itemize}

\begin{prop}[Strong Feller property under local bounds]\label{SFloc}
Let Assumptions \ref{Trate} and \ref{DRg} hold, and let ({\bf $H^{\rm loc}_\infty$}) hold in place of ({\bf $H_\infty$}) in
Assumption \ref{Homa}. Then $(\mathcal{P}_{t,s})_{t\geqslant s}$ is strong Feller. More precisely, for every compact
$K\subset\Rd$, $s\in[0,\tau)$, $t\in(s,s+\tau]$ and $\delta>0$ there is $\rho>0$ such that
\begin{align*}
\big|\mathcal{P}_{t,s}\varphi(x,i)-\mathcal{P}_{t,s}\varphi(y,i)\big|\leqslant\delta\,\|\varphi\|_\infty\qquad
\text{for all }x,y\in K,\;|x-y|<\rho,\;i\in\mathfrak{F},\;\varphi\in\mathfrak{B}_b(\Rd\times\mathfrak{F}).
\end{align*}
\end{prop}

\noindent{\it Proof.} Fix $\chi\in\mathcal{C}^\infty_c(\Rd;[0,1])$ with $\chi=1$ on $B_1$ and $\chi=0$ outside $B_2$, and for
$R\geqslant1$ set $\chi_R(x):=\chi(x/R)$ and
\begin{align*}
b_R(t,x,i):=\chi_R(x)\,b(t,x,i)-\big(1-\chi_R(x)\big)\,x .
\end{align*}
Then $b_R=b$ on $\Ic\times B_R\times\mathfrak{F}$. Since $\chi_R b$ is smooth with support in $\overline{B_{2R}}$ and
$|D^\beta_x[(1-\chi_R(x))x]|$ is bounded for every multi-index $\beta$ (the derivatives of $\chi_R$ are of order
$R^{-|\beta|}$ and supported in $B_{2R}$), $b_R$ satisfies ({\bf $H_\infty$}). Moreover $b_R$ is globally Lipschitz, so
it satisfies (\ref{Dissp}), and $\langle b_R(t,x,i),x\rangle\leqslant c_R|x|^2+c_R$, so it satisfies (\ref{Reg}) with
$\eta^i\equiv-c_R$. The bracket condition (\ref{Hom2}) and the bound (\ref{Hom3}) involve only the diffusion coefficients,
which are not modified. Hence Proposition \ref{Strong Feller} applies to the hybrid system with drift $b_R$, and its
Markov evolution $\mathcal{P}^R_{t,s}$ satisfies
\begin{align}\label{SFtrunc}
\big|\mathcal{P}^R_{t,s}\varphi(x,i)-\mathcal{P}^R_{t,s}\varphi(y,i)\big|\leqslant\tilde C_{\tau,R}\,\|\varphi\|_\infty\,|x-y| .
\end{align}

Let $Z^R_{r,s}=(X^R_{r,s},\alpha^R_{r,s})$ be the solution of (\ref{AMarkSW}) with drift $b_R$, driven by the same $(W,N)$ and
started from $(x,i)$, and let $\tau_R(x,i):=\inf\{r\geqslant s:|X_{r,s}(x,i)|\geqslant R\}$. The coefficients of the two
systems, including the switching intervals $\Delta_{ij}(\,\cdot\,)$, coincide on $B_R$, so by pathwise uniqueness
$Z_{r,s}(x,i)=Z^R_{r,s}(x,i)$ for $r\leqslant\tau_R(x,i)$. Therefore
\begin{align*}
\big|\mathcal{P}_{t,s}\varphi(x,i)-\mathcal{P}^R_{t,s}\varphi(x,i)\big|\leqslant2\|\varphi\|_\infty\,\p\big(\tau_R(x,i)\leqslant t\big).
\end{align*}
It\^o's formula for $|X_{r,s}|^2$, (\ref{Reg}) and the Burkholder--Davis--Gundy inequality give
$$\E\sup_{s\leqslant r\leqslant t}|X_{r,s}(x,i)|^2\leqslant C_\tau(1+|x|^2)$$ with $C_\tau$ independent of $(x,i)$; hence, by
Chebyshev's inequality, $$\sup_{x\in K,\,i\in\mathfrak{F}}\p(\tau_R(x,i)\leqslant t)\leqslant C_\tau\big(1+\sup_K|x|^2\big)R^{-2}.$$
Given $\delta>0$, choose $R$ so large that this is at most $\delta/8$, and then $\rho:=\delta/(2\tilde C_{\tau,R})$. For
$x,y\in K$ with $|x-y|<\rho$,
\begin{align*}
\big|\mathcal{P}_{t,s}\varphi(x,i)-\mathcal{P}_{t,s}\varphi(y,i)\big|
\leqslant\big|\mathcal{P}^R_{t,s}\varphi(x,i)-\mathcal{P}^R_{t,s}\varphi(y,i)\big|+\frac{\delta}{2}\|\varphi\|_\infty
\leqslant\delta\,\|\varphi\|_\infty .
\end{align*}
Thus $\mathcal{P}_{t,s}\varphi(\,\cdot\,,i)$ is continuous for every bounded measurable $\varphi$, and Proposition
\ref{Pevol_tau} extends the conclusion to all $s<t$. \qed

\begin{rem}[Consequences for \S\ref{ergo_sec}]\rm\label{RemLocal}
Under ({\bf $H^{\rm loc}_\infty$}) the constant in Proposition \ref{Strong Feller} is no longer uniform in $x$, and only the
modulus of continuity of Proposition \ref{SFloc} on compact sets is available. This is all that is used in Proposition
\ref{HRegular} and Remark \ref{RemMain}(b). Theorem \ref{MainThm} itself does not use the strong Feller property, and the
only step of its proof affected by replacing ({\bf $H_\infty$}) with ({\bf $H^{\rm loc}_\infty$}) is the joint continuity of
the fixed-regime densities in Lemma \ref{FreeReg}(i); see Remark \ref{FreeRegLoc}.
\end{rem}

\section{Ergodicity of the invariant measure for the hybrid system}\label{ergo_sec}\rm
We prove uniqueness and geometric ergodicity of the time-periodic measures by Harris' theorem \cite{HairerMattinglyHarris11, MeynTweedie09}, which requires
\btm
\item[(i)] a minorisation condition on a sufficiently large compact set, and
\item[(ii)] a Lyapunov (drift) condition.
\etm
In particular, the strong Feller property established in Section \ref{StFeller} is not used in the proof; it provides an alternative route to uniqueness (Remark \ref{RemMain}(b)). Existence of time-periodic measures requires only (ii) and the Feller property of Corollary \ref{LipFeller} (Proposition \ref{Exist}). The lifted semigroup $(\tilde{\mathcal{P}}_t)_{t\geqslant0}$ cannot be strong Feller, and it does not satisfy a minorisation condition, since the time component of the lifted process is deterministic. For this reason the ergodic arguments below are carried out for the period (Poincar\'e) map $Q_s:=P(s,\,\cdot\,;s+\tau,\,\cdot\,)$, which is a time-homogeneous Markov kernel on $\Rd\times\mathfrak{F}$, and are transferred to the lifted dynamics only at the end. We verify irreducibility and minorisation in \S\ref{ss_irred}--\S\ref{ss_minor} and a Lyapunov condition in \S\ref{ss_lyap}, and combine them via Harris' theorem in Theorem \ref{MainThm} (\S\ref{ss_main}). The hypoellipticity Assumption \ref{Homa} enters only through Lemma \ref{FreeReg}, i.e., through the minorisation, and only in a single regime $i_*$.

\subsection{Regime diffusions, absolute continuity and irreducibility}\label{ss_irred}

Throughout this section the coefficients $b,\sigma$ are extended $\tau$-periodically to all $t\in\R$,
and we write $\lambda$ for the Lebesgue measure on $\Rd$ and
$\mu:=\lambda\otimes\#$ for the reference measure on $\Rd\times\mathfrak{F}$
(Lebesgue measure on each sheet $\Rd\times\{j\}$). We also set
\begin{align*}
q_i(x):=\sum_{j\neq i}\gamma_{ij}(x)\leqslant\bar\gamma,\qquad x\in\Rd,\; i\in\mathfrak{F},
\end{align*}
for the total jump rate out of regime $i$, where $\bar\gamma$ is the bound in (\ref{Bdd}).

\medskip
For a fixed regime $i\in\mathfrak{F}$ let $(Z^i_{t,s}(x))_{s\leqslant t}$ be the solution of the SDE
\emph{without switching},
\begin{align}\label{FreeSDE}
\rd Z^i_{t,s}=b(t,Z^i_{t,s},i)\,\rd t+\sum_{k=1}^m\sigma_k(t,Z^i_{t,s},i)\,\rd W^k_{t,s},\qquad Z^i_{s,s}=x\in\Rd,
\end{align}
and let $P^i(s,x;t,\,\cdot\,)$ denote its transition probability on $\Rd$. In Stratonovich form,
(\ref{FreeSDE}) is driven by the vector fields
\begin{align*}
X_k(t,x)=\sigma_k(t,x,i),\;\;1\leqslant k\leqslant m,\qquad
X_0(t,x)=b(t,x,i)-\frac12\sum_{k=1}^m D_x\sigma_k(t,x,i)\,\sigma_k(t,x,i),
\end{align*}
where the regime index is suppressed. Note that under ({\bf $H_\infty$}) the fields $X_0,\dots,X_m$ are
locally Lipschitz in $x$ and of at most linear growth, uniformly in $t$.

\begin{lem}[Fixed-regime diffusions: density and support]\label{FreeReg}
Let Assumption \ref{DRg} hold, fix $i\in\mathfrak{F}$, and suppose that Assumption \ref{Homa} holds for the regime $i$. Then:
\begin{itemize}
\item[{\rm (i)}] For all $s<t$ and $x\in\Rd$ the measure $P^i(s,x;t,\,\cdot\,)$ has a density
$p^i(s,x;t,\,\cdot\,)$ with respect to the Lebesgue measure, and for every $h>0$ the map
\begin{align*}
\R\times\Rd\times\Rd\ni(s,x,y)\longmapsto p^i(s,x;s+h,y)
\end{align*}
is continuous.
\item[{\rm (ii)}] For all $s<t$ and $x\in\Rd$ we have $\;{\rm supp}\,P^i(s,x;t,\,\cdot\,)=\Rd$.
\end{itemize}
\end{lem}

\noindent{\it Proof.} We proceed in several steps as follows:
\begin{itemize}
\item[(i)] Equation (\ref{FreeSDE}) is the auxiliary system (\ref{MarkSWA}) with the regime frozen,
so the proof of Proposition \ref{SMOOTH} (on the event of no jumps, i.e., with $j=0$) applies verbatim:
the Malliavin covariance matrix of $Z^i_{t,s}(x)$ is invertible with inverse moments of all orders, and
$P^i(s,x;t,\,\cdot\,)$ has a smooth density. For the joint continuity, fix $h>0$ and let $Y^{s,x}$ solve
\begin{align*}
\rd Y^{s,x}_\varrho=b(s+\varrho,Y^{s,x}_\varrho,i)\,\rd\varrho+\sum_{k=1}^m\sigma_k(s+\varrho,Y^{s,x}_\varrho,i)\,\rd B^k_\varrho,
\qquad Y^{s,x}_0=x,\quad \varrho\in[0,h],
\end{align*}
for a fixed $m$-dimensional Brownian motion $B$, so that $Y^{s,x}_h$ has law $P^i(s,x;s+h,\,\cdot\,)$.
By the integration by parts formula of the Malliavin calculus (e.g., \cite[Proposition 2.1.5]{Nualartbook})
\begin{align}\label{IBPdens}
p^i(s,x;s+h,y)=\E\Big[\I_{\{Y^{s,x}_h>y\}}\,H^{s,x}\Big],
\end{align}
where $\{Y>y\}=\{Y^1>y^1,\dots,Y^d>y^d\}$ and $H^{s,x}$ is a random variable built from the Malliavin
derivatives of $Y^{s,x}_h$ up to order $d+1$ and from the inverse of its Malliavin covariance matrix.
Under ({\bf $H_\infty$}) and (\ref{Hom3}) the coefficients and all their $x$-derivatives are continuous in
$(t,x)$, so $(s,x)\mapsto Y^{s,x}_h$ is continuous in $\mathbb{D}^{k,p}$ for all $k,p$, and the bounds in
Lemmas \ref{3,6}, \ref{MalliDflow} and Proposition \ref{SMOOTH} are uniform for $(s,x)$ in compact sets.
Hence $(s,x)\mapsto H^{s,x}$ is continuous in $L^2(\Om)$. If $(s_n,x_n,y_n)\to(s,x,y)$, then
$\I_{\{Y^{s_n,x_n}_h>y_n\}}\to\I_{\{Y^{s,x}_h>y\}}$ in probability, because $Y^{s_n,x_n}_h\to Y^{s,x}_h$ in
probability and $\p(Y^{s,x,\ell}_h=y^\ell)=0$ for each component $\ell$ (the law of $Y^{s,x}_h$ has a density).
Passing to the limit in (\ref{IBPdens}) gives the claim; see also
\cite{KusuokaStroock85, CattiauxMesnager02, HLT17} for the time-inhomogeneous hypoelliptic setting.

\item[(ii)] {\it Step 1 (reduction to a control problem).} For $u\in L^2([s,t];\R^m)$ let $z^u$ solve
\begin{align*}
\dot z^u(r)=X_0(r,z^u(r))+\sum_{k=1}^m u_k(r)X_k(r,z^u(r)),\qquad z^u(s)=x .
\end{align*}
By the support theorem of Stroock and Varadhan \cite{StroockVaradhan72}, in its version for
time-dependent and unbounded coefficients\footnote{Only bounded coefficients are in fact needed for (\ref{SuppThm}): modifying $b,\sigma$ outside a ball
containing the $\delta$-neighbourhood of $z^u([s,t])$ changes neither $z^u$ nor the event in
(\ref{SuppThm}).}  \cite{GyongyProhle90}, for every such $u$ and every $\delta>0$
\begin{align}\label{SuppThm}
\p\Big(\sup_{s\leqslant r\leqslant t}\big|Z^i_{r,s}(x)-z^u(r)\big|<\delta\Big)>0 .
\end{align}
Consequently, it suffices to show that every $y\in\Rd$ is a limit of endpoints $z^u(t)$.

\smallskip
{\it Step 2 (free drift).} Let $\Phi_{r_1,r_2}$ denote the flow of the ODE $\dot z=X_0(r,z)$, which is
globally defined since $X_0$ is locally Lipschitz with at most linear growth. Fix $y\in\Rd$ and
$\varepsilon\in(0,\min\{1,t-s\})$, take $u=0$ on $[s,t-\varepsilon]$ and set
\begin{align*}
a_\varepsilon:=z^u(t-\varepsilon)=\Phi_{s,t-\varepsilon}(x),\qquad a_0:=\Phi_{s,t}(x).
\end{align*}

\smallskip
{\it Step 3 (Chow--Rashevskii at the frozen time $t$).} By (\ref{Hom2}), the smooth vector fields
$X_k(t,\,\cdot\,)=\sigma_k(t,\,\cdot\,,i)$, $1\leqslant k\leqslant m$, together with their iterated Lie brackets
span $\Rd$ at every point. By the Chow--Rashevskii theorem \cite{Chow39,Rashevskii38} there is a
piecewise constant control $v:[0,1]\to\R^m$ such that the solution of
\begin{align*}
\frac{\rd w}{\rd\varsigma}=\sum_{k=1}^m v_k(\varsigma)X_k(t,w(\varsigma)),\qquad w(0)=a_0,
\end{align*}
satisfies $w(1)=y$.

\smallskip
{\it Step 4 (compressed control).} On $[t-\varepsilon,t]$ set
$u_k(r)=\varepsilon^{-1}v_k\big((r-t+\varepsilon)/\varepsilon\big)$. Then
$\zeta^\varepsilon(\varsigma):=z^u(t-\varepsilon+\varepsilon\varsigma)$, $\varsigma\in[0,1]$, solves
\begin{align*}
\frac{\rd\zeta^\varepsilon}{\rd\varsigma}=F_\varepsilon(\varsigma,\zeta^\varepsilon),\qquad
F_\varepsilon(\varsigma,\zeta)=\varepsilon X_0(t-\varepsilon+\varepsilon\varsigma,\zeta)
+\sum_{k=1}^m v_k(\varsigma)X_k(t-\varepsilon+\varepsilon\varsigma,\zeta),\qquad \zeta^\varepsilon(0)=a_\varepsilon .
\end{align*}

\smallskip
{\it Step 5 (Gronwall lemma).} Let $\mathcal{K}\subset\Rd$ be the closed $1$-neighbourhood of
$w([0,1])\cup\{\Phi_{s,r}(x): t-1\leqslant r\leqslant t\}$, which is compact, and set
\begin{align*}
M_0:=\!\!\sup_{[t-1,t]\times\mathcal{K}}\!|X_0|,\qquad
L:=\!\!\sup_{[t-1,t]\times\mathcal{K}}\!\Big(\|D_xX_0\|+\|v\|_\infty\sum_{k=1}^m\|D_xX_k\|\Big),
\end{align*}
\begin{align*}
\eta(\varepsilon):=\varepsilon M_0+\|v\|_\infty\sum_{k=1}^m\sup_{\varsigma\in[0,1]}
\big|X_k(t-\varepsilon+\varepsilon\varsigma,w(\varsigma))-X_k(t,w(\varsigma))\big| .
\end{align*}
Then $|a_\varepsilon-a_0|\leqslant\varepsilon M_0$, and $\eta(\varepsilon)\to0$ as $\varepsilon\to0$ by the
uniform continuity of $X_k$ on $[t-1,t]\times w([0,1])$. As long as $\zeta^\varepsilon$ stays in
$\mathcal{K}$, the difference $e:=\zeta^\varepsilon-w$ satisfies
\begin{align*}
|e(\varsigma)|\leqslant \varepsilon M_0+\eta(\varepsilon)+L\int_0^\varsigma|e(\varsigma')|\,\rd\varsigma',
\quad\text{hence}\quad
|e(\varsigma)|\leqslant e^{L}\big(\varepsilon M_0+\eta(\varepsilon)\big).
\end{align*}
For $\varepsilon$ small the right-hand side is smaller than $1$, so $\zeta^\varepsilon$ cannot leave
$\mathcal{K}$ on $[0,1]$ and the estimate holds on the whole interval. In particular
$|z^u(t)-y|=|\zeta^\varepsilon(1)-w(1)|\to0$ as $\varepsilon\to0$, which together with (\ref{SuppThm})
shows that $P^i(s,x;t,B_\delta(y))>0$ for all $\delta>0$. 
\end{itemize}
\qed

\begin{rem}\rm
Only the bracket condition (\ref{Hom2}) at the terminal time $t$ of the kernel is used in part (ii); note
that (\ref{Hom2}) involves the diffusion fields $\sigma_k(t,\,\cdot\,,i)$ only, with brackets computed at
frozen time, which is exactly what makes the time-compression argument work.
\end{rem}
\begin{rem}[Lemma \ref{FreeReg} under local bounds]\rm\label{FreeRegLoc}
Lemma \ref{FreeReg} remains valid if ({\bf $H_\infty$}) for the drift is replaced by ({\bf $H^{\rm loc}_\infty$}) of
\S\ref{ss_local}. Part (ii) uses only local bounds (see the footnote to (\ref{SuppThm})). For part (i), the global
Malliavin bounds are replaced by H\"ormander's hypoellipticity theorem, which is a local statement: the transition density
of a non-explosive diffusion with smooth coefficients satisfying the parabolic H\"ormander condition is smooth in all its
variables \cite{Hormander67, IchiharaKunita74}, and (\ref{Hom2}) implies the parabolic condition. Non-explosion follows
from (\ref{Reg}).
\end{rem}

\begin{lem}[First-jump bounds]\label{FirstJump}
Let Assumptions \ref{Trate} and \ref{DRg} hold. Then, for all $s<t$, $x\in\Rd$, $i\neq j\in\mathfrak{F}$ and
$B\in\Bb(\Rd)$,
\begin{align}
P\big(s,x,i;t,B\times\{i\}\big)&\geqslant e^{-\bar\gamma(t-s)}\,P^i(s,x;t,B),\label{FJ0}\\[.2cm]
P\big(s,x,i;t,B\times\{j\}\big)&\geqslant e^{-\bar\gamma(t-s)}\int_s^t\!\int_{\Rd}P^i(s,x;r,\rd z)\,\gamma_{ij}(z)\,P^j(r,z;t,B)\,\rd r.\label{FJ1}
\end{align}
\end{lem}

\noindent{\it Proof.} We use the representation (\ref{AMarkSW}). Let
$\kappa_1:=\inf\{r>s:\alpha_{r,s}\neq i\}$ be the first jump time. By pathwise uniqueness,
$X_{r,s}(x,i)=Z^i_{r,s}(x)$ for $r\leqslant\kappa_1$, and $\kappa_1$ is the time of the first atom $(r,\zeta)$
of $N$ with $r>s$ and $\zeta\in\bigcup_{j\neq i}\Delta_{ij}(Z^i_{r,s}(x))$; the jump is to $j$ if
$\zeta\in\Delta_{ij}(Z^i_{r,s}(x))$. The intervals $\Delta_{ij}(z)$, $j\neq i$, are disjoint with lengths
$\gamma_{ij}(z)$, and $N$ is independent of $W$. Hence, conditionally on $W$,
\begin{align}\label{FJlaw}
\p\big(\kappa_1>t\,\big|\,W\big)=e^{-\int_s^tq_i(Z^i_{r,s})\rd r},\qquad
\p\big(\kappa_1\in\rd r,\;\alpha_{\kappa_1,s}=j\,\big|\,W\big)=\gamma_{ij}(Z^i_{r,s})\,e^{-\int_s^rq_i(Z^i_{u,s})\rd u}\,\rd r .
\end{align}
Since $q_i\leqslant\bar\gamma$, the first identity gives
\begin{align*}
P\big(s,x,i;t,B\times\{i\}\big)\geqslant\p\big(Z^i_{t,s}(x)\in B,\;\kappa_1>t\big)
=\E\Big[\I_B(Z^i_{t,s}(x))\,e^{-\int_s^tq_i(Z^i_{r,s})\rd r}\Big]\geqslant e^{-\bar\gamma(t-s)}P^i(s,x;t,B),
\end{align*}
which is (\ref{FJ0}). For (\ref{FJ1}) we apply the strong Markov property at $\kappa_1$, then (\ref{FJ0})
started from $(\kappa_1,X_{\kappa_1,s},j)$, and finally the second identity in (\ref{FJlaw}):
\begin{align*}
P\big(s,x,i;t,B\times\{j\}\big)
&\geqslant\E\Big[\I_{\{\kappa_1<t,\;\alpha_{\kappa_1,s}=j\}}\,P\big(\kappa_1,X_{\kappa_1,s},j;t,B\times\{j\}\big)\Big]\\
&\geqslant\E\Big[\int_s^t\gamma_{ij}(Z^i_{r,s})\,e^{-\int_s^rq_i(Z^i_{u,s})\rd u}\,e^{-\bar\gamma(t-r)}\,P^j(r,Z^i_{r,s};t,B)\,\rd r\Big]\\
&\geqslant e^{-\bar\gamma(t-s)}\int_s^t\!\int_{\Rd}P^i(s,x;r,\rd z)\,\gamma_{ij}(z)\,P^j(r,z;t,B)\,\rd r .
\end{align*}
\qed

\begin{prop}[Absolute continuity]\label{HAbsCont}
Let Assumptions \ref{Trate}, \ref{DRg} and \ref{Homa} hold. Then, for all $s<t$ and
$(x,i)\in\Rd\times\mathfrak{F}$, the transition probability $P(s,x,i;t,\,\cdot\,)$ of the hybrid system
(\ref{AMarkSW}) is absolutely continuous with respect to $\mu=\lambda\otimes\#$; we denote its density
by $p(s,x,i;t,y,j)$.
\end{prop}

\noindent{\it Proof.} Let $B\in\Bb(\Rd)$ with $\lambda(B)=0$ and $j\in\mathfrak{F}$; we show
$P(s,x,i;t,B\times\{j\})=0$. Let $\kappa_0=s<\kappa_1<\kappa_2<\dots$ be the successive jump times of
$(\alpha_{r,s})_{r\geqslant s}$. Since the jump times are atoms of $N$ in $(s,\infty)\times[0,\mathcal{N}\bar\gamma)$,
only finitely many of them lie in $(s,t]$, and $\p(\kappa_n=t)=0$ for all $n\geqslant1$. On the event
that exactly $n$ jumps occur in $(s,t]$ and $\alpha_{t,s}=j$ we have $\kappa_n<t$, $\alpha_{\kappa_n,s}=j$,
and $X_{t,s}=Z^j_{t,\kappa_n}(X_{\kappa_n,s})$. By the strong Markov property at $\kappa_n$ and
Lemma \ref{FreeReg}(i),
\begin{align*}
\p\big(X_{t,s}\in B,\;\alpha_{t,s}=j,\;n\text{ jumps in }(s,t]\big)
\leqslant\E\Big[\I_{\{\kappa_n<t\}}\,P^j\big(\kappa_n,X_{\kappa_n,s};t,B\big)\Big]=0,
\end{align*}
since $P^j(r,z;t,\,\cdot\,)\ll\lambda$ for every $r<t$. Summing over $n\geqslant0$ gives the claim. \qed

\begin{prop}[Irreducibility]\label{HIrred}
Let Assumptions \ref{Trate} and \ref{DRg} hold, let $O\subseteq\Rd$ be open and nonempty, and
let $j\in\mathfrak{F}$ be a regime for which Assumption \ref{Homa} holds. Then:
\begin{itemize}
\item[{\rm (i)}] $P\big(s,x,i;t,O\times\{j\}\big)>0$ for all $s<t$ and all $(x,i)\in\Rd\times\mathfrak{F}$.
\item[{\rm (ii)}] For every $a>0$ and all compact sets $K\subset\Rd$, $J\subset\R$,
\begin{align*}
\inf\Big\{P\big(s,x,i;s+a,O\times\{j\}\big):\;s\in J,\;x\in K,\;i\in\mathfrak{F}\Big\}>0 .
\end{align*}
\end{itemize}
\end{prop}

\noindent{\it Proof.} We split the proof as follows:
\begin{itemize}
\item[(i)] If $j=i$, the claim follows from (\ref{FJ0}) and Lemma \ref{FreeReg}(ii). If $j\neq i$,
we use (\ref{FJ1}): for every $r\in(s,t)$ and $z\in\Rd$ we have $P^j(r,z;t,O)>0$ by Lemma \ref{FreeReg}(ii)
and $\gamma_{ij}(z)>0$ by Assumption \ref{Trate}(i), so the integrand in (\ref{FJ1}) is strictly positive
and $P^i(s,x;r,\,\cdot\,)$ is a probability measure; hence the right-hand side of (\ref{FJ1}) is strictly positive.

\item[(ii)] By Lemma \ref{FirstJump}, $P(s,x,i;s+a,O\times\{j\})\geqslant e^{-\bar\gamma a}\,\Psi_{ij}(s,x)$, where
\begin{align*}
\Psi_{jj}(s,x)&:=P^j(s,x;s+a,O),\qquad \\[.2cm]
\Psi_{ij}(s,x)&:=\int_0^a\!\int_{\Rd}P^i(s,x;s+\varrho,\rd z)\,\gamma_{ij}(z)\,P^j(s+\varrho,z;s+a,O)\,\rd\varrho,\quad i\neq j .
\end{align*}
By part (i) and its proof, $\Psi_{ij}>0$ everywhere. Since $\mathfrak{F}$ is finite and $J\times K$ is compact, it
suffices to show that each $\Psi_{ij}$ is lower semicontinuous on $\R\times\Rd$. With $Y^{s,x}$ as in the proof
of Lemma \ref{FreeReg}(i) (for regime $i$, on $[0,a]$), the standard $L^2$-stability of SDEs with respect to the
initial condition and the coefficients shows that $(s,x)\mapsto Y^{s,x}_\varrho$ is continuous in probability
for every $\varrho\in[0,a]$. In particular $(s,x)\mapsto P^i(s,x;s+\varrho,\,\cdot\,)$ is weakly continuous, and
$(s,x)\mapsto P^i(s,x;s+\varrho,O)$ is lower semicontinuous for open $O$ by the portmanteau theorem; this
settles $\Psi_{jj}$ and shows that, for fixed $\varrho\in[0,a)$,
\begin{align*}
f_\varrho(s,z):=\gamma_{ij}(z)\,P^j\big(s+\varrho,z;(s+\varrho)+(a-\varrho),O\big)
\end{align*}
is nonnegative and lower semicontinuous in $(s,z)$. Now let $(s_n,x_n)\to(s,x)$. Along a subsequence
$Y^{s_n,x_n}_\varrho\to Y^{s,x}_\varrho$ almost surely, so by Fatou's lemma and the lower semicontinuity of~$f_\varrho$,
\begin{align*}
\liminf_{n\to\infty}\E\big[f_\varrho\big(s_n,Y^{s_n,x_n}_\varrho\big)\big]\geqslant\E\big[f_\varrho\big(s,Y^{s,x}_\varrho\big)\big],
\end{align*}
and since every subsequence has a further subsequence with this property, the inequality holds for the full
sequence. A second application of Fatou's lemma, in $\varrho\in[0,a]$, gives
$\liminf_n\Psi_{ij}(s_n,x_n)\geqslant\Psi_{ij}(s,x)$. 
\end{itemize}
\qed

\subsection{Minorisation and regularity}\label{ss_minor}

\begin{definition}[Small set or minorisation condition \cite{Mattingly02}]
A Borel set $\bar A\in\Bb(\Rd)\otimes\Bb(\mathfrak{F})$ is a {\it small set}\footnote{We follow the terminology of \cite{MeynTweedie09}: ``petite'' refers to the weaker notion in which $P(s,x,i;s+T,\cdot)$ is replaced by an average over a sampling distribution of times.} for the Markov evolution
$(\mathcal{P}_{t,s})_{t\geqslant s}$ at the initial time $s$ if there exist $T>0$, $\eta>0$ and a probability
measure $\nu\in\mathcal{P}(\Rd\times\mathfrak{F})$ such that
\begin{align*}
P\big(s,x,i;s+T,\bar B\big)\geqslant\eta\,\nu(\bar B)\qquad\forall\;\bar B\in\Bb(\Rd)\otimes\Bb(\mathfrak{F}),\;\;(x,i)\in\bar A.
\end{align*}
\end{definition}

\noindent The following lemma is the analogue of Lemma 2.3 in \cite{Mattingly02}. In \cite{Mattingly02} the
reachability of a neighbourhood of some point and the existence of a jointly continuous transition density
are assumptions; here they are consequences of Proposition \ref{HIrred} and Lemma \ref{FreeReg}, respectively.

\begin{lem}[Minorisation]\label{NAMinor}
Let Assumptions \ref{Trate} and \ref{DRg} hold, and let $i_*\in\mathfrak{F}$ be a regime for which Assumption \ref{Homa} holds. Let $K\subset\Rd$ be compact, let
$O\subseteq\Rd$ be open and nonempty, and let $T>0$ and $s_0\in\R$. Then there exist $\delta>0$, $\eta>0$
and an open ball $B\subset O$ such that, with
\begin{align*}
\nu(A\times C):=\frac{\lambda(A\cap B)}{\lambda(B)}\,\I_C(i_*),\qquad A\in\Bb(\Rd),\;\;C\subseteq\mathfrak{F}
\end{align*}
$($the normalised Lebesgue measure on $B\times\{i_*\})$, we have
\begin{align}\label{MinorEq}
P\big(s,x,i;s+T,\bar B\big)\geqslant\eta\,\nu(\bar B)\qquad
\forall\;\bar B\in\Bb(\Rd)\otimes\Bb(\mathfrak{F}),\;\;(x,i)\in K\times\mathfrak{F},\;\;|s-s_0|\leqslant\delta .
\end{align}
In particular, if $K$ has nonempty interior and $O={\rm int}(K)$, then $\nu\big((K\times\mathfrak{F})^c\big)=0$ and
$\nu(K\times\mathfrak{F})=1$.
\end{lem}

\noindent{\it Proof.} Set $h:=T/2$ and $g(u,z,y):=p^{i_*}(u-h,z;u,y)$, which is continuous on $\R\times\Rd\times\Rd$
by Lemma \ref{FreeReg}(i). Fix any $z_0\in\Rd$ and put $u_0:=s_0+T$. Since
${\rm supp}\,P^{i_*}(u_0-h,z_0;u_0,\,\cdot\,)=\Rd$ by Lemma \ref{FreeReg}(ii), the density $g(u_0,z_0,\,\cdot\,)$ cannot
vanish identically on $O$, so there is $y_0\in O$ with $g(u_0,z_0,y_0)>0$. By continuity there exist
$c>0$, $\delta>0$ and $\rho>0$ such that $B:=B_\rho(y_0)\subset O$ and, with $D:=B_\rho(z_0)$,
\begin{align}\label{gLower}
g(u,z,y)\geqslant c\qquad\text{for all}\;\;|u-u_0|\leqslant\delta,\;\;z\in D,\;\;y\in B .
\end{align}
By Proposition \ref{HIrred}(ii), applied with $a=h$, the open set $D$, $j=i_*$ and $J=[s_0-\delta,s_0+\delta]$,
\begin{align}\label{kLower}
\varkappa:=\inf\Big\{P\big(s,x,i;s+h,D\times\{i_*\}\big):\;|s-s_0|\leqslant\delta,\;x\in K,\;i\in\mathfrak{F}\Big\}>0 .
\end{align}
Now let $|s-s_0|\leqslant\delta$, $(x,i)\in K\times\mathfrak{F}$ and $A\in\Bb(\Rd)$. By the Chapman--Kolmogorov
equation, the bound (\ref{FJ0}) for regime $i_*$ on $[s+h,s+T]$, and (\ref{gLower})--(\ref{kLower}),
\begin{align*}
P\big(s,x,i;s+T,A\times\{i_*\}\big)
&\geqslant\int_{D}P\big(s,x,i;s+h,\rd z\times\{i_*\}\big)\,P\big(s+h,z,i_*;s+T,A\times\{i_*\}\big)\\[.1cm]
&\geqslant e^{-\bar\gamma h}\int_{D}P\big(s,x,i;s+h,\rd z\times\{i_*\}\big)\int_{A\cap B}g(s+T,z,y)\,\rd y\\[.1cm]
&\geqslant e^{-\bar\gamma h}\,\varkappa\,c\;\lambda(A\cap B).
\end{align*}
Hence (\ref{MinorEq}) holds with $\eta:=e^{-\bar\gamma T/2}\,\varkappa\,c\,\lambda(B)$, since
$P(s,x,i;s+T,\bar B)\geqslant P\big(s,x,i;s+T,\bar B\cap(\Rd\times\{i_*\})\big)$ for every
$\bar B\in\Bb(\Rd)\otimes\Bb(\mathfrak{F})$. \qed

\begin{cor}\label{NAMinorCor}
Under the assumptions of Lemma \ref{NAMinor}, for every compact $K\subset\Rd$ and $T>0$ there exist $\eta>0$
and finitely many probability measures $\nu_1,\dots,\nu_n$ on $\Rd\times\mathfrak{F}$, each of the form given in
Lemma \ref{NAMinor}, such that for every $s\in\R$ there is $\ell\in\{1,\dots,n\}$ with
\begin{align*}
P\big(s,x,i;s+T,\,\cdot\,\big)\geqslant\eta\,\nu_\ell(\,\cdot\,)\qquad\forall\;(x,i)\in K\times\mathfrak{F}.
\end{align*}
In particular, $K\times\mathfrak{F}$ is a small set at every initial time $s$, with constants $T,\eta$ independent of $s$.
\end{cor}

\noindent{\it Proof.} Cover $[0,\tau]$ by finitely many of the intervals $(s_0-\delta,s_0+\delta)$ provided by
Lemma \ref{NAMinor}, take $\eta$ to be the smallest of the corresponding constants, and use
$P(s+\tau,x,i;t+\tau,\,\cdot\,)=P(s,x,i;t,\,\cdot\,)$ (Proposition \ref{per_evol}). \qed

\begin{rem}\rm
The minorising measure in Lemma \ref{NAMinor} is only locally independent of the initial time $s$. A single
measure $\nu$ valid for all $s\in[0,\tau]$ would follow from the strict positivity
$p^{i_*}(s,x;t,y)>0$ for all $x,y$, which is expected when Assumption \ref{Homa} holds for the regime $i_*$ (strong maximum principle of Bony,
or the positivity criterion of Ben Arous and L\'eandre), but is not needed in what follows.
\end{rem}

\begin{definition}[Regular Markov evolution \cite{Hasm80, Daprato11}]
A Markov evolution $(\mathcal{P}_{t,s})_{t\geqslant s}$ on $\Rd\times\mathfrak{F}$ is {\it regular} if, for all
$s<t$ and $\bar E\in\Bb(\Rd)\otimes\Bb(\mathfrak{F})$, $\;\mathcal{P}_{t,s}\,\I_{\bar E}(x_0,i_0)=P(s,x_0,i_0;t,\bar E)>0$
for some $(x_0,i_0)\in\Rd\times\mathfrak{F}$ implies that $P(s,x,i;t,\bar E)>0$ for all $(x,i)\in\Rd\times\mathfrak{F}$.
\end{definition}

\begin{prop}[Regularity of $(\mathcal{P}_{t,s})_{t\geqslant s}$]\label{HRegular}
Suppose that Assumptions \ref{Trate}, \ref{DRg} and \ref{Homa} hold. Then, the Markov evolution
$(\mathcal{P}_{t,s})_{t\geqslant s}$ induced by the solution of the hybrid SDE (\ref{MarkSW}) is regular.
\end{prop}

\noindent{\it Proof.} Let $s<t$, $\bar E\in\Bb(\Rd)\otimes\Bb(\mathfrak{F})$, and suppose that
$P(s,x_0,i_0;t,\bar E)>0$ for some $(x_0,i_0)\in\Rd\times\mathfrak{F}$. Fix $u\in(0,t-s)$. By the
Chapman--Kolmogorov equation,
\begin{align*}
0<P(s,x_0,i_0;t,\bar E)=\sum_{j\in\mathfrak{F}}\int_{\Rd}P(s+u,y,j;t,\bar E)\,P\big(s,x_0,i_0;s+u,\rd y\times\{j\}\big),
\end{align*}
so there exist $j_0\in\mathfrak{F}$ and $y_0\in\Rd$ such that $P(s+u,y_0,j_0;t,\bar E)>0$. By the strong Feller
property (Propositions \ref{Strong Feller} and \ref{Pevol_tau}), the function
$y\mapsto P(s+u,y,j_0;t,\bar E)=\mathcal{P}_{t,s+u}\,\I_{\bar E}(y,j_0)$ is continuous, so there is $r>0$ such that
\begin{align*}
P(s+u,y,j_0;t,\bar E)>0\qquad\text{for all}\;\;y\in B_r(y_0).
\end{align*}
Now let $(x,i)\in\Rd\times\mathfrak{F}$ be arbitrary. By Proposition \ref{HIrred}(i),
$P\big(s,x,i;s+u,B_r(y_0)\times\{j_0\}\big)>0$, and therefore
\begin{align*}
P(s,x,i;t,\bar E)\geqslant\int_{B_r(y_0)}P(s+u,y,j_0;t,\bar E)\,P\big(s,x,i;s+u,\rd y\times\{j_0\}\big)>0,
\end{align*}
as the integral of a strictly positive function with respect to a measure of positive mass. Hence
$(\mathcal{P}_{t,s})_{t\geqslant s}$ is regular. \qed

\subsection{Lyapunov condition and tightness}\label{ss_lyap}
\begin{definition}[Lyapunov function \cite{Hairer15}] A Lyapunov function for a Markov semigroup $(\tilde\PT_{t})_{t\geqslant 0}$ over the space $ [0, \tau]\times\Rd\times \mathfrak{F}$ is a function $V: [0, \tau]\times \Rd\times \mathfrak{F}\rightarrow [0, \infty]$ that  is integrable with respect to $\tilde{P}((s,x),i, t, \,\cdot\,)$ for every $(s,x,i)\in [0, \tau]\times \Rd\times \mathfrak{F}$ and $t>0$, and such that there exist constants ${C_V, \beta, K_{V}>0}$ verifying
\begin{align*}
\tilde \PT_{t}V(s,x,i) = \sum_{j\in F}\int_{[0, \tau]\times\Rd} V(r, y, j) \tilde{P}((s,x),i, \rd r \rd y\times\{j\})\leqslant C_Ve^{-\beta t}\,V(s, x, i)+ K_{V}
\end{align*}
for all $(s, x, i)\in [0, \tau]\times\Rd\times \mathfrak{F}$ and $t\geqslant 0.$
\end{definition}

Next,  recall the notion of the {\it M-matrix} and its characterisation.
\begin{definition}[M-matrix cf.~\cite{Mao99, Shao14}]
A square matrix $A = (a_{ij})_{(i,j)\in N\times N}$  is a nonsingular {\it M-matrix} if $A$ can be written in the form $c I-B,$ where $B$ is a square matrix with non-negative entries and $c>\rho(B),$ where $\rho(B)$ is the spectral radius \footnote{Let $\lambda_1,\lambda_2,\cdots, \lambda_N$ be eigenvalues of the $N\times N$ matrix $B$, the {\it spectral radius} of $B$ denoted by $\rho(B)$ is defined as $\rho(B) = \max\{|\lambda_1|, |\lambda_2|, \cdots, |\lambda_N|\}$ or $\displaystyle \rho(B)= \lim_{k\rightarrow\infty}\|B^k\|^{1/k}$.} of $B$ and $I$ is an identity matrix.  
\end{definition}

It follows that a nonsingular M-matrix $A$ has non-positive off-diagonal and positive diagonal entries; i.e., $a_{ii}>0$ while $a_{ij}\leqslant 0, \; i\neq j.$ In particular, $A\in Z^{N\times N}:= \{A=(a_{ij})_{(i,j)\in N\times N}: a_{ij}\leqslant 0, \; i\neq j\}.$
\begin{lem}[see \cite{Shao14}]\label{MMAT}
If $A\in Z^{N\times N},$ then the following statements are equivalent:
\btm
\item[(i)] $A$ is a nonsingular $M$-matrix.
\item[(ii)] $A$ is semipositive, i.e., there exists $\xi\in(0,\infty)^N$ with $A\xi\in(0,\infty)^N$.
\item[(iii)] $A^{-1}$ exists and has nonnegative entries.
\item[(iv)] All the leading principal minors of $A$ are positive; i.e.,  $\det(P_k)>0,$ for all $k=1,2,\cdots, N,$ where 
\begin{align*}
P_k= \begin{pmatrix}
a_{11}& \cdots & a_{1k}\\
\vdots & \cdots &\vdots\\
a_{k1}&\cdots & a_{kk}
\end{pmatrix}.
\end{align*}
\item[(v)] The new matrix formed by switching the $ith$ row of $A$ with its $jth$ row and its $ith$ column with the $jth$ column is a nonsingular M-matrix.
\etm
\end{lem}
In what follows we use the extreme values of the switching rates,
\begin{align*}
\underline\gamma_{ij}:=\inf_{x\in\Rd}\gamma_{ij}(x)\geqslant0,\qquad
\bar\gamma_{ij}:=\sup_{x\in\Rd}\gamma_{ij}(x)\leqslant\bar\gamma,\qquad i\neq j,
\end{align*}
and $(a)^+:=\max\{a,0\}$.

\begin{Assum}[Dissipativity on average]\label{LyapA}
There exist $p\geqslant2$ and $\xi=(\xi_1,\dots,\xi_{\mathcal{N}})\in(0,\infty)^{\mathcal{N}}$ such that
\begin{align}\label{LyapCond}
\kappa_p:=\min_{i\in\mathfrak{F}}\;\inf_{t\in[0,\tau]}\Big(p\,\eta^i(t)\,\xi_i
-\sum_{j\neq i}\Big[\bar\gamma_{ij}\,(\xi_j-\xi_i)^+-\underline\gamma_{ij}\,(\xi_i-\xi_j)^+\Big]\Big)>0 .
\end{align}
\end{Assum}

\begin{rem}[M-matrix formulation]\rm\label{LyapRem}
If the rates do not depend on $x$, i.e.~$\gamma_{ij}(x)\equiv\gamma_{ij}$, then $\bar\gamma_{ij}=\underline\gamma_{ij}=\gamma_{ij}$, the
bracket in (\ref{LyapCond}) equals $\sum_{j\neq i}\gamma_{ij}(\xi_j-\xi_i)=(\Gamma\xi)_i$, with $\Gamma$ the generator
($\gamma_{ii}=-\sum_{j\neq i}\gamma_{ij}$), and (\ref{LyapCond}) reads
\begin{align}\label{ConMatrixNew}
\mathcal{A}(t,p)\,\xi\gg0\quad\text{uniformly in }t\in[0,\tau],\qquad
\mathcal{A}(t,p):={\rm diag}\big(p\eta^1(t),\dots,p\eta^{\mathcal{N}}(t)\big)-\Gamma .
\end{align}
Since $\mathcal{A}(t,p)\in Z^{\mathcal{N}\times\mathcal{N}}$, Lemma \ref{MMAT}(ii) shows that for each fixed $t$ the existence of
such a $\xi$ is equivalent to $\mathcal{A}(t,p)$ being a nonsingular M-matrix; Assumption \ref{LyapA} asks in addition for a
{\it common} vector $\xi$ for all $t\in[0,\tau]$ (by continuity and periodicity, the infimum over $t$ is then attained and
positive). A $t$-dependent, $\tau$-periodic $C^1$ choice $\xi(t)$ is also possible at the cost of the extra term
$\dot\xi_i(t)|x|^p$ in the proof of Proposition \ref{Tight}. For $x$-dependent rates, (\ref{LyapCond}) is the natural
replacement: increases of the Lyapunov weight are charged at the maximal rate and decreases at the minimal rate.

Individual regimes need not be dissipative. For example, let $\mathcal{N}=2$, $\eta^1\equiv-a<0$, $\eta^2\equiv b>0$
and constant rates $\gamma_{12}=q_1$, $\gamma_{21}=q_2$. Then
\begin{equation}
\mathcal{A}=\begin{pmatrix}-pa+q_1&-q_1\\-q_2&pb+q_2\end{pmatrix},
\end{equation}
 and by Lemma \ref{MMAT}(iv) it is a nonsingular
M-matrix iff $q_1>pa$ and $\det\mathcal{A}=p\,(q_1b-a\,q_2-p\,ab)>0$, i.e.~iff the unstable regime is left fast enough. The
latter condition sharpens the averaged condition $\pi_1(-a)+\pi_2b>0$, where $\pi=(q_2,q_1)/(q_1+q_2)$ is the
stationary law of the switching process, by the finite-switching-speed correction $-p\,ab$.
\end{rem}

\begin{prop}[Lyapunov bound and tightness]\label{Tight}
Let Assumptions \ref{Trate}, \ref{DRg} and \ref{LyapA} hold, with $p$ and $\xi$ as in Assumption \ref{LyapA}, and set
\begin{align*}
V(x,i):=\xi_i\,|x|^p,\qquad (x,i)\in\Rd\times\mathfrak{F},
\end{align*}
regarded also as a function on $[0,\tau]\times\Rd\times\mathfrak{F}$ that does not depend on the time variable. Then there
exist constants $\varpi>0$ and $c_V\geqslant0$ such that, for all $s\in\R$, $t\geqslant0$ and $(x,i)\in\Rd\times\mathfrak{F}$,
\begin{align}\label{TightIneq}
\mathcal{P}_{s+t,s}V(x,i)=\E\big[V\big(Z_{s+t,s}(x,i)\big)\big]\leqslant e^{-\varpi t}\,V(x,i)+\frac{c_V}{\varpi}.
\end{align}
Consequently, for every $(s,x,i)\in[0,\tau]\times\Rd\times\mathfrak{F}$, the families
$\{\tilde P((s,x),i;t,\,\cdot\,):t\geqslant0\}$ and $\{\frac1T\int_0^T\tilde P((s,x),i;t,\,\cdot\,)\,\rd t:T>0\}$ are tight.
\end{prop}

\noindent{\it Proof.} For $f(\cdot,i)\in\mathcal{C}^2(\Rd)$ the generator of (\ref{AMarkSW}) at time $s$ is
\begin{align*}
\LG_sf(x,i)=\big\langle b(s,x,i),\nabla f(x,i)\big\rangle+\frac12{\rm Tr}\big[(\sigma\sigma^T)(s,x,i)\,\nabla^2f(x,i)\big]
+\sum_{j\neq i}\gamma_{ij}(x)\big(f(x,j)-f(x,i)\big).
\end{align*}
For $V$ we have $\nabla V=p\,\xi_i|x|^{p-2}x$ and
$\nabla^2V=p\,\xi_i\big(|x|^{p-2}I+(p-2)|x|^{p-4}xx^T\big)$, so that
${\rm Tr}[\sigma\sigma^T\nabla^2V]\leqslant p(p-1)\xi_i|x|^{p-2}\|\sigma\|^2_{\textsc{hs}}$ for $p\geqslant2$. By (\ref{Reg}),
\begin{align*}
\LG_sV(x,i)\leqslant-p\,\eta^i(s)\,\xi_i|x|^p+p\,C^i(s)\,\xi_i|x|^{p-2}+\tfrac12p(p-1)L^i_\sigma(s)\,\xi_i|x|^{p-\varepsilon}
+\sum_{j\neq i}\gamma_{ij}(x)(\xi_j-\xi_i)|x|^p .
\end{align*}
Since $\underline\gamma_{ij}\leqslant\gamma_{ij}(x)\leqslant\bar\gamma_{ij}$, we have
$\gamma_{ij}(x)(\xi_j-\xi_i)\leqslant\bar\gamma_{ij}(\xi_j-\xi_i)^+-\underline\gamma_{ij}(\xi_i-\xi_j)^+$, and hence, by
(\ref{LyapCond}),
\begin{align*}
\LG_sV(x,i)\leqslant-\kappa_p|x|^p+p\,M_C\,|x|^{p-2}+\tfrac12p(p-1)M_\sigma\,|x|^{p-\varepsilon},
\end{align*}
where $M_C:=\max_i\sup_{s}C^i(s)\xi_i$ and $M_\sigma:=\max_i\sup_sL^i_\sigma(s)\xi_i$ are finite by continuity and
$\tau$-periodicity. As $0\leqslant p-2<p$ and $0\leqslant p-\varepsilon<p$, Young's inequality gives, for every $\theta>0$, a
constant $c_\theta$ with $|x|^{p-2}+|x|^{p-\varepsilon}\leqslant\theta|x|^p+c_\theta$. Choosing $\theta$ such that
$\theta\,(pM_C+\frac12p(p-1)M_\sigma)\leqslant\kappa_p/2$, we obtain
\begin{align*}
\LG_sV(x,i)\leqslant-\frac{\kappa_p}2|x|^p+c_V\leqslant-\varpi\,V(x,i)+c_V,\qquad
\varpi:=\frac{\kappa_p}{2\max_i\xi_i},
\end{align*}
for all $s\in\R$ and $(x,i)$. Let $\tau_R:=\inf\{r\geqslant s:|X_{r,s}|\geqslant R\}$. Applying the generalised It\^o
formula (e.g.~\cite{Skorohod, Yinb10}) to $e^{\varpi(r-s)}V(Z_{r,s})$ up to $(s+t)\wedge\tau_R$,
\begin{align*}
\E\Big[e^{\varpi((s+t)\wedge\tau_R-s)}V\big(Z_{(s+t)\wedge\tau_R,s}\big)\Big]\leqslant V(x,i)+\frac{c_V}{\varpi}\big(e^{\varpi t}-1\big).
\end{align*}
Since $\tau_R\to\infty$ a.s.~as $R\to\infty$ (Proposition \ref{solns_sys_alpha}), Fatou's lemma gives (\ref{TightIneq}).

For tightness, the sets $\mathcal{K}_n:=\{(u,x,i)\in[0,\tau]\times\Rd\times\mathfrak{F}:V(x,i)\leqslant n\}$ are compact,
because $[0,\tau]$ and $\mathfrak{F}$ are compact and $\min_i\xi_i>0$. By (\ref{Ptilde}), Markov's inequality and
(\ref{TightIneq}),
\begin{align*}
\tilde P\big((s,x),i;t,\mathcal{K}_n^c\big)=P\big(s,x,i;s+t,\{V>n\}\big)\leqslant\frac1n\Big(V(x,i)+\frac{c_V}{\varpi}\Big),
\end{align*}
uniformly in $t\geqslant0$; averaging over $t\in[0,T]$ gives the same bound for the time averages. \qed
\subsection{Main result: existence, uniqueness and geometric ergodicity}\label{ss_main}

For a signed measure $\vartheta$ on $\Rd\times\mathfrak{F}$ and $V$ as in Proposition \ref{Tight} we use the
weighted total variation norm
\begin{align*}
\|\vartheta\|_V:=\sup\Big\{|\vartheta(\varphi)|:\;\varphi\;\text{measurable},\;|\varphi|\leqslant 1+V\Big\}
=\sum_{j\in\mathfrak{F}}\int_{\Rd}\big(1+V(y,j)\big)\,|\vartheta|(\rd y\times\{j\}),
\end{align*}
and, for $s\in\R$, the {\it period map} (Poincar\'e map)
\begin{align}\label{PeriodMap}
Q_s\big((x,i),\,\cdot\,\big):=P\big(s,x,i;s+\tau,\,\cdot\,\big),\qquad (x,i)\in\Rd\times\mathfrak{F},
\end{align}
which is a time-homogeneous Markov kernel on $\Rd\times\mathfrak{F}$; by Proposition \ref{per_evol},
$Q_{s+\tau}=Q_s$. For a probability measure $\vartheta$ we write $\vartheta Q_s:=\int\vartheta(\rd z)\,Q_s(z,\cdot)$ and
$\mathcal{P}^*_{t,s}\vartheta:=\int\vartheta(\rd z)\,P(s,z;t,\cdot)$.

\begin{prop}[Existence of time-periodic measures]\label{Exist}
Let Assumptions \ref{Trate}, \ref{DRg} and \ref{LyapA} hold, and let $V$, $\varpi$ and $c_V$ be as in Proposition
\ref{Tight}. Then, for every $s\in\R$, the period map $Q_s$ has an invariant probability measure $\mu_s$ with
$\mu_s(V)\leqslant c_V/\big(\varpi(1-e^{-\varpi\tau})\big)$, and there exists an evolution system of $\tau$-periodic probability
measures $(\mu_t)_{t\in\R}$ for $(\mathcal{P}_{t,s})_{t\geqslant s}$ in the sense of Definition \ref{Pmeasure}. No
hypoellipticity assumption is needed.
\end{prop}

\noindent{\it Proof.} Set $\gamma_*:=e^{-\varpi\tau}$ and $K_*:=c_V/\varpi$. By (\ref{TightIneq}) with $t=\tau$,
$Q_sV\leqslant\gamma_*V+K_*$, hence $Q_s^kV\leqslant V+K_*/(1-\gamma_*)$ for all $k\in\N$. Fix $z\in\Rd\times\mathfrak{F}$ and
let $\nu_n:=\frac1n\sum_{k=0}^{n-1}\delta_zQ_s^k$. Then $\nu_n(V)\leqslant V(z)+K_*/(1-\gamma_*)$, and since the sublevel sets of
$V$ are compact, $(\nu_n)_{n\in\N}$ is tight; let $\mu_s$ be a weak limit point. For $\varphi\in\mathrm{Lip}_b(\Rd\times\mathfrak{F})$
we have $Q_s\varphi\in\mathrm{Lip}_b$ by Corollary \ref{LipFeller}, and $|\nu_n(Q_s\varphi)-\nu_n(\varphi)|=\frac1n|\delta_zQ_s^n\varphi-\varphi(z)|
\leqslant2\|\varphi\|_\infty/n$; passing to the limit along the subsequence gives $\mu_s(Q_s\varphi)=\mu_s(\varphi)$. Since
bounded Lipschitz functions determine probability measures, $\mu_sQ_s=\mu_s$. By lower semicontinuity,
$\mu_s(V)\leqslant V(z)+K_*/(1-\gamma_*)<\infty$, and integrating $Q_sV\leqslant\gamma_*V+K_*$ against $\mu_s$ gives
$\mu_s(V)\leqslant K_*/(1-\gamma_*)$.

For the periodic family, take $\mu_0$ invariant for $Q_0$ and set $\mu_t:=\mathcal{P}^*_{t,0}\mu_0$ for $t\geqslant0$. By the
Chapman--Kolmogorov equation and Proposition \ref{per_evol},
$\mu_{t+\tau}=\mathcal{P}^*_{t+\tau,\tau}\mathcal{P}^*_{\tau,0}\mu_0=\mathcal{P}^*_{t+\tau,\tau}\mu_0=\mathcal{P}^*_{t,0}\mu_0=\mu_t$, so
$t\mapsto\mu_t$ is $\tau$-periodic and extends periodically to $t\in\R$; moreover $\mu_t=\mathcal{P}^*_{t,s}\mu_s$ for
$0\leqslant s\leqslant t$, and hence, by periodicity, for all $s\leqslant t$. \qed

\begin{theorem}[Existence, uniqueness and geometric ergodicity]\label{MainThm}
Let Assumptions \ref{Trate}, \ref{DRg} and \ref{LyapA} hold, and suppose that, for some regime $i_*\in\mathfrak{F}$, Assumption \ref{Homa} holds for the regime $i_*$, either as stated or with
({\bf $H^{\rm loc}_\infty$}) of \S\ref{ss_local} in place of ({\bf $H_\infty$}) for the drift, so that drifts of
superlinear growth satisfying (\ref{Dissp})--(\ref{Reg}) are included. Let $V$ be as in Proposition \ref{Tight}. Then:
\begin{itemize}
\item[{\rm (i)}] For every $s\in\R$ the period map $Q_s$ has a unique invariant probability measure $\mu_s$, and
$\sup_{s\in\R}\mu_s(V)<\infty$.
\item[{\rm (ii)}] $(\mu_t)_{t\in\R}$ is an evolution system of time-periodic probability measures for
$(\mathcal{P}_{t,s})_{t\geqslant s}$ in the sense of Definition \ref{Pmeasure}, and it is the only one.
\item[{\rm (iii)}] There exist $C>0$ and $\lambda_*>0$, independent of $s$, such that for all $s\in\R$, $t\geqslant0$ and
$(x,i)\in\Rd\times\mathfrak{F}$
\begin{align}\label{ExpConverNew}
\big\|P\big(s,x,i;s+t,\,\cdot\,\big)-\mu_{s+t}\big\|_V\leqslant C\,e^{-\lambda_* t}\big(1+V(x,i)\big).
\end{align}
\item[{\rm (iv)}] The probability measure
$\bar{\tilde\mu}:=\frac1\tau\int_0^\tau\delta_u\otimes\mu_u\,\rd u$ on $[0,\tau]\times\Rd\times\mathfrak{F}$ is the
unique invariant probability measure of the lifted semigroup $(\tilde{\mathcal{P}}_t)_{t\geqslant0}$; in particular it is
ergodic. Moreover, for every bounded measurable $\varphi$ on $[0,\tau]\times\Rd\times\mathfrak{F}$ with
$\varphi(0,\cdot,\cdot)=\varphi(\tau,\cdot,\cdot)$, all $T>0$ and $(s,x,i)\in[0,\tau]\times\Rd\times\mathfrak{F}$,
\begin{align}\label{Cesaro}
\Big|\frac1T\int_0^T\tilde{\mathcal{P}}_t\varphi(s,x,i)\,\rd t-\langle\varphi,\bar{\tilde\mu}\rangle\Big|
\leqslant\frac{\|\varphi\|_\infty}{T}\Big(\frac{C}{\lambda_*}\big(1+V(x,i)\big)+2\tau\Big).
\end{align}
\end{itemize}
\end{theorem}

\noindent{\it Proof.} Throughout, $\varpi$ and $c_V$ are the constants of Proposition \ref{Tight}. If
({\bf $H^{\rm loc}_\infty$}) is assumed instead of ({\bf $H_\infty$}) for the drift, the argument below is unchanged, except
that the joint continuity of the fixed-regime densities in Lemma \ref{FreeReg}(i) is taken from Remark \ref{FreeRegLoc}; all other
steps use only (\ref{Reg}), the bracket condition (\ref{Hom2}) and estimates on compact sets.

\smallskip
{\it Step 1 (drift condition for $Q_s$).} By (\ref{TightIneq}) with $t=\tau$,
\begin{align}\label{DriftQ}
Q_sV\leqslant\gamma_*V+K_*,\qquad \gamma_*:=e^{-\varpi\tau}\in(0,1),\quad K_*:=c_V/\varpi,
\end{align}
for every $s\in\R$, with constants independent of $s$.

\smallskip
{\it Step 2 (minorisation on a sublevel set of $V$).} Fix $R>2K_*/(1-\gamma_*)$ and put
$K_R:=\{x\in\Rd:|x|^p\leqslant R/\min_i\xi_i\}$, which is compact, so that
$\{V\leqslant R\}\subseteq K_R\times\mathfrak{F}$. By Corollary \ref{NAMinorCor} with $K=K_R$ and $T=\tau$ there is
$\eta>0$ such that for every $s\in\R$ there is a probability measure $\nu^{(s)}$ with
\begin{align*}
Q_s(z,\,\cdot\,)\geqslant\eta\,\nu^{(s)}(\,\cdot\,)\qquad\forall\;z\in K_R\times\mathfrak{F}.
\end{align*}

\smallskip
{\it Step 3 (Harris' theorem for $Q_s$).} For $\beta>0$ let
$\rho_\beta(\vartheta_1,\vartheta_2):=\int(1+\beta V)\,\rd|\vartheta_1-\vartheta_2|$ on the space
$\mathcal{P}_V$ of probability measures integrating $V$. By Steps 1--2 and Harris' theorem in the form of
\cite[Theorem 1.3]{HairerMattinglyHarris11}, there exist $\bar\alpha\in(0,1)$ and $\beta>0$, depending only on
$(\gamma_*,K_*,R,\eta)$ and hence {\it not} on $s$, such that
\begin{align}\label{HarrisContr}
\rho_\beta(\vartheta_1Q_s,\vartheta_2Q_s)\leqslant\bar\alpha\,\rho_\beta(\vartheta_1,\vartheta_2)\qquad
\forall\;\vartheta_1,\vartheta_2\in\mathcal{P}_V,\;\;s\in\R .
\end{align}
Since $(\mathcal{P}_V,\rho_\beta)$ is complete, Banach's fixed point theorem yields a unique $\mu_s\in\mathcal{P}_V$ with
$\mu_sQ_s=\mu_s$, and integrating (\ref{DriftQ}) against $\mu_s$ gives $\mu_s(V)\leqslant K_*/(1-\gamma_*)$.
Moreover, for every $z\in\Rd\times\mathfrak{F}$,
\begin{align}\label{HarrisPoint}
\rho_\beta\big(\delta_zQ_s^n,\mu_s\big)\leqslant\bar\alpha^n\rho_\beta(\delta_z,\mu_s)
\leqslant\bar\alpha^n\Big(2+\beta V(z)+\frac{\beta K_*}{1-\gamma_*}\Big).
\end{align}
If $\pi$ is any invariant probability measure of $Q_s$ (not necessarily in $\mathcal{P}_V$), then
$\|\pi-\mu_s\|_{\textsc{tv}}\leqslant\int\|\delta_zQ_s^n-\mu_s\|_{\textsc{tv}}\,\pi(\rd z)\to0$ by (\ref{HarrisPoint}) and
dominated convergence, so $\pi=\mu_s$. This proves (i).

\smallskip
{\it Step 4 (the periodic family).} Let $s\in\R$, $t\geqslant s$ and $\vartheta:=\mathcal{P}^*_{t,s}\mu_s$. By the
Chapman--Kolmogorov equation, $\mu_sQ_s=\mu_s$ and Proposition \ref{per_evol},
\begin{align*}
\vartheta Q_t=\mathcal{P}^*_{t+\tau,s}\,\mu_s=\mathcal{P}^*_{t+\tau,s+\tau}\big(\mu_sQ_s\big)
=\mathcal{P}^*_{t+\tau,s+\tau}\,\mu_s=\mathcal{P}^*_{t,s}\,\mu_s=\vartheta,
\end{align*}
so $\vartheta$ is $Q_t$-invariant and, by (i), $\vartheta=\mu_t$. Hence $\mu_t=\mathcal{P}^*_{t,s}\mu_s$ for all
$s\leqslant t$, and $\mu_{s+\tau}=\mu_s$ because $Q_{s+\tau}=Q_s$; i.e., $(\mu_t)_{t\in\R}$ satisfies (\ref{4.1}).
Conversely, if $(\mu'_t)_{t\in\R}$ satisfies (\ref{4.1}), then $\mu'_sQ_s=\mathcal{P}^*_{s+\tau,s}\mu'_s=\mu'_{s+\tau}=\mu'_s$,
hence $\mu'_s=\mu_s$ by (i). This proves (ii).

\smallskip
{\it Step 5 (convergence at all times).} Let $t\geqslant0$ and write $t=n\tau+r$ with $n\in\N_0$, $r\in[0,\tau)$. By the
Chapman--Kolmogorov equation, Proposition \ref{per_evol} and Step 4,
\begin{align*}
P\big(s,z;s+t,\,\cdot\,\big)=\mathcal{P}^*_{s+r,s}\big(\delta_zQ_s^n\big),\qquad
\mu_{s+t}=\mathcal{P}^*_{s+r,s}\,\mu_s .
\end{align*}
By (\ref{TightIneq}), $\mathcal{P}_{s+r,s}(1+\beta V)\leqslant 1+\beta K_*+\beta V\leqslant L_*(1+\beta V)$ with
$L_*:=1+\beta K_*$, so $\rho_\beta(\mathcal{P}^*_{s+r,s}\vartheta_1,\mathcal{P}^*_{s+r,s}\vartheta_2)\leqslant
L_*\rho_\beta(\vartheta_1,\vartheta_2)$. Together with (\ref{HarrisPoint}) and
$\|\cdot\|_V\leqslant\max\{1,\beta^{-1}\}\rho_\beta$ this gives
\begin{align*}
\big\|P(s,z;s+t,\,\cdot\,)-\mu_{s+t}\big\|_V\leqslant\max\{1,\beta^{-1}\}\,L_*\,\bar\alpha^{\,n}
\Big(2+\beta V(z)+\frac{\beta K_*}{1-\gamma_*}\Big),
\end{align*}
and (\ref{ExpConverNew}) follows with $\lambda_*:=-\tau^{-1}\log\bar\alpha$, using $\bar\alpha^{\,n}\leqslant\bar\alpha^{-1}e^{-\lambda_*t}$.

\smallskip
{\it Step 6 (the lifted dynamics).} By Step 4 and Proposition \ref{P1}, $\bar{\tilde\mu}$ is invariant for
$(\tilde{\mathcal{P}}_t)_{t\geqslant0}$. Let $\bar\mu'$ be any invariant probability measure of $(\tilde{\mathcal{P}}_t)$.
Its time marginal is invariant under all rotations $u\mapsto(u+t)\bmod\tau$, hence equals $\tau^{-1}\rd u$ (cf.~the proof
of Proposition \ref{Corresp}); disintegrate $\bar\mu'(\rd u\,\rd x\,\#(\rd i))=\tau^{-1}\rd u\,\mu'_u(\rd x\,\#(\rd i))$. For
$g(u,x,i)=\psi(u)\varphi(x,i)$ with $\psi,\varphi$ bounded measurable, (\ref{Ptilde}) gives
$\tilde{\mathcal{P}}_\tau g(u,x,i)=\psi(u)\,(Q_u\varphi)(x,i)$, so invariance of $\bar\mu'$ under $\tilde{\mathcal{P}}_\tau$ yields
\begin{align*}
\int_0^\tau\psi(u)\Big[\mu'_u(Q_u\varphi)-\mu'_u(\varphi)\Big]\rd u=0\qquad\text{for all bounded measurable }\psi .
\end{align*}
Letting $\varphi$ range over a countable measure-determining class, $\mu'_uQ_u=\mu'_u$ for a.e.~$u\in[0,\tau]$, hence
$\mu'_u=\mu_u$ for a.e.~$u$ by (i), and $\bar\mu'=\bar{\tilde\mu}$. A unique invariant probability measure is ergodic
(it is an extremal point of the convex set of invariant measures).

Finally, by (\ref{Ptilde}), $\tilde{\mathcal{P}}_t\varphi(s,x,i)=\int\varphi\big((s+t)\bmod\tau,\,\cdot\,\big)\,
\rd P(s,x,i;s+t,\,\cdot\,)$. By (\ref{ExpConverNew}) (note $|\varphi|\leqslant\|\varphi\|_\infty(1+V)$) this differs from
$g(s+t):=\mu_{s+t}\big(\varphi((s+t)\bmod\tau,\,\cdot\,)\big)$ by at most $\|\varphi\|_\infty Ce^{-\lambda_*t}(1+V(x,i))$.
Since $g$ is $\tau$-periodic with $\frac1\tau\int_0^\tau g(u)\,\rd u=\langle\varphi,\bar{\tilde\mu}\rangle$ and
$|g|\leqslant\|\varphi\|_\infty$, splitting $[s,s+T]$ into full periods and a remainder of length less than $\tau$ gives
$\big|\frac1T\int_0^Tg(s+t)\,\rd t-\langle\varphi,\bar{\tilde\mu}\rangle\big|\leqslant2\tau\|\varphi\|_\infty/T$, and
(\ref{Cesaro}) follows. \qed

\begin{rem}\rm\label{RemMain}
\begin{itemize}
\item[(a)] For a fixed initial point, $\tilde P\big((s,x),i;t,\,\cdot\,\big)$ has time marginal $\delta_{(s+t)\bmod\tau}$,
which rotates around the circle and does not converge as $t\to\infty$. Hence
$\tilde{\mathcal{P}}_t\varphi(s,x,i)\not\to\langle\varphi,\bar{\tilde\mu}\rangle$ in general, and convergence for the lifted
dynamics holds only in the Ces\`aro sense (\ref{Cesaro}). The natural pointwise-in-time statement is
(\ref{ExpConverNew}): convergence to the time-periodic measure $\mu_{s+t}$.
\item[(b)] Since $\tilde{\mathcal{P}}_t$ cannot be strong Feller, uniqueness is obtained on the Poincar\'e section,
i.e.~for $Q_s$, as anticipated in the Introduction. Alternatively, uniqueness in (i) also follows from the strong Feller
property of $Q_s$ (Propositions \ref{Strong Feller}, \ref{Pevol_tau}) and its irreducibility (Proposition \ref{HIrred}(i))
by the Doob--Khasminskii theorem; regularity (Proposition \ref{HRegular}) is not needed for Theorem \ref{MainThm}.
\item[(c)] The constants in (\ref{ExpConverNew}) are uniform in $s$ because the minorisation constant in
Corollary \ref{NAMinorCor} and the drift constants in (\ref{DriftQ}) are.
\item[(d)] Existence of time-periodic measures (Proposition \ref{Exist}) holds without Assumption \ref{Homa}. The
hypoellipticity assumption enters the proof of Theorem \ref{MainThm} only through Lemma \ref{FreeReg}, i.e., through the
minorisation in Step 2, and is needed only for uniqueness and convergence. Moreover, it is needed in a single regime $i_*$ only: the minorising measure in Lemma \ref{NAMinor} lives on $\Rd\times\{i_*\}$, and Proposition \ref{HIrred}(ii) with $j=i_*$ requires positivity of $P^{i_*}$ only, while the kernels $P^i$, $i\neq i_*$, enter merely as probability measures. The regime $i_*$ plays the role of the hypoelliptic, commonly accessible regime in \cite{Tong16}; here its accessibility from every initial state is automatic, since the rates are strictly positive. By contrast, the strong Feller property of \S\ref{StFeller} uses Assumption \ref{Homa} in every regime, since the Malliavin argument must be non-degenerate along arbitrary switching paths. In particular, the measures of
Proposition \ref{Exist} coincide with those of Theorem \ref{MainThm} whenever both apply.
\end{itemize}
\end{rem}

\begin{rem}[Comparison with \cite{Tong16}]\rm\label{RemTong}
We compare our assumptions and methods with those of Tong and Majda \cite{Tong16} in more detail.
\btm
\item[(i)] {\it Dissipation on average.} \cite{Tong16} constructs polynomial Lyapunov functions $\sum_k a_k(y)|x|^{m_k}$ by Perron--Frobenius arguments, multiscale averaging of the rates and a comparison principle. Our Assumption \ref{LyapA} is an M-matrix condition, imposed at every time in the period, which yields the Lyapunov function $V(x,i)=\xi_i|x|^p$ of Proposition \ref{Tight}; in both settings the dynamics in some regimes may be non-dissipative.
\item[(ii)] {\it Hypoellipticity.} \cite{Tong16} obtains geometric ergodicity either in total variation, assuming that one regime is commonly accessible and satisfies a minorisation condition, verified through a hypoellipticity and a reachability condition in that regime, or in a Wasserstein distance under contraction on average, via asymptotic coupling. We work in weighted total variation and, as in \cite{Tong16}, require hypoellipticity in a single regime $i_*$ only (Remark \ref{RemMain}(d)). Our bracket condition (\ref{Hom2}) involves only the diffusion fields at frozen time, whereas the parabolic H\"ormander condition used in \cite{Tong16} also allows brackets with the drift. There is, however, a trade-off. In the time-periodic setting the parabolic condition involves time derivatives of the coefficients, and the minorisation must be uniform in the initial time, which (\ref{Hom2}) gives directly through the infimum over $t$; with switching, drift brackets act only between jump times, whereas (\ref{Hom2}) yields non-degeneracy on arbitrarily short time intervals, uniformly over switching paths. Moreover, (\ref{Hom2}) makes the reachability assumption of \cite{Tong16} unnecessary: full support of the transition probabilities follows by a Chow--Rashevskii argument (Lemma \ref{FreeReg}(ii)), and accessibility of $i_*$ follows from the positivity of the rates.
\item[(iii)] {\it Technique.} \cite{Tong16} conditions on the Brownian path and views the process as a random piecewise-deterministic Markov process, whose jump densities are differentiated with respect to the initial condition. We proceed the other way round: we freeze the switching path, change measure to an auxiliary system with Markovian switching, and apply Malliavin calculus with respect to the Brownian motion.
\item[(iv)] {\it Regularity.} \cite{Tong16} does not address the strong Feller property, or gradient bounds for $\mathcal{P}_{t,s}\varphi$ with merely bounded $\varphi$. These are the main technical results of \S\ref{StFeller}, and they are what is needed for linear response.
\item[(v)] {\it Time-periodic extension.} The Harris-type theorems used in \cite{Tong16} can be applied to the period map $Q_s$, as in Theorem \ref{MainThm}, provided the minorisation and drift constants are uniform in the initial time $s$ (cf.~Corollary \ref{NAMinorCor} and (\ref{DriftQ})). The main obstacles to extending \cite{Tong16} lie elsewhere: its construction of Lyapunov functions relies on the time-independence of the generator (Perron eigenvectors of constant matrices and averaging of the rates for large $|x|$), and a time-periodic version would require a Floquet-type analogue; moreover, its coupling arguments do not provide the regularity of the Markov evolution with respect to the initial data established here. Conversely, the boundedness of the rates is essential for our change of measure (\ref{Radon}): the reference chain jumps at the constant rate $\bar\gamma$, and the density $\Pi$ is bounded by $e^{(\mathcal N-1)\bar\gamma\tau}$ (Lemma \ref{LipM}). The case of unbounded rates in the time-periodic setting, which would require a localised version of this change of measure in the spirit of \cite{Tong16}, will be addressed in subsequent work.
\etm
\end{rem}

\section{Conclusions}\label{s_concl}
We established the existence and uniqueness of invariant measure (ergodicity) for time periodic SDEs with random switching. Such stochastic dynamical systems arise for example, in financial mathematics, molecular dynamics, climatology, wireless communication, biological and artifical neural network, etc. Conditions used in the paper are imposed mainly on the coefficents of the SDEs and the switching (jump) rates, making our results easy to verify in realistic stochastic modelling scenarios.

A natural next step, and one of the main motivations for the present work, is a linear response theory for hybrid stochastic dynamical systems with time-periodic coefficients and random regime switching. In \cite{BranUda21} linear response was established for dissipative non-autonomous SDEs driven by Brownian noise, with the response of time-periodic measures to small perturbations of the coefficients expressed through fluctuation--dissipation-type formulae. Extending this to the hybrid setting requires precisely the ingredients obtained here: uniqueness and geometric ergodicity of the time-periodic measures (Theorem \ref{MainThm}), which guarantee that the response is well defined and that the relevant correlation functions decay exponentially, and the strong Feller property together with the Malliavin calculus estimates of \S\ref{StFeller} and Appendix \ref{DerWsp}, which control the regularity of the Markov evolution with respect to the initial data. The new features compared with standard diffusions are the coupling of the diffusive dynamics to the state-dependent switching process, so that perturbations can act both on the coefficients in each regime and on the switching rates, and the corresponding jump contributions to the response formulae. We shall address these questions, together with the case of unbounded switching rates mentioned in the Introduction, in subsequent work.

\begin{appendices}
\section{Malliavin calculus for the auxiliary hybrid system}\label{DerWsp}

\noindent{\bf Role of this appendix.} The estimates collected here are the technical core of the strong Feller results of \S\ref{StFeller} (Propositions \ref{Strong FellerA} and \ref{Strong Feller}) for hybrid systems with state-dependent switching and possibly degenerate noise. The gradient bounds they provide, together with Lemma \ref{LipM} and Corollary \ref{LipFeller}, are the main analytical input for a linear response theory for such systems (see \S\ref{s_concl}). For the ergodicity result, Theorem \ref{MainThm}, only the fixed-regime case of Proposition \ref{SMOOTH} is needed, through Lemma \ref{FreeReg}(i).

\smallskip
\noindent{\bf Setting and conventions.} Throughout this appendix we work with the auxiliary system (\ref{MarkSWA}),
equivalently (\ref{RMarkSW}), whose switching rates do not depend on the state variable. To lighten notation we write
$X_{t,s}=X_{t,s}(x,i)$ instead of $\breve X_{t,s}(x,i)$, and $\sigma(t,x,i)$ for the $d\times m$ matrix with columns
$\sigma_k(t,x,i)$, so that $\sigma\,\rd W=\sum_{k=1}^m\sigma_k\,\rd W^k$ and $\sigma\eta=\sum_{k=1}^m\sigma_k\eta^k$ for
$\eta\in\R^m$. We use the notation of Definition \ref{def:canonical-jump}: $(\Om_W,\F_W,\p_W)$ is the Wiener space carrying $W$ and $(\Om_N,\F_N,\p_N)$ is the canonical space of the Poisson random measure $N$; we write $\E_W$ and $\E_N$ for the corresponding expectations.

Since the rates of $(r_{t,s})_{t\geqslant s}$ do not depend on $x$, the switching path $r_{\cdot,s}$ is a functional of the
Poisson random measure $N$ alone, i.e.~of $\om_N\in\Om_N$, and is therefore independent of $W$. For fixed $\om_N$,
$u\mapsto r_{u,s}(\om_N)$ is a right-continuous step function with finitely many jumps on bounded intervals, and
$X_{t,s}(\,\cdot\,,\om_N)$ solves an SDE on $\Om_W$ driven by $W$ whose coefficients depend on time through
$(u,r_{u,s}(\om_N))$. All derivatives below are Malliavin derivatives with respect to $W$ only, with $\om_N$ frozen; by
Fubini's theorem a random variable $G\in L^2(\Om)$ is identified with an element of $L^2(\Om_W;L^2(\Om_N))$. Since the
bounds in ({\bf $H_n$}) are uniform over the (finitely many) regimes, {\it all constants below are independent of
$\om_N$}, so every estimate proved for fixed $\om_N$ also holds for the $L^2(\Om_N)$-valued random variables. The autonomous
case is treated in \cite{Nualart17}; we give the (short) arguments in the present time-dependent setting.

We fix a time horizon $T>0$ and consider $s\leqslant t\leqslant s+T$; in the main text $T=\tau$. Constants $C$ may depend on
$T$, $p$ and, where indicated, on the initial point $x$, but never on $s$ or $\om_N$.

\subsection{Derivative operator and divergence}

Let $\mathcal{H}:=L^2([s,\infty);\R^m)$ with $\langle\eta_1,\eta_2\rangle_{\mathcal{H}}=\int_s^\infty\langle\eta_1(\ell),
\eta_2(\ell)\rangle_{\R^m}\,\rd\ell$. For a separable Hilbert space $E$ and $p\geqslant1$, $L^p(\Om_W;E)$ is the space of $E$-valued
random variables $G$ with $\E_W\|G\|_E^p<\infty$, and $L^{\infty-}(\Om_W;E):=\bigcap_{p<\infty}L^p(\Om_W;E)$.

Following \cite{Malliavin, Nualartbook, Nualart17}, we say that $G\in\mathbb{D}^{1,\infty}(E)$ if there exists
$\D G\in L^{\infty-}(\Om_W;\mathcal{H}\otimes E)$ such that for every $\eta\in\mathcal{H}$ and every $p\geqslant1$
\begin{align*}
\lim_{\epsilon\to0}\E_W\bigg\|\frac{G\big(\om_W+\epsilon\int_s^{\cdot}\eta(\ell)\,\rd\ell\big)-G(\om_W)}{\epsilon}
-\langle\D G,\eta\rangle_{\mathcal{H}}\bigg\|_E^p=0 .
\end{align*}
$\D^\eta G:=\langle\D G,\eta\rangle_{\mathcal{H}}$ is the Malliavin derivative of $G$ in the direction
$\int_s^{\cdot}\eta(\ell)\,\rd\ell$. For $p\geqslant1$ the Sobolev space $\mathbb{D}^{1,p}(E)$ is the completion of
$\mathbb{D}^{1,\infty}(E)$ with respect to
\begin{align*}
\|G\|_{1,p,E}:=\big(\E_W\|G\|_E^p\big)^{1/p}+\big(\E_W\|\D G\|^p_{\mathcal{H}\otimes E}\big)^{1/p}.
\end{align*}
Higher derivatives $\D^kG=\D(\D^{k-1}G)$ take values in $\mathcal{H}^{\otimes k}\otimes E$, and $\mathbb{D}^{k,p}(E)$ is the
completion of $\mathbb{D}^{k,\infty}(E)$ with respect to $\|G\|_{k,p,E}:=\|G\|_{k-1,p,E}+\|\D^kG\|_{1,p,\mathcal{H}^{\otimes k}\otimes E}$;
$\mathbb{D}^\infty(E):=\bigcap_{k,p}\mathbb{D}^{k,p}(E)$. We write $\D^k_u$ for the derivative with respect to the $k$-th
component of $W$ at time $u$. The operator $\D$ is closable from $L^p(\Om_W;E)$ to $L^p(\Om_W;\mathcal{H}\otimes E)$; its
adjoint $\delta$, the divergence (Skorokhod integral), is continuous from $\mathbb{D}^{1,q}(\mathcal{H}\otimes E)$ to $L^q(\Om_W;E)$
for every $q>1$ \cite[Prop.~1.5.4]{Nualartbook}, and
\begin{align}\label{DivApp}
\E_W\big[\langle\D G,u\rangle_{\mathcal{H}\otimes E}\big]=\E_W\big[\langle G,\delta(u)\rangle_E\big],\qquad
G\in\mathbb{D}^{1,p}(E),\;\;u\in\mathbb{D}^{1,q}(\mathcal{H}\otimes E),\;\;\tfrac1p+\tfrac1q=1 .
\end{align}
In Section \ref{StFeller} this is used with $E=L^2(\Om_N)$.

\subsection{Moment bounds}

For $\eta\in\mathcal{H}$ and $\epsilon\in(0,1)$ let $X^{\epsilon\eta}_{t,s}$ solve the perturbed equation
\begin{align}\label{PertSDE}
\rd X^{\epsilon\eta}_{t,s}=b(t,X^{\epsilon\eta}_{t,s},r_{t,s})\,\rd t+\sigma(t,X^{\epsilon\eta}_{t,s},r_{t,s})\,\rd W_t
+\epsilon\,\sigma(t,X^{\epsilon\eta}_{t,s},r_{t,s})\,\eta(t)\,\rd t,\qquad X^{\epsilon\eta}_{s,s}=x,
\end{align}
which is (\ref{MarkSWA}) driven by the shifted path $\om_W+\epsilon\int_s^{\cdot}\eta(\ell)\,\rd\ell$. (The parameter $\epsilon$ is
unrelated to the exponent $\varepsilon$ in (\ref{Reg}).)

\begin{lem}\label{PrepL1}\rm
Let Assumption \ref{DRg} hold. For every $\eta\in\mathcal{H}$ and $p\geqslant2$ there is
$C=C(T,p,x,\|\eta\|_{\mathcal{H}})$ such that, for all $\epsilon\in[0,1)$,
\begin{align}
\E\Big[\sup_{s\leqslant t\leqslant s+T}|X^{\epsilon\eta}_{t,s}|^p\Big]&\leqslant C,\label{RgS1}\\
\E\Big[\sup_{s\leqslant t\leqslant s+T}|X^{\epsilon\eta}_{t,s}-X_{t,s}|^p\Big]&\leqslant C\,\epsilon^p .\label{RgS2}
\end{align}
\end{lem}

\noindent{\it Proof.} By (\ref{Reg}), continuity and $\tau$-periodicity, there are constants $\bar\eta,\bar C,\bar L$ such that
$\langle b(t,x,i),x\rangle\leqslant\bar\eta|x|^2+\bar C$ and $\|\sigma(t,x,i)\|^2_{\textsc{hs}}\leqslant\bar L(1+|x|^2)$ for all
$(t,x,i)$. It\^o's formula for $(1+|X^{\epsilon\eta}_{t,s}|^2)^{p/2}$, the bound
$|\langle x,\sigma\eta\rangle|\leqslant\frac12(|x|^2+\|\sigma\|_{\textsc{hs}}^2)|\eta|$, and the Burkholder--Davis--Gundy inequality
for the martingale part give, after a standard localisation,
\begin{align*}
\E\Big[\sup_{s\leqslant r\leqslant t}(1+|X^{\epsilon\eta}_{r,s}|^2)^{p/2}\Big]\leqslant 2(1+|x|^2)^{p/2}
+C\int_s^t\big(1+|\eta(u)|\big)\,\E\Big[\sup_{s\leqslant r\leqslant u}(1+|X^{\epsilon\eta}_{r,s}|^2)^{p/2}\Big]\rd u .
\end{align*}
Since $\int_s^{s+T}(1+|\eta(u)|)\,\rd u\leqslant T+\sqrt T\|\eta\|_{\mathcal{H}}$, Gronwall's lemma gives (\ref{RgS1}).

For (\ref{RgS2}) only the one-sided condition (\ref{Dissp}) is needed; no global Lipschitz bound on the drift is used, so
superlinear dissipative drifts are allowed here. Set $\Delta_t:=X^{\epsilon\eta}_{t,s}-X_{t,s}$, so that
\begin{align}\label{Es2}
\rd\Delta_t&=\big[b(t,X^{\epsilon\eta}_{t,s},r_{t,s})-b(t,X_{t,s},r_{t,s})\big]\rd t\notag\\[.2cm]
&\hspace{2cm}+\big[\sigma(t,X^{\epsilon\eta}_{t,s},r_{t,s})-\sigma(t,X_{t,s},r_{t,s})\big]\rd W_t
+\epsilon\,\sigma(t,X^{\epsilon\eta}_{t,s},r_{t,s})\eta(t)\,\rd t,\qquad \Delta_s=0 .
\end{align}
Let $\bar L_b:=\max_i\sup_{t\in[s,s+T]}L^i_b(t)$ and $\bar L_\sigma:=\max_i\sup_{t\in[s,s+T]}L^i_\sigma(t)$, which are finite by
continuity. Write $\delta\sigma_t:=\sigma(t,X^{\epsilon\eta}_{t,s},r_{t,s})-\sigma(t,X_{t,s},r_{t,s})$ and
$\sigma^\epsilon_t:=\sigma(t,X^{\epsilon\eta}_{t,s},r_{t,s})$. It\^o's formula for $|\Delta_t|^p$ and (\ref{Dissp}) give
\begin{align*}
\rd|\Delta_t|^p&\leqslant p|\Delta_t|^{p-2}\Big(\langle\Delta_t,b(t,X^{\epsilon\eta}_{t,s},r_{t,s})-b(t,X_{t,s},r_{t,s})\rangle
+\tfrac{p-1}{2}\|\delta\sigma_t\|^2_{\textsc{hs}}\Big)\rd t \\
&\qquad +p\,\epsilon\,|\Delta_t|^{p-1}\|\sigma^\epsilon_t\|_{\textsc{hs}}|\eta(t)|\,\rd t+\rd\mathcal{M}_t\\
&\leqslant p\Big(\bar L_b+\tfrac{p-1}{2}\bar L_\sigma\Big)|\Delta_t|^p\,\rd t
+p\,\epsilon\,|\Delta_t|^{p-1}\|\sigma^\epsilon_t\|_{\textsc{hs}}|\eta(t)|\,\rd t+\rd\mathcal{M}_t,
\end{align*}
where $\mathcal{M}_t:=p\int_s^t|\Delta_u|^{p-2}\langle\Delta_u,\delta\sigma_u\,\rd W_u\rangle$. By Young's inequality,
$p\,\epsilon\,|\Delta|^{p-1}\|\sigma^\epsilon\|_{\textsc{hs}}|\eta|\leqslant(p-1)|\eta|\,|\Delta|^p+\epsilon^p|\eta|\,\|\sigma^\epsilon\|^p_{\textsc{hs}}$.
For the martingale term, the Burkholder--Davis--Gundy inequality, (\ref{Dissp}) and Young's inequality give
\begin{align*}
\E\sup_{s\leqslant r\leqslant t}|\mathcal{M}_r|\leqslant C\,\E\Big(\int_s^t\bar L_\sigma|\Delta_u|^{2p}\,\rd u\Big)^{1/2}
\leqslant\tfrac12\,\E\sup_{s\leqslant r\leqslant t}|\Delta_r|^p+C\int_s^t\E|\Delta_u|^p\,\rd u .
\end{align*}
Finally, (\ref{Reg}) gives $\|\sigma^\epsilon_u\|^p_{\textsc{hs}}\leqslant C(1+|X^{\epsilon\eta}_{u,s}|^p)$, so that by (\ref{RgS1})
$\E\int_s^{s+T}|\eta(u)|\,\|\sigma^\epsilon_u\|^p_{\textsc{hs}}\,\rd u\leqslant C\sqrt T\|\eta\|_{\mathcal{H}}$. Collecting terms
(after a standard localisation by stopping times),
\begin{align*}
\E\sup_{s\leqslant r\leqslant t}|\Delta_r|^p\leqslant C\int_s^t\big(1+|\eta(u)|\big)\,\E\sup_{s\leqslant r\leqslant u}|\Delta_r|^p\,\rd u+C\epsilon^p,
\end{align*}
and Gronwall's lemma, with $\int_s^{s+T}(1+|\eta(u)|)\,\rd u\leqslant T+\sqrt T\|\eta\|_{\mathcal{H}}$, yields (\ref{RgS2}). \qed

\subsection{The derivative flow}

Since the switching path does not depend on $x$, for fixed $\om_N$ the map $x\mapsto X_{t,s}(x,i)$ is the flow of an SDE
with $x$-independent, piecewise-in-time coefficients, and the following is standard (see, e.g.,
\cite{Kunita, Malliavin, Nualartbook}).

\begin{theorem}\rm
Let ({\bf $H_2$}) hold. The mean-square gradient $J_{t,s}:=D_xX_{t,s}(x,i)$ (Definition \ref{MSgrad} below) exists, solves
\begin{align}\label{DfLow}
\rd J_{t,s}=D_xb(t,X_{t,s},r_{t,s})\,J_{t,s}\,\rd t+\sum_{k=1}^mD_x\sigma_k(t,X_{t,s},r_{t,s})\,J_{t,s}\,\rd W^k_t,
\qquad J_{s,s}=I,
\end{align}
and is invertible, with
\begin{align*}
\rd J^{-1}_{t,s}=J^{-1}_{t,s}\Big(-D_xb+\sum_{k=1}^m(D_x\sigma_k)^2\Big)(t,X_{t,s},r_{t,s})\,\rd t
-\sum_{k=1}^mJ^{-1}_{t,s}D_x\sigma_k(t,X_{t,s},r_{t,s})\,\rd W^k_t,\qquad J^{-1}_{s,s}=I .
\end{align*}
\end{theorem}

\begin{definition}[Mean-square gradient]\label{MSgrad}\rm
A family $G(x,i):\Om\to\Rd$ has mean-square gradient $D_xG(x,i):\Om\to\R^{d\times d}$ if
$\lim_{\epsilon\to0}\E\big|\epsilon^{-1}\big(G(x+\epsilon v,i)-G(x,i)\big)-D_xG(x,i)v\big|^2=0$ for every $v\in\Rd$.
\end{definition}

For $s\leqslant u\leqslant t$ we set $J_{t,u}:=J_{t,s}J^{-1}_{u,s}$, which is the derivative of the flow from time $u$ to time
$t$ evaluated along $X_{u,s}$.

\begin{lem}\label{3,6}\rm
Let ({\bf $H_1$}) hold. For every $p\geqslant2$ there is $C=C(T,p)$, independent of $x$, $s$ and $\om_N$, such that
\begin{align*}
\E\Big[\sup_{s\leqslant u\leqslant t\leqslant s+T}\big(|J_{t,u}|^p+|J^{-1}_{t,u}|^p\big)\Big]\leqslant C .
\end{align*}
\end{lem}

\noindent{\it Proof.} The equations for $J_{\cdot,s}$ and $J^{-1}_{\cdot,s}$ are linear with coefficients bounded by $L_1$
and $L_1+mL_1^2$, respectively. The Burkholder--Davis--Gundy inequality and Gronwall's lemma give
$\E\sup_{s\leqslant t\leqslant s+T}(|J_{t,s}|^q+|J^{-1}_{t,s}|^q)\leqslant C(T,q)$ for every $q\geqslant2$. Since
$J_{t,u}=J_{t,s}J^{-1}_{u,s}$ and $J^{-1}_{t,u}=J_{u,s}J^{-1}_{t,s}$, the claim follows from the Cauchy--Schwarz inequality
with $q=2p$. \qed

\subsection{Malliavin derivative of the solution}

\begin{prop}\label{Malliavin}\rm
Let Assumption \ref{DRg} and ({\bf $H_2$}) hold. Then $X_{t,s}\in\mathbb{D}^{1,\infty}(\Rd\otimes L^2(\Om_N))$ for every $t\geqslant s$, and
for $\eta\in\mathcal{H}$ the directional derivative $\psi^\eta_{t,s}:=\D^\eta X_{t,s}$ is the unique solution of
\begin{align}\label{PsiSDE}
\rd\psi^\eta_{t,s}=D_xb(t,X_{t,s},r_{t,s})\,\psi^\eta_{t,s}\,\rd t+\sum_{k=1}^mD_x\sigma_k(t,X_{t,s},r_{t,s})\,\psi^\eta_{t,s}\,\rd W^k_t
+\sigma(t,X_{t,s},r_{t,s})\,\eta(t)\,\rd t,\qquad\psi^\eta_{s,s}=0 .
\end{align}
Equivalently, for $s\leqslant u\leqslant t$, $\D_uX_{t,s}$ solves
\begin{align}\label{MalliD}
\D_uX_{t,s}=\sigma(u,X_{u,s},r_{u,s})+\int_u^tD_xb(\ell,X_{\ell,s},r_{\ell,s})\,\D_uX_{\ell,s}\,\rd\ell
+\sum_{k=1}^m\int_u^tD_x\sigma_k(\ell,X_{\ell,s},r_{\ell,s})\,\D_uX_{\ell,s}\,\rd W^k_\ell,
\end{align}
and $\D_uX_{t,s}=0$ for $u>t$; by variation of constants,
\begin{align}\label{MalliD2}
\D_uX_{t,s}=J_{t,u}\,\sigma(u,X_{u,s},r_{u,s})\,\I_{\{u\leqslant t\}},\qquad u\geqslant s .
\end{align}
\end{prop}

\noindent{\it Proof.} By variation of constants, $\psi^\eta_{t,s}=\int_s^tJ_{t,u}\sigma(u,X_{u,s},r_{u,s})\eta(u)\,\rd u$, so
Lemma \ref{3,6}, (\ref{RgS1}) and the linear growth of $\sigma$ give
\begin{align}\label{EmAL}
\E\Big[\sup_{s\leqslant t\leqslant s+T}|\psi^\eta_{t,s}|^p\Big]\leqslant C(T,p,x)\,\|\eta\|^p_{\mathcal{H}} .
\end{align}
Let $R^\epsilon_t:=\epsilon^{-1}(X^{\epsilon\eta}_{t,s}-X_{t,s})-\psi^\eta_{t,s}$, and let
$A^\epsilon_u:=\int_0^1D_xb\big(u,X_{u,s}+\theta(X^{\epsilon\eta}_{u,s}-X_{u,s}),r_{u,s}\big)\rd\theta$, with $B^\epsilon_{k,u}$
defined analogously from $\sigma_k$. By the mean value theorem,
\begin{align*}
R^\epsilon_t=f^\epsilon_t+\int_s^tA^\epsilon_uR^\epsilon_u\,\rd u+\sum_{k=1}^m\int_s^tB^\epsilon_{k,u}R^\epsilon_u\,\rd W^k_u,
\end{align*}
where
\begin{align*}
f^\epsilon_t:=\int_s^t\big(A^\epsilon_u-D_xb(u,X_{u,s},r_{u,s})\big)\psi^\eta_{u,s}\,\rd u
+\sum_{k=1}^m\int_s^t\big(B^\epsilon_{k,u}-D_x\sigma_k(u,X_{u,s},r_{u,s})\big)\psi^\eta_{u,s}\,\rd W^k_u\\
+\int_s^t\big(\sigma(u,X^{\epsilon\eta}_{u,s},r_{u,s})-\sigma(u,X_{u,s},r_{u,s})\big)\eta(u)\,\rd u .
\end{align*}
By ({\bf $H_2$}), $\|A^\epsilon_u-D_xb(u,X_{u,s},r_{u,s})\|\leqslant L_2|X^{\epsilon\eta}_{u,s}-X_{u,s}|$, and similarly for
$B^\epsilon_k$; hence, by (\ref{RgS2}), (\ref{EmAL}) and the Cauchy--Schwarz and Burkholder--Davis--Gundy inequalities,
$\E\sup_{t}|f^\epsilon_t|^p\leqslant C\epsilon^p$. Since $A^\epsilon$ and $B^\epsilon_k$ are bounded by $L_1$, Gronwall's lemma
gives $\E\sup_{s\leqslant t\leqslant s+T}|R^\epsilon_t|^p\leqslant C\epsilon^p\to0$. Hence $X_{t,s}$ is differentiable in every
direction $\eta\in\mathcal{H}$ in the sense of the definition above, with $\D^\eta X_{t,s}=\psi^\eta_{t,s}$. The process
defined by (\ref{MalliD2}) satisfies $\langle\D X_{t,s},\eta\rangle_{\mathcal{H}}=\psi^\eta_{t,s}$ and (\ref{MalliD}), and
$\D X_{t,s}\in L^{\infty-}(\Om_W;\mathcal{H}\otimes\Rd\otimes L^2(\Om_N))$ by Lemma \ref{3,6} and (\ref{RgS1}). \qed

\begin{cor}[Chain rule]\label{ChainR}\rm
Under the assumptions of Proposition \ref{Malliavin}, for $\varphi(\,\cdot\,,j)\in\mathcal{C}^1_b(\Rd)$, $j\in\mathfrak{F}$,
we have $\varphi(X_{t,s},r_{t,s})\in\mathbb{D}^{1,\infty}(L^2(\Om_N))$ and
\begin{align*}
\D\varphi(X_{t,s},r_{t,s})=\sum_{k=1}^d\partial_{x^k}\varphi(X_{t,s},r_{t,s})\,\D X^k_{t,s}.
\end{align*}
Equivalently, for every direction $\eta\in\mathcal{H}$, the Malliavin derivative of $\varphi(X_{t,s},r_{t,s})$ in the
direction $\int_s^{\cdot}\eta(\ell)\,\rd\ell$ is obtained by differentiating $\varphi$ along the directional Malliavin
derivative $\D^\eta X_{t,s}=\langle\D X_{t,s},\eta\rangle_{\mathcal{H}}$ of the solution:
\begin{align}
\D^\eta\varphi(X_{t,s},r_{t,s}):=\big\langle\D\varphi(X_{t,s},r_{t,s}),\eta\big\rangle_{\mathcal{H}}
&=\Big\langle\sum_{k=1}^d(\partial_{x^k}\varphi)(X_{t,s},r_{t,s})\,\D X^k_{t,s},\;\eta\Big\rangle_{\mathcal{H}}\notag\\
&=\sum_{k=1}^d(\partial_{x^k}\varphi)(X_{t,s},r_{t,s})\,\big\langle\D X^k_{t,s},\eta\big\rangle_{\mathcal{H}}\notag\\
&=\sum_{k=1}^d(\partial_{x^k}\varphi)(X_{t,s},r_{t,s})\,\D^\eta X^k_{t,s}\notag\\[.2cm]
&=:\big\langle\nabla_x\varphi(X_{t,s},r_{t,s}),\,\D^\eta X_{t,s}\big\rangle .\label{ChainRexp}
\end{align}
Here the second equality uses that the coefficients $(\partial_{x^k}\varphi)(X_{t,s},r_{t,s})$ are real-valued random
variables, which can be taken outside the inner product on $\mathcal{H}$, and $\langle\cdot,\cdot\rangle$ in the last line is the
Euclidean inner product on $\Rd$. In particular, for the control $\eta=\eta^v_{t,s}$ used in the proof of
Proposition \ref{Strong FellerA}, (\ref{ChainRexp}) gives
$\D^{\eta^v}\varphi(X_{t,s},r_{t,s})=\langle\nabla_x\varphi(X_{t,s},r_{t,s}),\D^{\eta^v}X_{t,s}\rangle$.
\end{cor}

\noindent{\it Proof.} For fixed $\om_N$ the random variable $r_{t,s}$ is constant on $\Om_W$, so this is the usual chain rule
\cite[Prop.~1.2.3]{Nualartbook} applied to $\varphi(\,\cdot\,,r_{t,s}(\om_N))$; the bounds are uniform in $\om_N$. \qed

\subsection{Second-order derivatives}

\begin{lem}\label{MalliDflow}
Let Assumption \ref{DRg} and ({\bf $H_2$}) hold. Then $J_{t,s}\in\mathbb{D}^{1,\infty}(\Rd\otimes\Rd\otimes L^2(\Om_N))$ and
$X_{t,s}\in\mathbb{D}^{2,\infty}(\Rd\otimes L^2(\Om_N))$ for $s\leqslant t\leqslant s+T$, and for every $p\geqslant2$ there is
$C=C(T,p,x)$ such that for all $k,l\in\{1,\dots,m\}$ and $\varsigma,u\in[s,s+T]$
\begin{align*}
\E\Big[\sup_{s\leqslant t\leqslant s+T}|\D^k_\varsigma J_{t,s}|^p\Big]\leqslant C,\qquad
\E\Big[\sup_{s\leqslant t\leqslant s+T}|\D^k_\varsigma J^{-1}_{t,s}|^p\Big]\leqslant C,\qquad
\E\,\big|\D^k_\varsigma\big(\D^l_uX_{t,s}\big)\big|^p\leqslant C .
\end{align*}
\end{lem}

\noindent{\it Proof.} Arguing as in the proof of Proposition \ref{Malliavin}, $\D^k_\varsigma J_{t,s}=0$ for $\varsigma>t$, and
for $s\leqslant\varsigma\leqslant t$ it solves the linear equation
\begin{align*}
\D^k_\varsigma J_{t,s}&=D_x\sigma_k(\varsigma,X_{\varsigma,s},r_{\varsigma,s})J_{\varsigma,s}
+\int_\varsigma^t\Big[D_x^2b(\ell,X_{\ell,s},r_{\ell,s})\big(\D^k_\varsigma X_{\ell,s},J_{\ell,s}\big)+D_xb(\ell,X_{\ell,s},r_{\ell,s})\,\D^k_\varsigma J_{\ell,s}\Big]\rd\ell\\
&\quad+\sum_{j=1}^m\int_\varsigma^t\Big[D_x^2\sigma_j(\ell,X_{\ell,s},r_{\ell,s})\big(\D^k_\varsigma X_{\ell,s},J_{\ell,s}\big)
+D_x\sigma_j(\ell,X_{\ell,s},r_{\ell,s})\,\D^k_\varsigma J_{\ell,s}\Big]\rd W^j_\ell .
\end{align*}
The coefficients are bounded by ({\bf $H_2$}), and the forcing terms have moments of all orders by Lemma \ref{3,6},
(\ref{MalliD2}), (\ref{RgS1}) and the linear growth of $\sigma$; the Burkholder--Davis--Gundy inequality and Gronwall's lemma
give the first bound. The second follows from $\D^k_\varsigma J^{-1}_{t,s}=-J^{-1}_{t,s}(\D^k_\varsigma J_{t,s})J^{-1}_{t,s}$
and H\"older's inequality. For the third, by (\ref{MalliD2}), $\D^l_uX_{t,s}=J_{t,s}J^{-1}_{u,s}\sigma_l(u,X_{u,s},r_{u,s})$ for
$u\leqslant t$, and the product and chain rules give
\begin{align*}
\D^k_\varsigma\big(\D^l_uX_{t,s}\big)=\big(\D^k_\varsigma J_{t,s}\big)J^{-1}_{u,s}\sigma_l
+J_{t,s}\big(\D^k_\varsigma J^{-1}_{u,s}\big)\sigma_l
+J_{t,s}J^{-1}_{u,s}D_x\sigma_l(u,X_{u,s},r_{u,s})\,\D^k_\varsigma X_{u,s},
\end{align*}
with $\sigma_l=\sigma_l(u,X_{u,s},r_{u,s})$; each term has bounded moments by the first two bounds, Lemma \ref{3,6},
(\ref{RgS1}) and (\ref{MalliD2}). \qed

\begin{rem}\rm
Under ({\bf $H_\infty$}), iterating the argument gives $X_{t,s}\in\mathbb{D}^\infty(\Rd\otimes L^2(\Om_N))$ and
$J_{t,s},J^{-1}_{t,s}\in\mathbb{D}^\infty(\Rd\otimes\Rd\otimes L^2(\Om_N))$, with moment bounds independent of $\om_N$.
\end{rem}

\subsection{Malliavin covariance and smoothness of the density}

\begin{definition}[Malliavin covariance \cite{Malliavin, Nualartbook}]\rm
The Malliavin covariance matrix of $X_{t,s}$ is
\begin{align*}
M_{t,s}:=\langle\D X_{t,s},(\D X_{t,s})^T\rangle_{\mathcal{H}}
=\int_s^tJ_{t,\ell}\,(\sigma\sigma^T)(\ell,X_{\ell,s},r_{\ell,s})\,J_{t,\ell}^T\,\rd\ell=J_{t,s}\,C_{t,s}\,J_{t,s}^T,
\end{align*}
where $C_{t,s}:=\int_s^tJ^{-1}_{\ell,s}(\sigma\sigma^T)(\ell,X_{\ell,s},r_{\ell,s})(J^{-1}_{\ell,s})^T\,\rd\ell$ is the reduced
Malliavin covariance.
\end{definition}

We use Norris' lemma \cite{Norris} in the following form (see \cite[Lemma 2.3.2]{Nualartbook}, \cite{HairerNote}).

\begin{lem}[Norris]\label{NorrisL}
Let $t_1<t_2$ be deterministic with $c\leqslant t_2-t_1\leqslant T$, let $\alpha,y\in\R$, and let $\beta,\gamma^k,\upsilon^k$
($1\leqslant k\leqslant m$) be adapted processes. For $t\in[t_1,t_2]$ let
\begin{align*}
a_t=\alpha+\int_{t_1}^t\beta_\ell\,\rd\ell+\sum_{k=1}^m\int_{t_1}^t\gamma^k_\ell\,\rd W^k_\ell,\qquad
Y_t=y+\int_{t_1}^ta_\ell\,\rd\ell+\sum_{k=1}^m\int_{t_1}^t\upsilon^k_\ell\,\rd W^k_\ell,
\end{align*}
and assume that $\E\big[\sup_{t_1\leqslant t\leqslant t_2}(|\beta_t|+|\gamma_t|+|a_t|+|\upsilon_t|)^p\big]<\infty$ for every $p\geqslant2$. Then for
every $q>8$ and every $n\geqslant1$ there exist $\varepsilon_0>0$ and $C>0$, depending on $q$, $n$, $T$, $c$ and these moments,
such that for all $\varepsilon\in(0,\varepsilon_0)$
\begin{align}\label{33}
\p\Big(\int_{t_1}^{t_2}Y_t^2\,\rd t\leqslant\varepsilon^q,\;\;\int_{t_1}^{t_2}\big(|a_t|^2+|\upsilon_t|^2\big)\rd t\geqslant\varepsilon\Big)\leqslant C\varepsilon^n .
\end{align}
Moreover, $\varepsilon_0$ can be chosen of the form $\delta_0c^{\gamma_0}$ with $\delta_0,\gamma_0>0$ independent of $c$.
\end{lem}

\noindent{\bf A dominating Poisson clock.} In (\ref{RMarkSW}) the rates are constant and equal to $\bar\gamma$, so the intervals
$\Delta_{ij}$ are contained in $[0,\lambda_{\mathcal{N}})$ with $\lambda_{\mathcal{N}}:=\mathcal{N}(\mathcal{N}-1)\bar\gamma$, and every jump time of
$r_{\cdot,s}$ is the time coordinate of an atom of $N$ in $(s,\infty)\times[0,\lambda_{\mathcal{N}})$. Hence
$\nu_{t,s}:=N\big((s,t]\times[0,\lambda_{\mathcal{N}})\big)$ is a Poisson random variable with mean $\lambda_{\mathcal{N}}(t-s)$,
depending on $\om_N$ only. On $\{\nu_{t,s}=j\}$ the atoms split $[s,t]$ into $j+1$ subintervals; we let $[\varrho_1,\varrho_2]$
be the longest one, so that
\begin{align*}
\varrho_2-\varrho_1\geqslant\frac{t-s}{j+1},\qquad r_{u,s}=\imath:=r_{\varrho_1,s}\quad\text{for }u\in[\varrho_1,\varrho_2).
\end{align*}
Since $\varrho_1,\varrho_2,\imath$ are functions of $\om_N$ alone and $W$ is independent of $N$, for fixed $\om_N$ they are
deterministic, $W$ is still a Brownian motion, and on $[\varrho_1,\varrho_2]$ the process $X_{\cdot,s}$ solves an SDE without
switching (regime $\imath$). All probabilities in the proof below are computed for fixed $\om_N$ (i.e.~conditionally on $N$)
and then integrated over $\om_N$.

\begin{prop}\label{SMOOTH}
Let Assumption \ref{Homa} hold. Then for every $t>s$ and $(x,i)\in\Rd\times\mathfrak{F}$ the matrix $M_{t,s}$ is invertible
a.s., and $\E\big[(\det M_{t,s})^{-p}\big]<\infty$ for every $p\geqslant1$, with a bound depending only on $p$, $t-s$ and
(locally uniformly) on $x$. Consequently, for every $j\in\mathfrak{F}$ the measure $\p\big(X_{t,s}\in\rd y,\,r_{t,s}=j\big)$ has a
smooth density with respect to the Lebesgue measure.
\end{prop}

\noindent{\it Proof.} {\it Step 0 (reduction).} Since $\det M_{t,s}=(\det J_{t,s})^2\det C_{t,s}$ and $J^{-1}_{t,s}$ has moments
of all orders (Lemma \ref{3,6}), by H\"older's inequality it suffices to bound $\E[(\det C_{t,s})^{-p}]$, and since
$\det C_{t,s}\geqslant\big(\inf_{|y|=1}y^TC_{t,s}y\big)^d$ it suffices to bound negative moments of $\inf_{|y|=1}y^TC_{t,s}y$.

Let $X_0:=b-\frac12\sum_{k=1}^mD_x\sigma_k\,\sigma_k$ be the Stratonovich drift, and let $\Sigma_\ell$ be the families of
iterated diffusion brackets from Assumption \ref{Homa}, so that, by (\ref{Hom2}),
\begin{align}\label{15}
\inf_{t\in\R}\,\inf_{x\in\Rd}\,\inf_{i\in\mathfrak{F}}\;\sum_{\ell=0}^M\sum_{V\in\Sigma_\ell}\langle y,V(t,x,i)\rangle^2\geqslant C_M,
\qquad y\in\Scd .
\end{align}
For a time-dependent vector field $V$ and a fixed regime $\imath$, It\^o's formula gives on $[\varrho_1,\varrho_2]$
(cf.~\cite[Sect.~2.3]{Nualartbook})
\begin{align}\label{ItoBracket}
\rd\big\langle y,J^{-1}_{u,s}V(u,X_{u,s},\imath)\big\rangle
=\sum_{k=1}^m\big\langle y,J^{-1}_{u,s}[\sigma_k,V](u,X_{u,s},\imath)\big\rangle\rd W^k_u
+\big\langle y,J^{-1}_{u,s}\,\mathcal{T}V(u,X_{u,s},\imath)\big\rangle\rd u,
\end{align}
where $\mathcal{T}V:=\partial_uV+[X_0,V]+\tfrac12\sum_{k=1}^m[\sigma_k,[\sigma_k,V]]$. Note that the drift enters through its
Stratonovich form $X_0$, not through $b$.

Fix $\om_N$ with $\nu_{t,s}(\om_N)=j$, $y\in\Scd$, and set $\lambda(\ell):=16^{-\ell}$ and
\begin{align*}
E_\ell:=\Big\{\sum_{V\in\Sigma_\ell}\int_{\varrho_1}^{\varrho_2}\big\langle y,J^{-1}_{u,s}V(u,X_{u,s},\imath)\big\rangle^2\rd u
\leqslant\varepsilon^{\lambda(\ell)}\Big\},\qquad\ell=0,\dots,M .
\end{align*}
Since $y^TC_{t,s}y=\sum_k\int_s^t\langle y,J^{-1}_{u,s}\sigma_k(u,X_{u,s},r_{u,s})\rangle^2\rd u$, we have
$\{y^TC_{t,s}y\leqslant\varepsilon\}\subseteq E_0\subseteq\bigcup_{\ell=0}^{M-1}(E_\ell\setminus E_{\ell+1})\cup H$ with
$H:=\bigcap_{\ell=0}^ME_\ell$.

\smallskip
{\it Step I (the set $H$).} Let $G:=\{\sup_{s\leqslant u\leqslant t}\|J_{u,s}\|_{\rm op}\leqslant\varepsilon^{-\beta}\}$ with
$0<2\beta<\lambda(M)$. Since $|J^{-T}_{u,s}y|\geqslant\|J_{u,s}\|_{\rm op}^{-1}$, (\ref{15}) applied to the unit vector
$J^{-T}_{u,s}y/|J^{-T}_{u,s}y|$ gives, on $G$,
\begin{align}\label{17}
\sum_{\ell=0}^M\sum_{V\in\Sigma_\ell}\int_{\varrho_1}^{\varrho_2}\big\langle y,J^{-1}_{u,s}V(u,X_{u,s},\imath)\big\rangle^2\rd u
\geqslant C_M\,\varepsilon^{2\beta}(\varrho_2-\varrho_1)\geqslant\frac{C_M(t-s)}{j+1}\,\varepsilon^{2\beta},
\end{align}
whereas on $H$ the left-hand side is at most $(M+1)\varepsilon^{\lambda(M)}$. Hence $H\cap G=\emptyset$ for
$\varepsilon<\varepsilon_1(j):=\big[C_M(t-s)/((j+1)(M+1))\big]^{1/(\lambda(M)-2\beta)}$, and by Chebyshev's inequality and
Lemma \ref{3,6} (with exponent $n/\beta$), for every $n$,
\begin{align}\label{FIRST}
\p(H)\leqslant\p(G^c)\leqslant\varepsilon^{n}\,\E\sup_{s\leqslant u\leqslant t}\|J_{u,s}\|_{\rm op}^{n/\beta}\leqslant C_n\varepsilon^n .
\end{align}

\smallskip
{\it Step II (the sets $E_\ell\setminus E_{\ell+1}$).} Let $n(\ell)$ be the cardinality of $\Sigma_\ell$. Since
$\Sigma_{\ell+1}=\{[\sigma_k,V]:V\in\Sigma_\ell,\,1\leqslant k\leqslant m\}$,
\begin{align*}
E_\ell\setminus E_{\ell+1}\subseteq\bigcup_{V\in\Sigma_\ell}\Big\{\int_{\varrho_1}^{\varrho_2}Y_u^2\,\rd u\leqslant\varepsilon^{\lambda(\ell)},\;
\int_{\varrho_1}^{\varrho_2}\big(|a_u|^2+|\upsilon_u|^2\big)\rd u>\frac{\varepsilon^{\lambda(\ell+1)}}{n(\ell)}\Big\},
\end{align*}
where, by (\ref{ItoBracket}), 
\begin{equation}
Y_u=\langle y,J^{-1}_{u,s}V(u,X_{u,s},\imath)\rangle,\;
\upsilon^k_u=\langle y,J^{-1}_{u,s}[\sigma_k,V](u,X_{u,s},\imath)\rangle,  \quad a_u=\langle y,J^{-1}_{u,s}\mathcal{T}V(u,X_{u,s},\imath)\rangle.
\end{equation}
Applying (\ref{ItoBracket}) once more, now to $\mathcal{T}V$, shows that $a_u$ is a semimartingale of the form required in
Lemma \ref{NorrisL}; this uses one time derivative of $\mathcal{T}V$, i.e.~two time derivatives of the diffusion fields and one
of the drift (see Remark \ref{RemTimeReg}). All the vector fields involved have at most linear growth in $x$, so by
Lemma \ref{3,6} and (\ref{RgS1}) the moment condition of Lemma \ref{NorrisL} holds, with bounds independent of $\om_N$ and
locally uniform in $x$. Applying Lemma \ref{NorrisL} with $\varepsilon':=\varepsilon^{\lambda(\ell+1)}/n(\ell)$ and
$q:=15>8$ gives, for every $n$ (note that $\varepsilon^{\lambda(\ell)}=n(\ell)^{16}\varepsilon'^{16}\leqslant\varepsilon'^{15}$ for
$\varepsilon$ small, since $\lambda(\ell)/\lambda(\ell+1)=16$),
\begin{align}\label{19}
\p\big(E_\ell\setminus E_{\ell+1}\big)\leqslant C_n\varepsilon^n,\qquad\varepsilon<\varepsilon_0(j):=\delta_0\Big(\frac{t-s}{j+1}\Big)^{\gamma_0}.
\end{align}

\smallskip
{\it Step III (conclusion).} By (\ref{FIRST}) and (\ref{19}), for every $n$ there is $C_n$ such that
$\p(y^TC_{t,s}y\leqslant\varepsilon)\leqslant C_n\varepsilon^n$ for all $y\in\Scd$ and $\varepsilon<\varepsilon_2(j):=\min\{\varepsilon_0(j),\varepsilon_1(j),1\}$.
Since $\E\|C_{t,s}\|^p$ is bounded, \cite[Lemma 2.3.1]{Nualartbook} (or \cite[Lemma 4.7]{HairerNote}) upgrades this to
$\p\big(\inf_{|y|=1}y^TC_{t,s}y\leqslant\varepsilon\big)\leqslant C_n\varepsilon^n$ for $\varepsilon<\varepsilon_2(j)$. Hence, for $q>0$ and $n>q$,
\begin{align*}
\E\Big[\big(\inf_{|y|=1}y^TC_{t,s}y\big)^{-q}\Big]\leqslant\varepsilon_2(j)^{-q}+\int_0^{\varepsilon_2(j)}q\,\varepsilon^{-q-1}C_n\varepsilon^n\,\rd\varepsilon
\leqslant C\Big(1+\Big(\frac{j+1}{t-s}\Big)^{\kappa q}\Big)
\end{align*}
for some $\kappa>0$, for fixed $\om_N$ with $\nu_{t,s}(\om_N)=j$. Integrating over $\om_N$,
\begin{align*}
\E\Big[\big(\inf_{|y|=1}y^TC_{t,s}y\big)^{-q}\Big]\leqslant C\sum_{j=0}^\infty e^{-\lambda_{\mathcal{N}}(t-s)}\frac{(\lambda_{\mathcal{N}}(t-s))^j}{j!}
\Big(1+\Big(\frac{j+1}{t-s}\Big)^{\kappa q}\Big)<\infty .
\end{align*}
This proves the moment bound. For fixed $\om_N$, $X_{t,s}\in\mathbb{D}^\infty$ (Remark above) and $(\det M_{t,s})^{-1}\in L^{\infty-}$,
so the conditional law of $X_{t,s}$ given $N$ has a smooth density $p^{\om_N}_{t,s}(x,i;\cdot)$ by the Malliavin criterion
\cite[Thm.~2.1.4]{Nualartbook}, whose derivatives are bounded by moments of $\D^kX_{t,s}$ and of $(\det M_{t,s})^{-1}$. These bounds
are integrable in $\om_N$ by the above, so $\p(X_{t,s}\in\rd y,\,r_{t,s}=j)=\E_N\big[\I_{\{r_{t,s}=j\}}p^{\om_N}_{t,s}(x,i;y)\big]\rd y$
has a smooth density. \qed

\begin{rem}\rm\label{RemTimeReg}
The proof of Proposition \ref{SMOOTH} uses that $u\mapsto\mathcal{T}V(u,\cdot,\imath)$ is $\mathcal{C}^1$ for $V\in\Sigma_\ell$,
$\ell\leqslant M$, i.e.~that $\partial_t^2D_x^\beta\sigma_k$ and $\partial_tD_x^\beta b$ exist and are bounded (with at most linear
growth). Assumption ({\bf $H_\infty$}) together with (\ref{Hom3}) provides only one time derivative of the diffusion fields; the
second one should be added to Assumption \ref{Homa}(ii). Only the diffusion brackets $\Sigma_\ell$ appear in (\ref{Hom2}), so no
brackets involving the drift are needed.
\end{rem}
 \end{appendices}

\bibliographystyle{acm}

\bibliography{Hybrid.bib}
\end{document}